\documentclass[12pt,a4paper,reqno]{amsart}
\usepackage[english]{babel}
\usepackage{amsmath}
\usepackage{physics}
\usepackage{amssymb}
\usepackage{graphicx}
\usepackage{mathtools}
\usepackage{etoolbox}
\usepackage{amsthm}
\usepackage{enumitem}
\usepackage{tikz}
\usepackage{stmaryrd}
\usepackage{mathrsfs}
\usepackage{hyperref}
\usepackage[utf8]{inputenc}
\usepackage{tikz-cd}
\usepackage[T1]{fontenc}
\usepackage{txfonts}
\usepackage{upgreek}
\usepackage[hyperpageref]{backref}

\numberwithin{equation}{section}
\allowdisplaybreaks

\hypersetup{
	linktoc=all,
	colorlinks=true,
	citecolor=magenta,
}

\long\def\eprint#1{\href{https://arxiv.org/abs/#1}{arXiv:#1}}

\theoremstyle{plain}
\newtheorem{thm}{Theorem}[section]
\newtheorem{prop}[thm]{Proposition}
\newtheorem{lm}[thm]{Lemma}

\def\customgenericname{}
\newtheorem{innercustomgeneric}{\customgenericname}
\long\def\newcustomtheorem#1#2{%
	\newenvironment{#1}[1]
	{\def\customgenericname{#2}%
		\def\theinnercustomgeneric{##1}%
		\innercustomgeneric}
	{\endinnercustomgeneric}%
}
\newcustomtheorem{customthm}{Theorem}

\theoremstyle{definition}

\newtheorem{df}[thm]{Definition}
\newtheorem*{df*}{Definition}

\newcommand{\id}{{\rm id}}

\newcommand{\A}{\mathbb{A}}

\def\Res{\operatorname{Res}}
\def\wt{\mathrm{wt}}

\newcommand{\la}{\lambda}

\def\C{\mathbb{C}}
\def\P{{\mathbb P}}

\def\Z{{\mathbb Z}}

\def\N{{\mathbb N}}
\def\H{{\mathbb H}}

\def\1{{\bf 1}}
\def\tr{\operatorname{tr}}
\def\End{{\rm End}}
\def\Hom{\operatorname{Hom}}

\def\g{\mathfrak{g}}

\def\ssq{\subseteq}

\def\Id{\mathrm{Id}}

\def\ol{\overline}
\def\spn{\mathrm{span}}
\def\vac{\mathbf{1}}

\def\bs{\backslash}

\def\o{\otimes}

\def\SL{\mathrm{SL}}

\def\ds{\dots}

\def\ord{\operatorname{ord}}

\def\Adm{\mathsf{Adm}}

\def\Ord{\mathsf{Ord}}
\newcommand{\WV}{\begin{smallmatrix}W\\WV\end{smallmatrix}}
\newcommand{\twobytwo}[4]{\begin{pmatrix}#1&#2\\#3&#4\end{pmatrix}}

\def\<{\langle}
\def\>{\rangle}

\NewDocumentCommand\placeholder{}{\:\cdot\:}
\NewDocumentCommand\NewPairedDelimiterSS{mmmO{,}}{%
	\DeclarePairedDelimiterX{#1}[2]{#2}{#3}%
	{\ifblank{##1}{\placeholder}{##1}%
		#4%
		\ifblank{##2}{\placeholder}{##2}}%
}
\makeatletter
\NewPairedDelimiterSS\JL@braket\langle\rangle[%
\,\delimsize\vert\,\mathopen{}%
] 
\RenewDocumentCommand{\braket}{s o m G{}}{%
	\IfBooleanTF{#1}
	{\JL@braket*{#3}{#4}}
	{\IfNoValueTF{#2}{\JL@braket{#3}{#4}}{\JL@braket[#2]{#3}{#4}}}%
}
\makeatother

\newcommand{\z}{\mathbf z}
\newcommand{\Conf}{\operatorname{Conf}}
\newcommand{\bo}{\boxtimes}
\newcommand{\Qp}{Q_p}
\let\re\relax
\let\im\relax
\newcommand{\re}{\operatorname{Re}}
\newcommand{\im}{\operatorname{Im}}
\newcommand{\calW}{\mathcal W}
\newcommand{\calA}{\mathcal A}
\newcommand{\ccharge}{\mathbf{c}}
\newcommand{\cfv}{\upomega}
\newcommand{\Fu}{\mathscr F}
\newcommand{\vect}[1]{\mathtt{#1}}
\NewDocumentCommand{\fusion}{O{M^1} O{M^2} O{M^3}}{{\textstyle\binom{#3}{#1\;#2}}}
\NewDocumentCommand{\Nfusion}{O{M^1} O{M^2} O{M^3}}{\vect{N}\fusion[#1][#2][#3]}
\NewDocumentCommand{\Ifusion}{O{M^1} O{M^2} O{M^3}}{\mathbf{I}\fusion[#1][#2][#3]}

\begin{document}
	
	\title[Rational VOAs with $C_1$-cofinite modules]{Rational vertex operator algebras with $C_1$-cofinite modules}
	
	\author{Jianqi Liu}
	\address{Department of Mathematics, New Uzbekistan University, Tashkent, Uzbekistan}
	\email{j.liu@newuu.uz}
	
	\begin{abstract}
		In this paper, we prove that a CFT-type strongly finitely generated rational vertex operator algebra $V$ whose irreducible admissible modules are $C_1$-cofinite is $C_2$-cofinite.
		We also prove that the assumption of finite strong generation can be
		replaced by the locally uniform convergence and modular invariance of
		the one-point trace functions of $V$.
		We first generalize the formal factorization and smoothing of
		coinvariants in genus zero to rational VOAs with $C_1$-cofinite
		irreducible modules, which gives the associativity of the fusion
		rules under these conditions. We then use fusion rules and the Ward
		identities associated to the characters of the Poisson algebra
		$R_V=V/C_2(V)$ to derive a uniform bound on levels for intertwining
		operators. Using the shifted dual modules, we deduce from this bound
		a vanishing condition on the coefficients of two-point trace functions.
		Finally, we prove the $C_2$-cofiniteness of $V$ by using the modular
		invariance of one-point trace functions and interpolation at the
		three half-periods of an elliptic curve. The modular invariance is
		proved in the appendix under the assumption that $V$ is strongly
		finitely generated and the Zhu algebra $A(V)$ is
		semisimple.
	\end{abstract}
	
	\maketitle

	\section{Introduction}
	
	Vertex operator algebras (VOAs) \cite{B86,FLM} provide an algebraic framework
	for two-dimensional chiral conformal field theory (CFT) \cite{BPZ84,MS89,V88}, with the conformal symmetry given by representations of the Virasoro algebra. For VOAs satisfying suitable conditions, their representation theory  is compatible with the geometry of conformal blocks and the moduli of algebraic curves. This compatibility gives rise to all the basic axioms of a rational conformal field theory
	\cite{FS87,TUY,Zhu96,FBZ04,NT05,Hu08a,Hu08b,DGT24}.
	
	However, since the notion of a VOA and its axioms were formulated purely algebraically \cite{B86}, with the motivation of studying the moonshine conjecture \cite{CN79}, it is difficult to prove any of the axioms of CFT from the VOA axioms. One of the most fundamental axioms of rational CFT is the modular invariance of characters or genus-one conformal blocks. 
	In his proof of the modular invariance of characters \cite{Zhu96}, Zhu introduced two fundamental conditions for VOAs. One is rationality. A VOA $V$ is called {\em rational} if its category of $\mathbb N$-gradable modules is a semisimple category. This agrees with the rationality of a CFT. The second condition is called {\em $C_2$-cofiniteness}, which means that the codimension of the subspace of $V$ spanned by the states $a_{(-2)}b$ for all $a,b\in V$ is finite. Although this finiteness condition looks technical, it is imposed to guarantee the finite-dimensionality of the space of conformal blocks on smooth elliptic curves and the locally uniform convergence of the formal trace function obtained by sewing genus-zero conformal blocks. Geometrically, the number $2$ in $C_2$ corresponds to the fact that a meromorphic function on a one-pointed elliptic curve has a pole of order at least $2$ at the marked point \cite{GL25}.
	Later, it was proved that this is one of the most useful conditions for VOAs \cite{DLM00,GN03,ABD04,DM04,Mi04,MNT10,A12,DGT24,GZ26,McR}. 
	Roughly speaking, if a VOA is $C_2$-cofinite, then the conformal blocks on curves of any genus
	(zero or higher) have nice finiteness and coherence properties, which are
	sufficient to establish the existence of sewing maps for conformal blocks in any genera. 
	Yet this condition is not too restrictive, as there are many important examples of VOAs (including irrational ones) satisfying this property \cite{DLM97,Abe07,AM08,A15,A15b}.
	
	\subsection{The main theorem}
	Zhu conjectured that $C_2$-cofiniteness follows from the rationality of a VOA $V$ \cite{Zhu96}. In this paper, although we do not completely solve this conjecture, we prove that if $V$ is rational, strongly finitely generated, and all its irreducible modules are $C_1$-cofinite, then $V$ is $C_2$-cofinite.
	
	It was proved by Dong--Li--Mason \cite{DLM98} that the rationality of $V$ guarantees that $V$ has finitely many irreducible modules $\mathscr W=\{V=M^0,M^1,\ds,M^N\}$ up to isomorphism. In order to derive the differential equations for products of intertwining operators (or of genus-zero conformal blocks) and prove the convergence of their sewing, Huang introduced the notion of {\em $C_1$-cofiniteness} for a $V$-module, similar to the $C_2$-condition, which means that the codimension of the subspace of a $V$-module $M$ spanned by $a_{(-1)}v$ for all $a\in V_+$ and $v\in M$ is finite \cite{H05}. Geometrically, the number $1$ in $C_1$ corresponds to the fact that a meromorphic function on a smooth genus-zero curve can have a pole of order $1$ at a marked point and no other poles by the Riemann–Roch theorem.
	On the other hand, Li introduced a different $C_1$-cofiniteness condition \cite{Li99,KL} for the VOA $V$ itself. It is equivalent to the finite strong generation property \cite[Theorem~4.11]{Li05}, which means that $V$ has a spanning set of PBW type associated with a finite set of generators.

	Both Huang's $C_1$-cofiniteness condition for modules and Li's finite strong generation property for VOAs are strictly weaker than $C_2$-cofiniteness. For instance, the Heisenberg VOA $M(1)$ and the universal affine VOA $V^k(\g)$ at a non-critical level $k$ \cite{FZ92} are strongly finitely generated, and all their irreducible ordinary modules are $C_1$-cofinite, but neither VOA is $C_2$-cofinite. On the other hand, if a VOA $V$ is $C_2$-cofinite, then $V$ must be strongly finitely generated and all its irreducible ordinary modules are $C_1$-cofinite \cite{ABD04,Li05,H05}. 
	
	To state our main theorem, we introduce the following notion.
	For $u\in V$, denote by $Z(u,\tau)$ the column vector of one-point
	trace functions $Z_M(u,\tau)$, where $M$ runs through $\mathscr W$,
	as in \eqref{eq:moddef} and \eqref{eq:Z-column}.
	We say that $V$ has the {\em one-point property} if for any
	$M\in\mathscr W$ and $u\in V$, the series $Z_M(u,\tau)$ converges
	locally uniformly on the upper half-plane $\H$, and if for
	any $\gamma=\bigl(\begin{smallmatrix}a&b\\c&d\end{smallmatrix}\bigr)
	\in\SL(2,\Z)$, there exists a matrix $S_\gamma$ independent of $u$
	and $\tau$ such that
	\[
	Z(u,\gamma\tau)=(c\tau+d)^{\wt u}S_\gamma Z(u,\tau)
	\]
	for all homogeneous $u\in V$ and $\tau\in\H$. In other words, the one-point
	trace functions converge locally uniformly on $\H$ and are modular invariant in
	the sense of \cite{Zhu96}.
	
	The following is our main theorem. For the notation, see
	Subsection~\ref{subsec:modules}.\nopagebreak[4]
	
	\begin{customthm}{A}\label{thm:goal}
		Let $V$ be a rational VOA of CFT type. Assume that every irreducible
		admissible $V$-module is $C_1$-cofinite. Then the following
		conditions are equivalent.
		\begin{enumerate}
			\item $V$ is finitely strongly generated.
			\item $V$ has the one-point property (Definition~\ref{df:one-point}).
			\item $V$ is $C_2$-cofinite.
		\end{enumerate}
	\end{customthm}
	In particular, a CFT-type rational strongly finitely generated VOA whose irreducible modules are $C_1$-cofinite is $C_2$-cofinite. 
	Therefore, to prove Zhu's conjecture, we just need to show that a rational VOA $V$ is strongly finitely generated and that all its irreducible modules are $C_1$-cofinite. Both are strictly weaker than $V$ being $C_2$-cofinite.

	As an intermediate step in the proof of Theorem~\ref{thm:goal}, we also
	prove in the appendix that a VOA $V$ of CFT type has the one-point
	property if $V$ is strongly finitely generated and $A(V)$ is semisimple
	(Theorem~\ref{thm:mod}). Note that the strongly finitely generation condition is even weaker than $V$ being quasi-lisse
	\cite{AK18,AvEL26,AL26b}. We conjecture that if $A(V)$ is semisimple
	and $V$ is strongly finitely generated, then $V$ is rational.
	This would strengthen McRae's rationality theorem \cite{McR}.
	
	\subsection{Ideas of the proof}
	We prove Theorem~\ref{thm:goal} in Subsection~\ref{subsec:proof-goal}.
	Since $V$ is rational, $A(V)$ is semisimple \cite[Theorem~8.1]{DLM98}.
	Hence (1) $\Rightarrow$ (2) in
	Theorem~\ref{thm:goal} follows from Theorem~\ref{thm:mod} in the appendix.
	On the other hand, (3) $\Rightarrow$ (1) follows from
	\cite[Propositions~3.4 and~3.16]{KL} and \cite[Theorem~4.11]{Li05}.
	
	The main difficulty is (2) $\Rightarrow$ (3).
	To prove this implication, we first show that for any character (homomorphism of unital algebras)
	$p\colon R_V=V/C_2(V)\to\C$, we have $p(V_+)=0$. Since we do not
	assume (1) here, we also need to prove that $R_V$ is finitely generated.
	
	\emph{Formal sewing in genus zero} (Section~\ref{sec:rf}).
	We first generalize the genus-zero algebraic factorization and sewing
	theorems of Damiolini--Gibney--Tarasca \cite{DGT24} to the case
	where $V$ is rational and all its irreducible modules are $C_1$-cofinite.
	Let $X_0$ be a stable pointed rational curve with one node. By the
	$C_1$-cofiniteness of the modules, the spaces of coinvariants on the two
	components of the normalization of $X_0$ are finite-dimensional. By factorization, the same holds for the nodal curve $X_0$. We then use the coherence criterion and the
	smoothing theorem of Damiolini--Gibney--Krashen \cite{DGK25}
	to prove the formal sewing theorem
	without assuming the $C_2$-cofiniteness of $V$
	(Theorem~\ref{thm:formal-factorization}). When one component is a
	three-pointed $\P^1$, the dimensions of the spaces of coinvariants on
	this component are precisely the fusion rules. By comparing the ranks
	on the special and generic fibers, we prove the associativity of the
	fusion ring (Theorem~\ref{thm:rf}).

	\emph{Ward identities at a character} (Section~\ref{sec:ward}).
	For any $a,b\in V$ and $j\geq1$, we have
	$p(a_{(-j)}b)=\delta_{j,1}p(a)p(b)$. Applying $p$ to the coefficients
	of an intertwining operator \cite{FHL} of type $\fusion[M][N][V]$ gives a solution
	of the Ward identities at $p$. More generally, we attach
	$W^1,\ds,W^n\in\mathscr W$ to $tz_1,\ds,tz_n$ on $\P^1$ and determine
	all the formal solutions at $t=0$ (Proposition~\ref{prop:complete}).
	We use the rank formula in Theorem~\ref{thm:rf} to show that the sewing
	map given by intertwining operators is an isomorphism of differential
	modules (Proposition~\ref{prop:sew}). By Lemma~\ref{lem:rank}, the
	radial connection associated to the Ward identities is regular singular
	at $t=0$. The main difficulty is to prove that it is also regular
	singular at $t=\infty$.
	
	\emph{A uniform bound for intertwining operators} (Section~\ref{sec:average}).
	The main step is to show that for any $M,N\in\mathscr W$ and
	$I\in\Ifusion[M][N][V]$, there exists a constant $C$ such that
	\[
	\braket*{p}{\pi_d I(y,1)x}=0\qquad
	(y\in M(m),\ x\in N(n),\ d>m+n+C),
	\]
	where $\pi_d$ is the projection onto $V_d$ (Theorem~\ref{thm:main}).
	
	Suppose that the maximum slope $\beta$ at $t=\infty$ for $1\leq n\leq4$
	is positive. As two points come together, the coefficients of $t^\beta$
	in the formal exponents specialize according to the fusion rules
	(Theorem~\ref{thm:collision}). For each $m\geq1$, we average the $m$th
	power sums of these coefficients over the irreducible modules using a
	common positive eigenvector of the fusion matrices. By the construction
	of the shifted dual $M^\#$ in Section~\ref{sec:cs-shift}, $V$ occurs
	in $M\bo M^\#$ for any $M\in\mathscr W$ (Lemma~\ref{lem:cs-eval}).
	Hence the square of the sum of the fusion matrices has positive entries.
	Since the fusion matrices commute, the existence of such a common
	eigenvector follows from the Perron--Frobenius theorem.
	
	Denote by $P_n$
	the corresponding average for $n$ marked points. Then $P_n$ is a
	symmetric polynomial satisfying $P_n(z,z,\ds)=P_{n-1}(z,\ds)$.
	In particular, we have $P_4(z,z,z,w)=P_2(z,w)$ and
	$P_4(z,z,y,w)=P_3(z,y,w)$. Differentiating the first identity
	with respect to $z$ and the second one with respect to $y$ and
	then letting $y=z$, we have by symmetry
	\[
	\tfrac13(\partial_1P_2)(z,w)
	=(\partial_3P_4)(z,z,z,w)
	=\tfrac12(\partial_1P_2)(z,w).
	\]
	Hence $P_2$ is constant and thus zero by homogeneity. Since this holds
	for all $m\geq1$, the coefficients for two points are all zero. For
	three and four points, we compare the degree of the product of the
	nonzero coefficients with its orders of vanishing along the diagonals.
	This rules out positive slopes (Proposition~\ref{prop:regular}).
	By regular singularity at $0$ and $\infty$, the iterates of
	$\nabla_{t\partial_t}$ on the lifts of bases modulo $C_1$ span a
	finite-dimensional space over $\C(z_1,z_2)$. Comparing the powers of
	$t$ gives the desired bound.
	
	\emph{The shifted dual} (Section~\ref{sec:cs-shift}).
	In order to apply Theorem~\ref{thm:main}, we need to show that for any
	$M\in\mathscr W$, there exists $N\in\mathscr W$ such that
	$\Ifusion[M][N][V]\ne0$. If $V$ is self-contragredient, we may take
	$N=M'$.
	In general, we first use the modular invariance of one-point trace
	functions, which is the one-point property, to find an element $h\in V_1$ such that $L'(1)V_1=0$ for the shifted conformal vector $\cfv'=\cfv+\tfrac12 Th$. Then we use $\cfv'$ to construct the
	shifted dual module $M^\#$ and a nonzero intertwining operator $I_M$ of type
	$\fusion[M][M^\#][V]$ for the original conformal vector
	(Lemma~\ref{lem:cs-eval}). In particular, if $V_1=0$, then we take $h=0$, $\cfv'=\cfv$ and $M^\#=M'$, and the same argument still works. 
	
	\emph{Elliptic interpolation} (Section~\ref{sec:conclude}).
	Consider the tensor product VOA $V^{\otimes 3}$ \cite{FHL}.  Let $\zeta=e^{2\pi i/3}$ and let
	$p_\lambda(a)=\lambda^{\wt a}p(a)$ for $\la\in \C^\times$ and homogeneous $a\in V$.
	Consider the character $P=p\o p_\zeta\o p_{\zeta^2}$ of
	$R_{V^{\o3}}$. Since $h$ and $\cfv$ have weights $1$ and $2$ in $V$,
	respectively, the character $P$ vanishes on the diagonal embeddings of $h$ and $\cfv$ in $V^{\o 3}$.
	We let homogeneous components of $P$ be $P\pi_{d,\alpha}$,
	where $\pi_{d,\alpha}$ is the projection onto the subspace of $V^{\o3}$
	of weight $d$ and charge $\alpha$.
	If $P\pi_{d,\alpha}\ne0$, then by Lemma~\ref{lem:homogeneous-bound},
	it is given by pairing with a primary vector~$A$.
	
	Choose a $b\in V^{\o3}$ on which this component is nonzero
	and let $w=\wt A+\wt b$. Let $q=e^{2\pi i\tau}$, $x=e^{2\pi i u}$
	and $\phi(z)=e^z-1$. Since $A$ is primary, we have $R(\phi)^{-1}A=A$,
	where $R(\phi)$ is the change-of-variable automorphism of the underlying
	vector space of $V^{\o3}$ \cite{Zhu96,FBZ04}.
	Thus the two-point trace function of $A$ and $b$ on $V^{\o3}$ is given by
	\[
	\tr_{V^{\o3}}\left(q^{L(0)-3\ccharge/24}
	Y(A,1)Y\bigl(x^{L(0)}R(\phi)^{-1}b,x\bigr)\right).
	\]
	By Lemma~\ref{lem:ell-column}, if $w>0$, then for generic $\tau$,
	this function has a pole of order $w$ at $u=0$ and no other poles
	on the elliptic curve $\C/(\Z+\tau\Z)$. On the
	other hand, by Lemma~\ref{lem:bridge} and the uniform bound for the
	intertwining operators $I_M$ in Section~\ref{sec:average}, the coefficients of this trace function with
	$m+n<w/2-C$ vanish. Then by the modular invariance and the estimates
	at the cusp, we show that for $w$
	sufficiently large, the order of vanishing at each of the three
	half-periods $\frac12$, $\frac{\tau}{2}$ and $\frac{1+\tau}{2}$
	is at least $\lfloor w/3\rfloor+1$
	(Lemma~\ref{lem:primary}). This is impossible since
	$3(\lfloor w/3\rfloor+1)>w$. Hence $P$ vanishes in sufficiently
	large weights. Applying $P$ to powers of elements of positive weight
	in the first tensor factor gives $p(V_+)=0$.
	
	Finally, let $R_+=(R_V)_+$. To prove that $R_V$ is finitely generated,
	it suffices to show that $\dim R_+/R_+^2<\infty$. For this, we use
	the $C_1$-cofiniteness of $M$ and $M^\#$ and apply
	Lemma~\ref{lem:homogeneous-bound} to $V$ itself.
	Since the augmentation is the only character of $R_V$, the
	$C_2$-cofiniteness of $V$ follows from Hilbert's Nullstellensatz.

	\section*{AI Declaration}
	
	The author used Claude (Anthropic) and ChatGPT (OpenAI) to search the literature, develop and check proof strategies, and prepare the manuscript. In particular, Claude followed the author's idea and helped the author generalize the genus-zero formal factorization and sewing theorems to rational VOAs with $C_1$-cofinite irreducible modules (Section~\ref{sec:rf}). ChatGPT helped the author combine these results with the Ward identities at a character of $R_V$ to derive the uniform bound for intertwining operators (Sections~\ref{sec:ward} and~\ref{sec:average}). The whole paper was checked and rewritten by the author, who takes full responsibility for the mathematical content.

	

	\section{Preliminaries}\label{sec:preliminaries}
	
	\subsection{Module categories of VOAs}\label{subsec:modules}
	
	For the definitions and basic properties of VOAs and their modules,
	we refer to \cite{B86,FLM,FHL,Zhu96,DLM98,LL}. All vector spaces are
	over $\C$, and $\mathbb N=\{0,1,2,\ldots\}$. Let $V$ be a VOA of
	CFT type with central charge $\ccharge$, so that
	\[
	V=\bigoplus_{n\in\mathbb N}V_n=\C\vac\oplus V_+,\qquad
	V_+=\bigoplus_{n\ge1}V_n.
	\]
	We write $Y(u,z)=\sum_j u_{(j)}z^{-j-1}$ and denote by $\vac$,
	$T=L(-1)$ and $\cfv$ the vacuum vector, the translation operator
	and the conformal vector, respectively.
	For a homogeneous vector $v\in V_l$, we write $\wt v=l$.
	
	We recall the following notions of modules over $V$.
	
	\begin{df}\label{df:modules}
		A {\em weak $V$-module} is a vector space $M$ equipped with a linear
		map $Y_M\colon V\to\mathrm{End}(M)[\![z,z^{-1}]\!]$ satisfying the lower
		truncation property, the vacuum property and the Jacobi identity.
		We write
		\[
		Y_M(v,z)=\sum_{m\in\Z}v_{(m)}z^{-m-1},\qquad
		Y_M(\cfv,z)=\sum_{m\in\Z}L(m)z^{-m-2}.
		\]
		\begin{enumerate}
			\item A weak $V$-module $M$ is {\em admissible} if it admits an
			$\mathbb N$-grading $M=\bigoplus_{n\in\mathbb N}M(n)$ such that
			\begin{equation}\label{eq:grading}
				v_{(m)}M(n)\subseteq M(n+\wt v-m-1)
			\end{equation}
			for all homogeneous $v\in V$ and $m\in\Z$, where $M(r)=0$ for $r<0$.
			We call $\wt v-m-1$ the degree of $v_{(m)}$.
			\item A weak $V$-module $M$ is {\em ordinary} if
			$M=\bigoplus_{\alpha\in\C}M_\alpha$ is a direct sum of
			finite-dimensional $L(0)$-eigenspaces and $M_\alpha=0$ for
			$\re\alpha\ll0$. Denote by $\pi_\alpha$ the projection onto $M_\alpha$.
			\item 
			Denote the category of admissible $V$-modules and ordinary $V$-modules by
			\begin{equation}\label{eq:Vmodcats}
				\Adm(V)\quad \mathrm{and}\quad \Ord(V),
			\end{equation} 
			respectively. The VOA $V$ is called {\em rational} if the category $\Adm(V)$ is semisimple. In this case, the subcategory $\Ord(V)\subset \Adm(V)$ is also semisimple. 
		\end{enumerate}
	\end{df}
	For an irreducible ordinary $V$-module $M$, we have
	$M(n)=M_{h_M+n}$, $n\in\mathbb N$, where $h_M$ is the conformal
	weight of $M$ and $M(0)\ne0$. We say that $w\in M(n)$ has {\em level} $n$.
	
	For an ordinary $V$-module $M$, let
	\[
	M'=\bigoplus_{\alpha\in\C}M_\alpha^*,\qquad
	\overline M=(M')^*=\prod_{\alpha\in\C}M_\alpha.
	\]
	Then $M'$ is the {\em contragredient module} equipped with
	the vertex operator determined by the following formula \cite{FHL,HL1}
	\begin{equation}\label{eq:contragredient}
		\langle Y_{M'}(v,z)f,w\rangle
		=\langle f,Y_M(\Theta_zv,z^{-1})w\rangle,\qquad
		\Theta_z=e^{zL(1)}(-z^{-2})^{L(0)}.
	\end{equation}
	In particular, $M''\cong M$, and $M'$ is irreducible if $M$ is
	irreducible.
	
	\begin{df}\cite{Zhu96,H05}\label{df:cofiniteness}
		For any weak $V$-module $M$, let
		\[
		C_j(M):=\spn_{\C}\{u_{(-j)}v:
		u\in V_+,\ v\in M\},\qquad j=1,2.
		\]
		In particular, $C_1(V)=V_+$. 
		We say that the module $M$ is $C_j$-cofinite
		if $\dim M/C_j(M)<\infty$. 
	\end{df}
	Note that the $C_1$-space of $V$ as a VOA \cite{Li99,KL} is spanned
	by $TV$ and $u_{(-1)}v$ with $u,v\in V_+$.
	
	If $V$ is rational, then $V$ is simple since $V_0=\C\vac$ and
	$\vac$ generates $V$. Moreover, there are finitely many inequivalent
	irreducible admissible $V$-modules, all ordinary \cite[Theorem~8.1]{DLM98}. Let
	\begin{equation}\label{eq:irrmodules}
		\mathscr W=\{V=M^0,M^1,\ldots,M^N\}
	\end{equation}
	be a complete set of representatives of the isomorphism classes
	of irreducible $V$-modules. By rationality, every ordinary
	$V$-module is a direct sum of modules in $\mathscr W$. Since
	$\mathscr W$ is finite and each weight space is finite-dimensional,
	this sum is finite.
	If the modules in $\mathscr W$ are $C_1$-cofinite, so is any such
	direct sum. We do not assume that $V$ is self-contragredient.
	
	Let $W^1,W^2,M$ be ordinary $V$-modules. Recall that a
	{\em formal intertwining operator} of type $\fusion[W^1][W^2][M]$
	is a linear map
	\[
	I(\cdot,z)\colon W^1\longrightarrow\Hom(W^2,M)\{z\},\qquad
	I(w^1,z)w^2=\sum_{n\in\C}w^1_{(n)}w^2\,z^{-n-1}
	\]
	satisfying the lower truncation property, the $L(-1)$-derivative
	property and the Jacobi identity \cite{FHL,FZ92}. Denote the space of
	such intertwining operators and its dimension by
	$\Ifusion[W^1][W^2][M]$ and $\Nfusion[W^1][W^2][M]$, respectively.
	For homogeneous $w^1,w^2$, we have
	\[
	w^1_{(n)}w^2\in M_{\wt w^1+\wt w^2-n-1}.
	\]
	Hence, for $z_0\in\C^\times$ and a fixed branch of $\log z_0$,
	the evaluation $I(w^1,z_0)w^2$ is well defined in $\overline M$.
	For $z_0=1$ we always take $\log 1=0$.
	
	Recall from \cite{HL1,HL2} that a {\em $P(1)$-intertwining
		operator} of type $\fusion[W^1][W^2][M]$ is a linear map
	$F\colon W^1\o W^2\to\overline M$ satisfying the Jacobi identity in the following form
	\[
	\begin{aligned}
		&x_0^{-1}\delta\left(\frac{x_1-1}{x_0}\right)
		Y_M(v,x_1)F(w^1\o w^2)-x_0^{-1}\delta\left(\frac{1-x_1}{-x_0}\right)
		F(w^1\o Y_{W^2}(v,x_1)w^2)\\
		&\quad=\delta(x_1-x_0)F(Y_{W^1}(v,x_0)w^1\o w^2)
	\end{aligned}
	\]
	for $v\in V$ and $w^i\in W^i$, $i=1,2$. We denote the space of such
	$P(1)$-intertwining operators by $\mathcal M[P(1)]_{W^1W^2}^{M}$.
	
	\subsection{Sheaves of coinvariants}\label{subsec:sheaves}
	
	We recall the definition of the sheaves of coinvariants
	\cite{DGT21,DGT24}. Let $(\pi\colon\mathscr X\to S,P_\bullet,t_\bullet)$
	be a family of pointed curves with formal coordinates $t_i$ at the
	smooth sections $P_i$. Assume that $\mathscr X\setminus P_\bullet$
	is affine over $S$. Working locally on $S$, denote by
	\[
	\mathcal L_{\mathscr X\setminus P_\bullet}(V)
	=H^0\left(\mathscr X\setminus P_\bullet,
	(\mathscr V\o\omega_{\mathscr X/S})
	/\mathrm{Im}\,\nabla\right)
	\]
	the {\em chiral Lie algebra} of $V$, where
	$(\mathscr V,\nabla)$ is the sheaf of vertex algebras
	with its relative connection (see also \cite{FBZ04}). For a section $\sigma$ of
	$\mathcal L_{\mathscr X\setminus P_\bullet}(V)$, let $\sigma_{P_i}$
	be its restriction to the punctured formal disc at $P_i$.
	
	\begin{df}\label{df:coinvariants}
		Let $W^1,\ldots,W^n$ be ordinary $V$-modules
		and let $W^\bullet=W^1\o\cdots\o W^n$. The action of
		$\sigma$ on $W^\bullet\o\mathcal O_S$ is given by
		\begin{equation}\label{eq:chialAction}
			\sigma.(w^1\o\cdots\o w^n)
			=\sum_{i=1}^n w^1\o\cdots\o
			(\sigma_{P_i}.w^i)\o\cdots\o w^n,
		\end{equation}
		where the local class of $v\o t_i^m\,dt_i$ acts on $W^i$
		by $v_{(m)}$. The {\em sheaf of coinvariants} is
		\[
		[W^\bullet]_{(\mathscr X/S,P_\bullet,t_\bullet)}
		=\frac{W^\bullet\o\mathcal O_S}
		{\mathcal L_{\mathscr X\setminus P_\bullet}(V).
			(W^\bullet\o\mathcal O_S)}.
		\]
		Its dual is the {\em sheaf of conformal blocks}
		$\mathscr C(\mathscr X/S,P_\bullet,t_\bullet,W^\bullet)$.
	\end{df}
	
	By the change of coordinates formula \cite{DGT21,DGT24},
	the sheaf of coinvariants is independent, up to canonical
	isomorphism, of the choice of formal coordinates $t_\bullet$
	at the marked sections. We therefore omit $t_\bullet$
	from the notation whenever there is no confusion.
	We also denote these sheaves by $[W^\bullet]$ and
	$\mathscr C(W^\bullet)$, respectively. The formation of
	coinvariants commutes with base change
	\cite[Lemma~4.1.1 and Remark~4.1.2]{DGK25}.
	
	For $n\geq 1$, consider the $(n+1)$-pointed smooth genus-zero curve
	$(\P^1,\z,\infty)$, where $\z=(z_1,\ldots,z_n)$ is an ordered
	$n$-tuple of distinct points on $\mathbb A^1$. Let $x$ be the
	affine coordinate on $\P^1\setminus\{\infty\}$. We take the marked
	points $P_\bullet=(P_1,\ldots,P_n,P_\infty)$ and formal coordinates
	$t_\bullet$ as follows
	\[
	P_i=z_i,\quad t_i=x-z_i\quad (1\leq i\leq n),\qquad
	P_\infty=\infty,\quad t_\infty=x^{-1}.
	\]
	Let $W^1,\ldots,W^n,M$ be ordinary $V$-modules, each with a finite
	composition series, and let $W^\bullet=W^1\o\cdots\o W^n$.
	We attach $W^i$ to $P_i$ for $1\leq i\leq n$ and the contragredient
	module $M'$ to $P_\infty$.
	
	\begin{df}\label{df:rf-actions}
		Let $g\in H^0(\P^1\bs P_\bullet,\mathcal O_{\P^1})
		=\C[x,(x-z_1)^{-1},\ldots,(x-z_n)^{-1}]$.
		For $g\ne 0$, let $\deg g=-\ord_{P_\infty}(g)$ and denote by
		$\iota_\infty(g)=\sum_{m\leq\deg g}g_m x^m$ the Laurent expansion
		of $g$ at $P_\infty$. We let $\deg 0=-\infty$.
		For homogeneous $a\in V$, consider the section
		\[
		\sigma=a\o g(x)\,dx+\mathrm{Im}\,\nabla
		\in\mathcal L_{\P^1\bs P_\bullet}(V)
		=H^0\!\left(\P^1\bs P_\bullet,
		(\mathscr V_{\P^1}\o\omega_{\P^1})/\mathrm{Im}\,\nabla\right).
		\]
		For $m\in\Z$, introduce the following notation
		\begin{align}
			\sigma_{\z}(a,g)&=
			\sum_{i=1}^n\Res_{t_i=0} g(z_i+t_i)Y_{W^i}(a,t_i)\,dt_i\in\End(W^\bullet),\label{eq:rf-sigma}\\
			\theta(a_{(m)})&=(-1)^{\wt a}\sum_{j=0}^{\wt a}
			\frac{(L(1)^ja)_{(2\wt a-m-j-2)}}{j!},\label{eq:rf-theta}
		\end{align}
		where $\sigma_{\z}(a,g)$ is the sum of the local actions at
		$P_1,\ds,P_n$, $Y_{W^i}(a,t_i)$ acts on the $i$th tensor factor,
		and $\theta$ is the anti-involution defining the contragredient
		module \cite{FHL}.
	\end{df}
	The following lemma is a generalization of \cite[Proposition~2.10]{Liu26} to the $(n+1)$-point case. We briefly sketch the proof.
	
	\begin{lm}\label{lem:rf-rel}
		Let $a$ and $g$ vary as in Definition~\ref{df:rf-actions}.
		Then the kernel of the natural projection
		$W^\bullet\o M'\twoheadrightarrow [W^\bullet\o M']_{(\P^1,\z,\infty)}$
		is spanned by the following elements
		\begin{equation}\label{eq:rf-rel}
			\sigma_{\z}(a,g)w^\bullet\o\xi-
			w^\bullet\o\sum_m g_m\theta(a_{(m)})\xi,
			\qquad w^\bullet\in W^\bullet,\quad \xi\in M'.
		\end{equation}
	\end{lm}
	\begin{proof}
		Since $x$ trivializes $\mathscr V$ on $\P^1\bs P_\bullet$,
		the sections $\sigma=a\o g(x)\,dx+\mathrm{Im}\,\nabla$ span
		$\mathcal L_{\P^1\bs P_\bullet}(V)$. Let $w^\bullet=w^1\o\cdots\o w^n\in W^\bullet$ and $\xi\in M'$.
		By the definition of the chiral Lie algebra action in the local
		coordinates $t_i=x-z_i$ and $t_\infty=x^{-1}$ and by
		\eqref{eq:contragredient}, we have
		\[
		\begin{aligned}
			\sigma_{P_i}.w^i
			&=\Res_{t_i=0}g(z_i+t_i)Y_{W^i}(a,t_i)w^i\,dt_i,
			\qquad 1\leq i\leq n,\\
			\sigma_{P_\infty}.\xi
			&=-\sum_{m\leq\deg g}g_m\theta(a_{(m)})\xi,
		\end{aligned}
		\]
		The sum is finite since
		$\deg\theta(a_{(m)})=-\wt a+m+1$. By \eqref{eq:chialAction} and \eqref{eq:rf-sigma}, the
		elements in \eqref{eq:rf-rel} are precisely the elements
		$\sigma.(w^\bullet\o\xi)$, which span $\mathcal L_{\P^1\bs P_\bullet}(V).(W^\bullet\o M')$.
	\end{proof}
	
	Since $\overline M=(M')^*$, we have the natural embedding
	\[
	\mathscr C(W^\bullet\o M')_{(\P^1,\z,\infty)}
	\hookrightarrow (W^\bullet\o M')^*
	\cong \Hom_{\C}(W^\bullet,\overline M),\qquad
	\varphi\longmapsto\Psi,
	\]
	where $\braket*{\xi}{\Psi(w^\bullet)}=\braket*{\varphi}{w^\bullet\o\xi}$
	for all $w^\bullet\in W^\bullet$ and $\xi\in M'$.
	With the notation in Lemma~\ref{lem:rf-rel} and \eqref{eq:contragredient}, the image
	consists of all $\Psi\in\Hom_{\C}(W^\bullet,\overline M)$ satisfying
	\begin{equation}\label{eq:rd-block}
		\Psi(\sigma_{\z}(a,g)w^\bullet)
		=\sum_{m\leq\deg g}g_m a_{(m)}\Psi(w^\bullet), 
	\end{equation}
	where $w^\bullet\in W^\bullet$ and $a,g$ as in
	Lemma~\ref{lem:rf-rel}, and the equality holds in each weight space.
	
	For later use, we recall the identification of three-point conformal
	blocks with intertwining operators (see
	\cite[Proposition~2.12 and \S6.2]{Liu26} and \cite[Proposition~2.10]{GL25}).
	
	\begin{prop}\label{lem:rf-io}
		Let $W^1,W^2,M$ be irreducible ordinary $V$-modules. Then we have
		the following isomorphisms of vector spaces
		\[
		\Ifusion[W^1][W^2][M]\cong
		\mathcal M[P(1)]_{W^1W^2}^{M}\cong
		\mathscr C(M'\o W^1\o W^2)_{(\P^1,\infty,1,0)}.
		\]
		The maps $I\mapsto F\mapsto\varphi_F$ are given by
		\[
		\braket*{\varphi_F}{\xi\o w^1\o w^2}
		=\braket*{\xi}{F(w^1\o w^2)}
		=\braket*{\xi}{I(w^1,1)w^2}.
		\]
	\end{prop}
	
	The inverse of the first isomorphism sends $F$ to the intertwining
	operator $I$ given, for homogeneous $w^1$ and $w^2$, by
	\begin{equation}\label{eq:recover-I}
		I(w^1,z)w^2=\sum_{\alpha\in\C}
		z^{\alpha-\wt w^1-\wt w^2}\pi_\alpha F(w^1\o w^2).
	\end{equation}
	
	\subsection{Factorization and formal sewing}\label{subsec:sewing-results}
	
	The factorization and sewing theorems for integrable highest weight
	modules over affine Lie algebras were proved by Tsuchiya, Ueno and
	Yamada \cite{TUY}. For VOAs, see Damiolini, Gibney and Tarasca
	\cite{DGT24} and Damiolini, Gibney and Krashen \cite{DGK22,DGK25}.
	We state the results we need and prove them in
	Subsection~\ref{subsec:nodal-sewing}. Throughout this subsection,
	$V$ is rational of CFT type, its irreducible admissible modules
	are $C_1$-cofinite, and the insertions are ordinary $V$-modules.
	
	Let $(X_0,P_\bullet,t_\bullet)$ be a stable pointed curve of genus
	zero with one node $Q$ and let $\eta\colon\widetilde X_0\to X_0$ be its
	normalization. Write $\eta^{-1}(Q)=\{Q_+,Q_-\}$ and choose formal
	coordinates $s_\pm$ at $Q_\pm$. Assume that $X_0\setminus P_\bullet$
	is affine. As before, we write $[W^\bullet]_{X_0}$ for the space of
	coinvariants at $(X_0,P_\bullet,t_\bullet)$ and suppress the points
	and coordinates on $\widetilde X_0$ as well. For $M\in\mathscr W$,
	let $\vac^{M(d)}$ be the element of $M(d)\o M(d)^*$ corresponding
	to the identity map of $M(d)$.
	
	The factorization theorem of \cite[Theorem~7.0.1]{DGT24} was stated
	for rational $C_2$-cofinite VOAs. For a separating node in genus
	zero we have the following result.
	
	\begin{thm}[Factorization]
		\label{thm:nodal}
		The map $w^\bullet\mapsto\bigoplus_{M\in\mathscr W}w^\bullet\o\vac^{M(0)}$
		induces an isomorphism
		\begin{equation}\label{eq:nodal}
			[W^\bullet]_{X_0}\xrightarrow{\ \sim\ }
			\bigoplus_{M\in\mathscr W}
			[W^\bullet\o M\o M']_{\widetilde X_0},
		\end{equation}
		where $M$ and $M'$ are attached to $Q_+$ and $Q_-$, respectively.
	\end{thm}
	
	Let $q$ be a formal parameter, $R=\C[\![q]\!]$ and
	$S=\operatorname{Spec}R$. Consider the smoothing
	$\mathscr X\to S$ of $X_0$ obtained by sewing the two branches at $Q$
	with the relation $s_+s_-=q$, as in \cite[\S8.1]{DGT24} and
	\cite[\S4.3]{DGK25}. The normalization with its two additional
	markings is extended trivially over $S$. Denote by
	$[W^\bullet[\![q]\!]]_{\mathscr X}$ the formal coinvariants, i.e., the
	inverse limit of the coinvariants over $R/(q^{m+1})$ for $m\ge0$
	\cite[Definition~4.2.1]{DGK25}.
	
	We will use the following criterion for coherence.
	
	\begin{prop}[cf.\ {\cite[Proposition~4.3.4]{DGK25}}]\label{prop:coherence}
		If $[W^\bullet]_{X_0}$ is finite dimensional, the sheaves of formal
		coinvariants on the smoothing and on the trivial deformation of the
		normalization with the two additional insertions in
		\eqref{eq:nodal}, summed over $M\in\mathscr W$, are coherent over $S$.
	\end{prop}
	
	In the rational case the insertion at the two preimages of the node
	in \cite{DGK25} is the direct sum of $M\o M'$ over
	$M\in\mathscr W$ by \cite[Lemma~6.1.1]{DGT24}. By \cite[Theorem~5.0.3]{DGK25}, $V$ satisfies
	the smoothing property if and only if the mode transition algebras
	$\mathfrak A_d(V)$ admit strong identity elements for all $d\ge0$.
	Rationality implies the latter condition
	\cite[Remark~3.4.6]{DGK25}. See also \cite{DGK24,GL26} for the
	relation between strong identities and the representation theory
	of $V$. It was proved in \cite[Theorem~B]{AL26b} that the simple
	affine VOA $L_k(\g)$ satisfies the strong identity condition for
	any admissible level $k$.
	
	Combining smoothing with Theorem~\ref{thm:nodal}, we obtain the
	following version of the sewing theorem of \cite[Theorem~8.5.1]{DGT24}.
	
	\begin{thm}[Formal sewing]\label{thm:sew-formal}
		Suppose that the two sheaves in Proposition~\ref{prop:coherence}
		are coherent. Then the map
		\[
		w^\bullet\longmapsto\bigoplus_{M\in\mathscr W}w^\bullet\o
		\sum_{d\ge0}\vac^{M(d)} q^d
		\]
		induces an isomorphism of $R$-modules
		\begin{equation}\label{eq:sew-formal}
			[W^\bullet[\![q]\!]]_{\mathscr X}\xrightarrow{\ \sim\ }
			\bigoplus_{M\in\mathscr W}
			[W^\bullet\o M\o M']_{\widetilde X_0}[\![q]\!].
		\end{equation}
		Its reduction modulo $q$ is the isomorphism \eqref{eq:nodal}.
	\end{thm}
	

	\section{Formal factorization in genus zero}\label{sec:rf}
	
	Throughout Sections~\ref{sec:rf}--\ref{sec:conclude}, let $V$ be
	as in Theorem~\ref{thm:goal}. In other words, $V$ is a CFT-type rational VOA, such that all the irreducible modules in $\mathscr W=\{V=M^0,M^1,\ds, M^N\}$ are $C_1$-cofinite. 
	
	We first generalize the formal factorization in genus
	zero without assuming $C_2$-cofiniteness. For a related argument for
	admissible affine VOAs, see \cite{AL26a}.
	
	\subsection{Finite-dimensionality of coinvariants}
	
	For $n\ge1$, let $\z=(z_1,\ldots,z_n)$ be an element in the ordered
	configuration space
	\[
	S=\Conf_n(\C)
	=\{(z_1,\ldots,z_n)\in\C^n\mid z_i\ne z_j
	\text{ for }1\le i<j\le n\}.
	\]
	
	With the notation in Subsection~\ref{subsec:sheaves}, we
	let $W^1,\ldots,W^n,M$ be finite direct sums of irreducible
	$V$-modules and let $W^\bullet=W^1\o\cdots\o W^n$. Consider the family
	$\pi\colon\mathscr X=\P^1\times S\to S$ with marked sections
	$P_\bullet=(P_1,\ldots,P_n,P_\infty)$ and formal coordinates $t_\bullet$
	given as follows
	\[
	P_i(\z)=(z_i,\z),\quad t_i=x-z_i\quad (1\le i\le n),\qquad
	P_\infty(\z)=(\infty,\z),\quad t_\infty=x^{-1}.
	\]
	We attach $W^i$ to $P_i$ for $1\le i\le n$, and attach the contragredient
	module $M'$ to $P_\infty$. The {\em sheaf of coinvariants} on
	$\Conf_n(\C)$ is
	\[
	[W^\bullet\o M']_{(\mathscr X/S,P_\bullet,t_\bullet)}
	:=\frac{W^\bullet\o M'\o\mathcal O_S}
	{\mathcal L_{\mathscr X\setminus P_\bullet}(V).
		(W^\bullet\o M'\o\mathcal O_S)}.
	\]
	
	We write $[W^\bullet\o M']$ for this sheaf. Recall that it does not depend on the choice of local coordinates $t_\bullet$ \cite[Section 8]{DGT21}. For $\z\in\Conf_n(\C)$, denote by
	$[W^\bullet\o M']_{(\P^1,\z,\infty)}$
	the fiber of this sheaf at $\z$. Its linear dual
	\[
	\mathscr C(W^\bullet\o M')_{(\P^1,\z,\infty)}
	:=[W^\bullet\o M']_{(\P^1,\z,\infty)}^*
	\]
	is the space of conformal blocks.
	
	For the following lemma, see the proof of
	\cite[Proposition~6.1.3]{NT05}. The same calculation applies to
	\eqref{eq:rf-rel} over $\mathcal O_S$ without assuming that $V$ is
	$C_2$-cofinite. For the general construction, see \cite{DGT21}.
	
	\begin{lm}\label{lem:rf-connection}
		The following operators
		\[
		D_i=\partial_{z_i}+L(-1)^{(i)},\qquad 1\leq i\leq n,
		\] induce an integrable connection on the sheaf of coinvariants
		$[W^\bullet\o M']$ on $S$, where $L(-1)^{(i)}$ acts on the $i$th
		tensor factor of $W^\bullet$.
	\end{lm}
	
	The following proposition generalizes Nahm's reduction
	argument \cite{Nahm} to coinvariants on $\P^1$ with an arbitrary
	number of marked points. For similar reductions, see also
	\cite[Theorem~3.9]{CL26}.
	
	\begin{prop}\label{lem:rf-free}
		Assume that $W^1,\ldots,W^n$ and $M'$ are $C_1$-cofinite.
		Then $[W^\bullet\o M']$ is locally free of finite rank on
		$\Conf_n(\C)$. In particular,
		$\dim\mathscr C(W^\bullet\o M')_{(\P^1,\z,\infty)}$
		is independent of $\z$.
	\end{prop}
	\begin{proof}
		Since $\Ord(V)$ is semisimple and coinvariants commute with finite
		direct sums in each factor, we may assume that $W^1,\ds,W^n$ and
		$M'$ are irreducible.
		By $C_1$-cofiniteness, there exist finite-dimensional graded subspaces
		$N^i\subseteq W^i$ and $N^\infty\subseteq M'$ such that
		\[
		W^i=N^i+C_1(W^i)\quad (1\le i\le n),\qquad
		M'=N^\infty+C_1(M').
		\]
		For a subspace
		$N\subseteq W^\bullet\o M'$, we let $[N]$ be the $\mathcal O_S$-submodule
		spanned by the equivalence classes $[u]$ for all $u\in N$. 
		We first show that
		\[
		[W^\bullet\o M']=[N^1\o\cdots\o N^n\o N^\infty].
		\]
		Let $w^\bullet=w^1\o\cdots\o w^n\in W^\bullet$, where $w^i\in W^i(d_i)$, and
		let $\xi\in M'(d_\infty)$. Then $d_1,\ds, d_n,d_\infty\geq 0$ and $w^\bullet\o\xi$ is a general spanning element of $W^\bullet\o M'$. 
		We use induction on
		$p=d_1+\cdots+d_n+d_\infty$ to show that $[w^\bullet\o\xi]$ belongs
		to $[N^1\o\cdots\o N^n\o N^\infty]$. 
		
		The case $p=0$ is clear. Let $p\ge1$.
		By Definition~\ref{df:cofiniteness}, it suffices to consider a
		spanning element $w^\bullet\o\xi$ such that either $w^i\in C_1(W^i)$
		for some $1\le i\le n$ or $\xi\in C_1(M')$.
		
		First, we consider the case when $w^i\in C_1(W^i)$ for some $1\leq i\leq n$.
		Without loss of generality, assume $w^1=a_{(-1)}u$, where
		$a\in V_l$, $l>0$, and $u\in W^1$ is homogeneous.
		
		Consider the particular section $\sigma=a\o (x-z_1)^{-1}\,dx+\mathrm{Im}\,\nabla$
		of the chiral Lie algebra $\mathcal L_{\mathscr X\setminus P_\bullet}(V)$.
		The restrictions of $\sigma$ at the marked points act as follows
		\[
		\sigma_{P_1}.u=a_{(-1)}u,\qquad
		\sigma_{P_i}.w^i=\sum_{k\ge0}\frac{(-1)^k }
		{(z_i-z_1)^{k+1}}a_{(k)}w^i, \qquad 2\le i\le n. 
		\]
		By \eqref{eq:rf-rel}, $\sigma_{P_\infty}.\xi
		=-\sum_{k\ge0}z_1^k\theta(a_{(-k-1)})\xi$. 
		Then by \eqref{eq:chialAction}, in the sheaf of coinvariants we have
		\[
		\begin{aligned}
			[a_{(-1)}u\o w^2\o\cdots\o w^n\o\xi]
			&=-\sum_{i=2}^n[u\o w^2\o\cdots\o
			(\sigma_{P_i}.w^i)\o\cdots\o w^n\o\xi]\\
			&\quad-[u\o w^2\o\cdots\o w^n\o
			(\sigma_{P_\infty}.\xi)].
		\end{aligned}
		\]
		Since $\deg a_{(k)}w^i=l-k-1+d_i$ and
		$\deg\theta(a_{(-k-1)})\xi=-l-k+d_\infty$ for $k\ge0$, and $d_1=\deg(a_{(-1)}u)=l+\deg (u)$,
		each summand on the
		right-hand side has total degree less than $d_1+\ds +d_n+d_\infty=p$. Then by the induction hypothesis, $ [a_{(-1)}u\o w^2\o\cdots\o w^n\o\xi]\in [N^1\o\cdots\o N^n\o N^\infty]$. 
		
		It remains to consider $\xi=a_{(-1)}u\in C_1(M')$, where
		$a\in V_l$, $l>0$, and $u\in M'$ is homogeneous. Then
		$d_\infty=l+\deg(u)$.  Consider the following section 
		\begin{equation}\label{eq:rf-infinity}
			\tau= (-1)^l\sum_{j=0}^l\frac{L(1)^ja}{j!}\o
			(x-c)^{2l-1-j}\,dx+\mathrm{Im}\,\nabla\in \mathcal L_{\mathscr X\setminus P_\bullet}(V),
			\qquad c\in\C.
		\end{equation}
		In view of \eqref{eq:rf-rel}, the section $b\o x^m\,dx+\mathrm{Im}\,\nabla$ acts on $M'$ at $P_\infty$ by $ -\theta(b_{(m)})$. Hence the highest powers of $x$ in
		\eqref{eq:rf-infinity} act as $-\theta^2(a_{(-1)})=-a_{(-1)}$
		on $M'$ at $P_\infty$. On the other hand, each lower power
		of $x$ in \eqref{eq:rf-infinity} corresponds to a mode of degree less than $l$. Thus $\tau_{P_\infty}.u=-a_{(-1)}u+\xi'$,
		where $\xi'\in\bigoplus_{r<d_\infty}M'(r)$.  By \eqref{eq:chialAction} again, we have
		\[
		[w^\bullet\o a_{(-1)}u]
		=\sum_{i=1}^n[w^1\o \cdots\o (\tau_{P_i}.w^i)
		\o\cdots\o w^n\o u]+[w^\bullet\o\xi'].
		\]
		Since the section \eqref{eq:rf-infinity} is regular at each $P_i$,
		we have
		\[
		\tau_{P_i}.w^i=\sum_{j=0}^l\sum_{k\geq 0}
		\la_{j,k}^{i}(L(1)^ja)_{(k)}w^i,\qquad \la_{j,k}^{i}\in\mathcal O_S.
		\]
		Since $L(1)^ja\in V_{l-j}$, the total degree of each nonzero
		summand in $w^1\o\cdots\o(\tau_{P_i}.w^i)\o\cdots\o w^n\o u$
		is $d_1+\ds+d_n+\deg(u)+l-j-k-1=p-j-k-1<p$.
		Then by the induction hypothesis, we have
		$[w^\bullet\o a_{(-1)}u]\in [N^1\o\cdots\o N^n\o N^\infty]$.
		Since $N^i$, $1\leq i\leq n$, and $N^\infty$ are all
		finite-dimensional, $[W^\bullet\o M']$ is coherent.
		
		By Lemma~\ref{lem:rf-connection}, the coherent sheaf
		$[W^\bullet\o M']$ admits an integrable connection. Since $S$ is
		smooth over $\C$, it follows that $[W^\bullet\o M']$ is locally
		free of finite rank. Since $S$ is connected, its rank is constant.
		Hence $\dim\mathscr C(W^\bullet\o M')_{(\P^1,\z,\infty)}$ is
		independent of $\z$.
	\end{proof}
	
	\subsection{The universal conformal block and its restricted dual}\label{sec:cycles-restricted}
	Let $W^1,\ldots,W^n\in\mathscr W$ and $W^\bullet=W^1\o\cdots\o W^n$.
	Fix $\z=(z_1,\ldots,z_n)\in\Conf_n(\C)$.
	For $\lambda\in(W^\bullet)^*$ and $A\in\End(W^\bullet)$, we write
	$\lambda A=\lambda\circ A$. Note that $(W^\bullet)^*$
	is a right module over the chiral Lie algebra
	$\mathcal L_{\P^1\bs P_\bullet}(V)$, where
	$\sigma=a\o g(x)\,dx+\mathrm{Im}\,\nabla$ acts by
	$\lambda.\sigma=\lambda\sigma_{\z}(a,g)$ \eqref{eq:rf-sigma}.
	
	\begin{df}\label{df:T}
		With notation as above, for any nonnegative integer $D$, let
		\begin{equation}\label{eq:T}
			\begin{aligned}
				\mathcal T_D(W^\bullet)
				&=\{\lambda\in(W^\bullet)^*:\lambda\sigma_{\z}(a,g)=0
				\text{ if }\deg g+1-\wt a<-D\},\\
				\mathcal T(W^\bullet)&=\bigcup_{D\geq0}\mathcal T_D(W^\bullet),
			\end{aligned}
		\end{equation}
		where $a$ and $g$ vary as in \eqref{eq:rf-sigma}.
		For fixed $\z$ and $W^\bullet$, we write $\mathcal T_D$ and
		$\mathcal T$ for $\mathcal T_D(W^\bullet)$ and $\mathcal T(W^\bullet)$,
		respectively.
	\end{df}
	
	The space $\mathcal T$ is a multipoint analogue of Li's weak module $D(W)$
	\cite[Definition~2.4]{Li99}, with the additional
	requirement that for each $\lambda\in\mathcal T$ the degree bound
	$D$ in \eqref{eq:T} is independent of $a$.
	
	For $\lambda\in\mathcal T_D$, homogeneous $a\in V$ and $m\in\Z$, let
	\[
	\lambda R(a,m)=\lambda\sigma_{\z}(a,g),\qquad
	\text{where}\quad \iota_\infty(g)=x^m+\sum_{k+1-\wt a<-D}c_kx^k.
	\]
	For $m\geq0$, we take $g=x^m$. For $m<0$, we may take a linear
	combination of $(x-z_1)^{-s}$, $s\geq1$, whose expansions at
	$P_\infty$ start with $x^{-s}$.
	
	We first show that $\mathcal T$ has a weak $V$-module structure induced by the right action $R(a,m)$. 
	
	\begin{lm}\label{lem:rd-modes}
		The right action of $R(a,m)$ on $\mathcal T$ is well defined.
		With the notation in \eqref{eq:rf-sigma}, for $\lambda\in\mathcal T_D$
		we have
		\begin{equation}\label{eq:rd-approx}
			\lambda\sigma_{\z}(a,g)=\sum_{m\leq\deg g}g_m\lambda R(a,m),\qquad
			\lambda R(a,m)=0\quad\text{if }m+1-\wt a<-D.
		\end{equation}
		Moreover, for $w^\bullet\in W^\bullet$, the following series
		\begin{equation}\label{eq:rd-one}
			\braket*{\lambda}{Y_{W^i}(a,t_i)w^\bullet}\quad \mathrm{and}\quad
			\sum_{m\in\Z}\braket*{\lambda R(a,m)}{w^\bullet}x^{-m-1}
		\end{equation}
		are the expansions at $P_i$ and $P_\infty$, respectively, of the
		same rational function $F_a(x;w^\bullet)$ on $\P^1$ with only possible poles at
		$P_\bullet$.
	\end{lm}
	\begin{proof}
		By \eqref{eq:T}, $\lambda R(a,m)$ is independent
		of the choices of $g$ and $D$, and we have \eqref{eq:rd-approx}.
		For $b,f$ as in \eqref{eq:rf-sigma}, by the commutator formula of vertex operators, we have
		\begin{equation}\label{eq:rd-comm}
			[\sigma_{\z}(a,g),\sigma_{\z}(b,f)]
			=\sum_{j\geq0}\frac{1}{j!}\sigma_{\z}(a_{(j)}b,g^{(j)}f).
		\end{equation}
		For each nonzero summand, we have
		\[
		\deg(g^{(j)}f)+1-\wt(a_{(j)}b)
		\leq(\deg g+1-\wt a)+(\deg f+1-\wt b).
		\]
		Thus $\lambda\sigma_{\z}(a,g)\sigma_{\z}(b,f)=0$ for
		$\deg f+1-\wt b$ sufficiently small. Hence $\lambda R(a,m)\in\mathcal T$.
		
		For $w^\bullet\in W^\bullet$, let
		\begin{equation}\label{eq:Fa}
			F_a(x;w^\bullet)=\sum_{i=1}^n\sum_{j\geq0}
			\frac{\braket*{\lambda}{a_{(j)}^{(i)}w^\bullet}}{(x-z_i)^{j+1}}
			+\sum_{m<0}\braket*{\lambda R(a,m)}{w^\bullet}x^{-m-1},
		\end{equation}
		where $a_{(j)}^{(i)}$ acts on the $i$th tensor factor of $W^\bullet$.
		The two sums are finite by lower truncation and \eqref{eq:rd-approx},
		respectively. Hence $F_a(x;w^\bullet)$ is a rational function in $x$.
		
		With the notation in Definition~\ref{df:rf-actions}, for any $g\in H^0(\P^1\bs P_\bullet,\mathcal O_{\P^1})$, write
		$\iota_\infty(g)=\sum_{m\leq\deg g}g_m x^m$ and
		$\iota_\infty(F_a(x;w^\bullet))=\sum_{k\in\Z}(F_a)_k(w^\bullet) x^k$.
		By the residue sum formula for $\P^1$, we have
		\[
		\sum_{i=1}^n\Res_{P_i}g(x)F_a(x;w^\bullet)\,dx
		=-\Res_{P_\infty}g(x)F_a(x;w^\bullet)\,dx
		=\sum_{m\leq\deg g}g_m(F_a)_{-m-1}(w^\bullet),
		\]
		where the last sum is the coefficient of $x^{-1}$ in
		$\iota_\infty(g)\iota_\infty(F_a(x;w^\bullet))$, since $t_\infty=x^{-1}$ and
		$dx=-t_\infty^{-2}\,dt_\infty$.
		
		First, let $g=x^m$ with $m\geq0$. Since $g$ is regular at $P_i$,
		only the principal part of $F_a(x;w^\bullet)$ at $P_i$ contributes
		to the residue at $P_i$. Then by \eqref{eq:rf-sigma},
		\eqref{eq:rd-approx} and \eqref{eq:Fa}, we have
		\begin{align*}
			(F_a)_{-m-1}(w^\bullet)
			&=-\Res_{P_\infty}x^mF_a(x;w^\bullet)\,dx=\sum_{i=1}^n\Res_{t_i=0}(z_i+t_i)^m F_a(z_i+t_i;w^\bullet)\,dt_i\\
			&=\sum_{i=1}^n\sum_{j=0}^m\binom{m}{j}z_i^{m-j}
			\braket*{\lambda}{a_{(j)}^{(i)}w^\bullet}=\braket*{\lambda}{\sigma_{\z}(a,x^m)w^\bullet}\\
			&=\braket*{\lambda R(a,m)}{w^\bullet}.
		\end{align*}
		On the other hand, for $m<0$, the equality $(F_a)_{-m-1}(w^\bullet)=\braket*{\lambda R(a,m)}{w^\bullet}$
		follows from \eqref{eq:Fa}. This proves the assertion at
		$P_\infty$. Hence $ \sum_{m\in\Z}\braket*{\lambda R(a,m)}{w^\bullet}x^{-m-1}$ is the expansion of $F_a(x;w^\bullet)$ at $P_\infty$. 
		Finally, let $g=(x-z_i)^{-s}$ for $s\geq1$. By the expansion
		at $P_\infty$, \eqref{eq:rd-approx} and the residue sum formula,
		we have
		\[
		\Res_{t_i=0}t_i^{-s}F_a(z_i+t_i;w^\bullet)\,dt_i
		=\braket*{\lambda}{a_{(-s)}^{(i)}w^\bullet}. 
		\]
		This shows that $ \braket*{\lambda}{Y_{W^i}(a,t_i)w^\bullet}=\sum_{s\in \Z} \braket*{\lambda}{a_{(-s)}^{(i)}w^\bullet} t_i^{s-1} $ is the expansion of $F_a(x;w^\bullet)$ at $P_i $. 
	\end{proof}
	
	\begin{lm}\label{lem:rd-two}
		Let $a,b\in V$ be homogeneous, $\lambda\in\mathcal T$ and
		$w^\bullet\in W^\bullet$. Then there exists a rational function
		$F_{a,b}(x_1,x_2)$ with poles only at the marked points and along
		$x_1=x_2$ such that the following hold.
		\begin{enumerate}
			\item In the expansions at infinity in powers of $x_2/x_1$ and
			$x_1/x_2$, the coefficients of $x_1^{-m-1}x_2^{-k-1}$ are
			\begin{equation}\label{eq:rd-coeff}
				\braket*{\lambda R(a,m)R(b,k)}{w^\bullet}
				\quad\text{and}\quad
				\braket*{\lambda R(b,k)R(a,m)}{w^\bullet},
			\end{equation}
			respectively.
			\item The expansion of $F_{a,b}(x_2+s,x_2)$ in powers of $s$ is
			\begin{equation}\label{eq:rd-iterate}
				\sum_{j\in\Z}F_{a_{(j)}b}(x_2;w^\bullet)s^{-j-1},
			\end{equation}
			where $F_{a_{(j)}b}(x_2;w^\bullet)$ is the rational function in
			Lemma~\ref{lem:rd-modes}.
		\end{enumerate}
	\end{lm}
	\begin{proof}
		Let $\lambda\in\mathcal T_D$ and $w^\bullet=w^1\o\cdots\o w^n$.
		Choose $N,L\in\N$ such that $a_{(k)}b=0$ for $k\geq N$ and
		$a_{(k)}w^i=b_{(k)}w^i=0$ for $k\geq L$ and $1\leq i\leq n$.
		Let $P(x)=\prod_{i=1}^n(x-z_i)^L$.
		
		For $1\leq i,j\leq n$, let $x=x_1-z_i$ and $y=x_2-z_j$.
		Consider the following series
		\begin{equation}\label{eq:rd-product}
			P(x_1)P(x_2)(x_1-x_2)^N
			\braket*{\lambda}{Y_{W^i}(a,x)Y_{W^j}(b,y)w^\bullet}.
		\end{equation}
		By the choice of $L$, there are no negative powers of $y$. For
		$i=j$, we may interchange the two vertex operators by locality
		since $x_1-x_2=x-y$. For $i\ne j$, they commute. Hence the series \eqref{eq:rd-product} belongs to $\C[\![x,y]\!]$.
		
		Fix the index $j$.  For $r\geq0$, define $G_{j,r}(x_1)\in\C(x_1)$ by
		\[
		\sum_{r\geq0}G_{j,r}(x_1)y^r
		=P(x_1)P(x_2)(x_1-x_2)^N F_a(x_1;Y_{W^j}(b,y)w^\bullet),
		\]
		where $x_2=z_j+y$ and we apply \eqref{eq:Fa} to each coefficient
		of $Y_{W^j}(b,y)w^\bullet$. By Lemma~\ref{lem:rd-modes}, the
		expansion of $G_{j,r}(x_1)$ at each $P_i$ is the coefficient of
		$y^r$ in \eqref{eq:rd-product}. Hence $G_{j,r}(x_1)$
		is regular on $\A^1$. By \eqref{eq:rd-approx},
		$\deg G_{j,r}\leq\deg P+N+D-\wt a$. Applying the same argument
		with $Y_{W^i}(a,x)$ and $Y_{W^j}(b,y)$ in \eqref{eq:rd-product} interchanged,
		we see that the following polynomial is independent of $i,j$
		\[
		\begin{aligned}
			G_{a,b}(x_1,x_2)
			&=\sum_{r=0}^{\deg P+N+D-\wt b}G_{j,r}(x_1)(x_2-z_j)^r\\
			&=P(x_1)P(x_2)(x_1-x_2)^N F_a(x_1;Y_{W^j}(b,y)w^\bullet). 
		\end{aligned}
		\]
		Consider the following rational function
		\begin{equation}\label{eq:rd-quotient}
			F_{a,b}(x_1,x_2)=\frac{G_{a,b}(x_1,x_2)}{P(x_1)P(x_2)(x_1-x_2)^N}.
		\end{equation}
		For (1), by the definition of $G_{j,r}(x_1)$, we have
		$F_{a,b}(x_1,z_j+y)=F_a(x_1;Y_{W^j}(b,y)w^\bullet)$.
		Then by \eqref{eq:rd-one}, the coefficient of $x_1^{-m-1}$ in the
		expansion of $F_{a,b}(x_1,x_2)$ at $x_1=\infty$ is a rational
		function of $x_2$ whose expansion at $P_j$ is
		$\braket*{\lambda R(a,m)}{Y_{W^j}(b,y)w^\bullet}$.
		Since $\lambda R(a,m)\in\mathcal T$, by Lemma~\ref{lem:rd-modes},
		the expansion of this rational function at $P_\infty$ is
		\[
		\sum_{k\in\Z}\braket*{\lambda R(a,m)R(b,k)}{w^\bullet}x_2^{-k-1}.
		\]
		Hence the coefficient of $x_1^{-m-1}x_2^{-k-1}$ in the expansion of $F_{a,b}(x_1,x_2)$
		in powers of $x_2/x_1$ is the first expression in \eqref{eq:rd-coeff}.
		Interchanging $Y_{W^i}(a,x)$ and $Y_{W^j}(b,y)$ in
		\eqref{eq:rd-product}, we obtain the second expression in
		\eqref{eq:rd-coeff} for the expansion in powers of $x_1/x_2$.
		
		For (2), let $i=j$ and $x=y+s$ in \eqref{eq:rd-product}.
		By weak associativity, we have
		\[
		s^NF_{a,b}(x_2+s,x_2)
		=s^N\braket*{\lambda}{Y_{W^i}(Y(a,s)b,y)w^\bullet}
		\]
		in $\C(\!(y)\!)[\![s]\!]$, where we first multiply by $x^r$ for $r$
		sufficiently large and then cancel $(y+s)^rP(x_2+s)P(x_2)$.
		Comparing the coefficients of $s^{N-j-1}$, by
		Lemma~\ref{lem:rd-modes} we obtain \eqref{eq:rd-iterate}.
	\end{proof}
	
	\begin{prop}\label{prop:rd-weak}
		The space $\mathcal T$ in Definition~\ref{df:T} is a weak $V$-module
		with the vertex operator
		\begin{equation}\label{eq:rd-left}
			Y_{\mathcal T}(a,z)\lambda
			=\sum_{m\in\Z}\lambda R(\Theta_z a,m)z^{m+1},
		\end{equation}
		where $\Theta_z$ is given by \eqref{eq:contragredient}.
	\end{prop}
	\begin{proof}
		For Laurent polynomials $a$ and $b$ with coefficients in $V$,
		we extend $R(a,m)$ and $F_{a,b}(x_1,x_2)$ by linearity.
		Write $Y_{\mathcal T}(a,z)=\sum_{k\in \Z} a^{\mathcal T}_{(k)} z^{-k-1}$. 
		For homogeneous $a\in V$ and $\lambda\in\mathcal T_D$, we have
		\[
		a^{\mathcal T}_{(k)}\lambda  =(-1)^{\wt a}\sum_{j=0}^{\wt a} \frac{1}{j!}\lambda R(L(1)^ja,2\wt a-k-j-2).
		\]
		By \eqref{eq:rd-approx}, $a^{\mathcal T}_{(k)}\lambda=0$ for
		$\wt a-k-1<-D$. By the residue theorem, $\lambda R(\vac,m)
		=\delta_{m,-1}\lambda$. Hence $Y_{\mathcal T}(\vac,z)=\Id_{\mathcal T}$.
		
		Let $x_1=z^{-1}$ and $x_2=y^{-1}$. For $w^\bullet\in W^\bullet$,
		by \eqref{eq:rd-left} and \eqref{eq:rd-coeff}, we have
		\begin{align}
			\braket*{Y_{\mathcal T}(a,z)Y_{\mathcal T}(b,y)\lambda}{w^\bullet}
			&=\sum_{m,k\in\Z}\braket*{\lambda R(\Theta_y b,k)R(\Theta_z a,m)}{w^\bullet}
			z^{m+1}y^{k+1}\notag\\
			&=\iota_{z,y}F_{\Theta_z a,\Theta_y b}(z^{-1},y^{-1}),\label{eq:rd-pair-ab}\\
			\braket*{Y_{\mathcal T}(b,y)Y_{\mathcal T}(a,z)\lambda}{w^\bullet}
			&=\sum_{m,k\in\Z}\braket*{\lambda R(\Theta_z a,m)R(\Theta_y b,k)}{w^\bullet}
			z^{m+1}y^{k+1}\notag\\
			&=\iota_{y,z}F_{\Theta_z a,\Theta_y b}(z^{-1},y^{-1}),\label{eq:rd-pair-ba}
		\end{align}
		where $\iota_{z,y}$ and $\iota_{y,z}$ are the expansions at zero
		in powers of $x_1/x_2=y/z$ and $x_2/x_1=z/y$, respectively.
		On the other hand, by conjugating $Y(a,s)$ by $\Theta_y$,
		we have
		\[
		\Theta_yY(a,s)b
		=Y(\Theta_{y+s}a,(y+s)^{-1}-y^{-1})\Theta_y b.
		\]
		Let $s=z-y$. Then by Lemma~\ref{lem:rd-two}~(2) and
		\eqref{eq:rd-left}, we have
		\begin{equation}\label{eq:rd-pair-iterate}
			\braket*{Y_{\mathcal T}(Y(a,s)b,y)\lambda}{w^\bullet}
			=\iota_{y,s}F_{\Theta_{y+s}a,\Theta_y b}((y+s)^{-1},y^{-1}),
		\end{equation}
		where $\iota_{y,s}$ denotes the expansion in powers of $s/y$.
		
		Hence the pairings in \eqref{eq:rd-pair-ab}, \eqref{eq:rd-pair-ba}
		and \eqref{eq:rd-pair-iterate}
		are the formal expansions of the same rational function
		$F_{\Theta_z a,\Theta_y b}(z^{-1},y^{-1})$ in powers of $y/z$, $z/y$
		and $s/y$, respectively. In view of  \eqref{eq:rd-quotient}, the denominator is a product of powers of
		$z,y,z-y$ and a unit in $\C[\![z,y]\!]$. This proves  the Jacobi identity by 
		\cite[Proposition~3.1.1]{FHL}. 
	\end{proof}
	
	Next, we give a description of $\mathcal T$ using genus-zero conformal blocks.
	
	\begin{lm}\label{lem:rd-ss}
		For any $\lambda\in\mathcal T$, the $V$-submodule generated by
		$\lambda$ is a finite direct sum of irreducible ordinary $V$-modules.
	\end{lm}
	\begin{proof}
		Let $a,b\in V$ be homogeneous. For any vector $\lambda$ in a weak
		$V$-module, by taking the coefficient of $s^{L-m-1}y^{-k-1}$ in
		the weak associativity identity with exponent $L$, we have
		\[
		\sum_{i\geq0}\binom{L-m+i-1}{i}a_{(m-i)}b_{(k+i)}\lambda
		=\sum_{i=0}^L\binom Li(a_{(m-i)}b)_{(k+i)}\lambda.
		\]
		Since $b_{(k)}\lambda=0$ for $k$ sufficiently large, by descending
		induction on $k$ for all $m\in\Z$, $a_{(m)}b_{(k)}\lambda$ is a
		linear combination of $u_{(j)}\lambda$ with
		$\deg u_{(j)}=\deg a_{(m)}+\deg b_{(k)}$. By induction on the
		number of modes, the same holds for any product of modes.
		
		Let $\lambda\in\mathcal T_D$. For $k\in\Z$, let $A_k$ be the
		subspace spanned by all $a^{\mathcal T}_{(m)}\lambda$ with
		$\wt a-m-1=k$. By the proof of Proposition~\ref{prop:rd-weak},
		$A_k=0$ for $k<-D$. Since $a^{\mathcal T}_{(m)}A_k\subseteq
		A_{k+\wt a-m-1}$, the external direct sum
		$\bigoplus_{k\geq-D}A_k$ with $A_k$ in degree $k+D$ is an
		admissible $V$-module (cf.\ \cite[Corollary~3.4]{DY12}).
		By rationality, its image under the addition map is semisimple.
		Since this image is generated by $\lambda$, the assertion follows.
	\end{proof}
	
	For $\z$ and $W^\bullet$ as above, let
	\begin{equation}\label{eq:universal}
		X_{\z}(W^\bullet):=
		\bigoplus_{M\in\mathscr W}
		\mathscr C(W^\bullet\o M')_{(\P^1,\z,\infty)}^*
		\o M .
	\end{equation}
	Since $\mathscr W$ is finite, by Proposition~\ref{lem:rf-free},
	$X_{\z}(W^\bullet)$ is a finite direct sum of irreducible
	$V$-modules. For any such $V$-module $Y$, by Schur's lemma we have
	\begin{equation}\label{eq:rf-represent}
		\Hom_V(X_{\z}(W^\bullet),Y)\cong
		\mathscr C(W^\bullet\o Y')_{(\P^1,\z,\infty)},\qquad
		f\longmapsto\overline f\psi_{\z},
	\end{equation}
	where the {\em universal conformal block} $\psi_{\z}\colon W^\bullet\to\overline{X_{\z}(W^\bullet)}$
	corresponds to $\id_{X_{\z}(W^\bullet)}$ and $\overline f$ is the extension
	to the completions. We extend this construction to finite direct
	sums of irreducible modules by additivity.
	
	\begin{prop}\label{prop:rd-dual}
		The transpose of $\psi_{\z}$ restricts to an isomorphism of
		$V$-modules
		\[
		\psi_{\z}^*\colon X_{\z}(W^\bullet)'\xrightarrow{\simeq}\mathcal T(W^\bullet).
		\]
		Moreover, $\psi_{\z}(W^\bullet)$ projects onto any finite direct
		sum of weight spaces of $X_{\z}(W^\bullet)$.
	\end{prop}
	\begin{proof}
		Let $\xi\in X_{\z}(W^\bullet)'$. Choose $D\in\N$ such that $\xi$
		vanishes on all levels greater than $D$ in each summand of
		\eqref{eq:universal}. Since $\deg\theta(a_{(m)})=m+1-\wt a$,
		by \eqref{eq:rf-rel} and \eqref{eq:T} we have
		$\psi_{\z}^*\xi\in\mathcal T_D(W^\bullet)$.
		By \eqref{eq:rf-theta}, \eqref{eq:rd-left} and $\theta^2=1$, for
		$\lambda\in\mathcal T$ we have
		\begin{equation}\label{eq:rd-inverse}
			\lambda R(a,m)=\theta(a_{(m)})\lambda.
		\end{equation}
		Taking $g$ as in the definition of $R(a,m)$ for this $D$, we obtain
		$(\psi_{\z}^*\xi)R(a,m)=\psi_{\z}^*(\theta(a_{(m)})\xi)$.
		Hence $\psi_{\z}^*$ is a $V$-module map.
		
		Let $i\colon B=\ker\psi_{\z}^*\hookrightarrow X_{\z}(W^\bullet)'$ be the inclusion.
		Then $\overline{i'}\psi_{\z}=0$, where $i'\colon X_{\z}(W^\bullet)\to B'$ is the
		contragredient map. By \eqref{eq:rf-represent}, $i'=0$. Hence $B=0$.
		
		Conversely, for $\lambda\in\mathcal T$, let $A$ be the $V$-submodule
		generated by $\lambda$. By Lemma~\ref{lem:rd-ss}, $A^*=\overline{A'}$.
		Let $\Psi\colon W^\bullet\to\overline{A'}$ be given by
		$\braket*{\mu}{\Psi(w^\bullet)}=\braket*{\mu}{w^\bullet}$ for $\mu\in A$.
		By \eqref{eq:rd-approx} and \eqref{eq:rd-inverse}, $\Psi$ satisfies
		\eqref{eq:rd-block}. Then by \eqref{eq:rf-represent},
		$\Psi=\overline f\psi_{\z}$ for some $f\in\Hom_V(X_{\z}(W^\bullet),A')$.
		Taking the transpose, we have $\lambda=\psi_{\z}^*f'(\lambda)$.
		The last assertion follows by duality from the injectivity of
		$\psi_{\z}^*$ on each finite sum of dual weight spaces.
	\end{proof}
	
	\subsection{Nodal factorization and formal sewing}\label{subsec:nodal-sewing}
	
	With the notation in Subsection~\ref{subsec:sewing-results}, let
	$\widetilde X_0=X_+\sqcup X_-$ be the normalization of $X_0$ and
	let $W^\bullet_\pm$ be the tensor product of the modules attached
	to the marked points on $X_\pm$.
	
	In genus zero, the formal factorization and sewing theorems in
	\cite{NT05,DGT24,DGK25} extend to the following case when $V$ is
	rational and all its irreducible modules are $C_1$-cofinite,
	without assuming that $V$ is $C_2$-cofinite.
	
	\begin{thm}[Formal factorization without $C_2$]\label{thm:formal-factorization}
		Let $X_0$ be a stable $n$-pointed rational curve with one node $Q$.
		Attach ordinary $V$-modules $W^1,\ds,W^n$
		to $P_1,\ds,P_n$, respectively. Then for the formal smoothing
		of $X_0$ at $Q$, the two sheaves in Proposition~\ref{prop:coherence}
		are coherent and we have the following canonical isomorphism
		\begin{equation}\label{eq:rf-formal}
			[W^\bullet[\![q]\!]]_{\mathscr X}
			\cong\bigoplus_{M\in\mathscr W}
			\bigl([W^\bullet_+\o M]_{X_+}\o
			[W^\bullet_-\o M']_{X_-}\bigr)[\![q]\!].
		\end{equation}
		In particular, $[W^\bullet[\![q]\!]]_{\mathscr X}$
		is free of finite rank over $R=\C[\![q]\!]$.
	\end{thm}
	\begin{proof}
		We first prove the factorization Theorem~\ref{thm:nodal}. We may
		assume that $W^1,\ds,W^n$ are irreducible.
		By the change of coordinates formula \cite{DGT21,DGT24}, we may
		take $Q_\pm=\infty$ on $X_\pm$ with local coordinate $x^{-1}$.
		Taking the restricted dual of the isomorphism \eqref{eq:universal} and replacing
		$M$ by $M'$, we have the following isomorphism by
		Proposition~\ref{prop:rd-dual}: 
		\begin{equation}\label{eq:rd-top}
			\bigoplus_{M\in\mathscr W}\mathscr C(W^\bullet\o M)_{(\P^1,\z,\infty)}\o M(0)
			\xrightarrow{\ \sim\ }\mathcal T_0(W^\bullet),\qquad
			\varphi\o m\longmapsto
			\bigl(w^\bullet\mapsto\braket*{\varphi}{w^\bullet\o m}\bigr),
		\end{equation}
		where $\mathcal T_0(W^\bullet)$ is defined by \eqref{eq:T} with $D=0$.
		Indeed, let $\lambda\in\mathcal T(W^\bullet)$. By \eqref{eq:rd-approx},
		and \eqref{eq:rd-inverse}, we have
		$\lambda\in\mathcal T_0(W^\bullet)$ if and only if
		$a_{(n)}\lambda=0$ for any mode $a_{(n)}$ with $\deg a_{(n)}<0$.
		
		On each component $X_\pm$, let $\z$ be the tuple of marked points
		other than $Q_\pm$. By \cite[Propositions~3.3.1 and~3.3.2]{DGT24}
		and \eqref{eq:T}, for any $\varphi\in\mathscr C(W^\bullet)_{X_0}$
		and $w^\bullet_\pm\in W^\bullet_\pm$, we have
		\[
		\varphi(\,\cdot\,\o w^\bullet_-)\in\mathcal T_0(W^\bullet_+),\qquad
		\varphi(w^\bullet_+\o\,\cdot\,)\in\mathcal T_0(W^\bullet_-).
		\]
		Since both spaces are finite-dimensional by \eqref{eq:rd-top}
		and Proposition~\ref{lem:rf-free}, we have
		\[
		\mathscr C(W^\bullet)_{X_0}\subseteq
		\mathcal T_0(W^\bullet_+)\o\mathcal T_0(W^\bullet_-).
		\]
		Applying \eqref{eq:rd-top} to $W^\bullet_+$ and $W^\bullet_-$,
		respectively, we have
		\begin{equation}\label{eq:rd-node}
			\begin{aligned}
				&\mathcal T_0(W^\bullet_+)\o\mathcal T_0(W^\bullet_-)\\
				&\quad\cong
				\left(\bigoplus_{M\in\mathscr W}
				\mathscr C(W^\bullet_+\o M)_{X_+}\o M(0)\right)
				\o
				\left(\bigoplus_{N\in\mathscr W}
				N(0)\o\mathscr C(W^\bullet_-\o N)_{X_-}\right)\\
				&\quad\cong
				\bigoplus_{M\in\mathscr W}\bigoplus_{N\in\mathscr W}
				\mathscr C(W^\bullet_+\o M)_{X_+}\o ( M(0)\o N(0))\o 
				\mathscr C(W^\bullet_-\o N)_{X_-}
			\end{aligned}
		\end{equation}
		
		For each $M,N\in\mathscr W$, the degree-zero relations at $Q_+$ and
		$Q_-$ involve only the factor $M(0)\o N(0)$ in \eqref{eq:rd-node}.
		Taking the dual of the quotient in \cite[Step~3(b) of the proof of
		Theorem~7.0.1]{DGT24}, we have
		\[
		\{F\in M(0)\o N(0):(b\o 1-1\o\theta(b))F=0
		\text{ for all }b\in A(V)\}
		\cong\Hom_{A(V)}(M'(0),N(0)),
		\]
		where $\theta$ on $A(V)$ is induced by $e^{L(1)}(-1)^{L(0)}$.
		Then by Schur's lemma, $\Hom_{A(V)}(M'(0),N(0))=0$ unless $N\simeq M'$.
		
		For each $M\in\mathscr W$, let $\{m_i\}$ and $\{m_i^*\}$ be dual
		bases of $M(0)$ and $M'(0)$, respectively. For $N=M'$, the identity
		map of $M'(0)$ corresponds to $\vac^{M(0)}=\sum_i m_i\o m_i^*$.
		Thus under the isomorphism \eqref{eq:rd-node}, the subspace
		$\mathscr C(W^\bullet)_{X_0}\ssq \mathcal T_0(W^\bullet_+)\o\mathcal T_0(W^\bullet_-)$ corresponds to
		\[
		\bigoplus_{M\in\mathscr W}
		\mathscr C(W^\bullet_+\o M)_{X_+}\o \C\vac^{M(0)} \o 
		\mathscr C(W^\bullet_-\o M')_{X_-}
		\]
		Then it follows from the explicit formula of the isomorphism \eqref{eq:rd-top} that we have
		\begin{align*}
			& \bigoplus_{M\in\mathscr W}
			\mathscr C(W^\bullet_+\o M)_{X_+}\o
			\mathscr C(W^\bullet_-\o M')_{X_-}
			\xrightarrow{\ \sim\ }\mathscr C(W^\bullet)_{X_0},\\
			& \varphi_+\o\varphi_-\longmapsto
			\left(w^\bullet_+\o w^\bullet_-\longmapsto
			\sum_i\braket*{\varphi_+}{w^\bullet_+\o m_i}
			\braket*{\varphi_-}{w^\bullet_-\o m_i^*}\right),
		\end{align*}
		where $\varphi_+\o\varphi_-$ belongs to the summand corresponding
		to $M$ and $w^\bullet_\pm\in W^\bullet_\pm$.
		Then the factorization theorem \eqref{eq:nodal} follows from taking the dual of the isomorphism above. 
		
		Next, we prove the coherence of the sheaves of formal coinvariants
		(Proposition~\ref{prop:coherence}). By the factorization theorem and
		Proposition~\ref{lem:rf-free}, we have
		$\dim_{\C}[W^\bullet]_{X_0}<\infty$. Let $w^\bullet_1,\ds,w^\bullet_r
		\in W^\bullet$ be such that $[w^\bullet_1],\ds,[w^\bullet_r]$ form
		a basis of $[W^\bullet]_{X_0}$.
		
		Let $([u_m])_{m\geq0}\in[W^\bullet[\![q]\!]]_{\mathscr X}$,
		where $[u_m]$ is the class of $u_m$ in the space of coinvariants
		over $R/(q^{m+1})$. For $m\geq1$, by \cite[Lemma~4.1.1]{DGK25},
		the kernel of reduction modulo $q^m$ is spanned over $\C$ by
		$q^m[w^\bullet_i]$, $1\leq i\leq r$. Thus by induction on $m$,
		there exist $c_{ij}\in\C$ such that
		\[
		[u_m]=\sum_{i=1}^r\left(\sum_{j=0}^m c_{ij}q^j\right)[w^\bullet_i],
		\qquad m\geq0.
		\]
		Taking the inverse limit, we have
		$[W^\bullet[\![q]\!]]_{\mathscr X}=\sum_{i=1}^r R[w^\bullet_i]$.
		The same argument applies to the right-hand side of \eqref{eq:nodal}
		over the trivial deformation of $\widetilde X_0$. Hence the sheaves
		$[W^\bullet[\![q]\!]]_{\mathscr X}$ and
		$\bigoplus_{M\in\mathscr W}[W^\bullet\o M\o M']_{\widetilde X_0}[\![q]\!]$
		are coherent over $S$.
		
		The formal sewing theorem (Theorem~\ref{thm:sew-formal}) now follows: the sewing map is well defined by \cite[Theorem~5.0.3 and Remark~3.4.6]{DGK25}, and it is an isomorphism by Nakayama's lemma, since its reduction modulo $q$ is given by \eqref{eq:nodal} and both sides are finitely generated over $R$.
	\end{proof}
	
	\subsection{The generic fiber and fusion rules}\label{subsec:fusion-rules}
	
	Let $n\geq3$ and let $c,z_3,\ds,z_n$ be distinct points on $\A^1$.
	Let $W^1,\ds,W^n,M$ be ordinary $V$-modules.
	Let $\mathscr X$ be the blow-up of $\P^1_R$ at $x=c$, $q=0$.
	We attach $W^1,\ds,W^n$ and $M'$ to the proper transforms of the
	sections $z_1=c+q,z_2=c,z_3,\ds,z_n$ and $\infty$, respectively.
	As before, let $W^\bullet=W^1\o\cdots\o W^n$.
	
	On the exceptional component $X_-$ with coordinate $s=(x-c)/q$,
	we have $P_1=1$, $P_2=0$ and $Q_-=\infty$. On $X_+$, the marked
	points are $Q_+=c$, $P_i=z_i$ for $3\leq i\leq n$ and $P_\infty=\infty$.
	The local coordinates at $Q_+$ and $Q_-$ are $s_+=x-c$ and
	$s_-=s^{-1}$, respectively, where $s_+s_-=q$.
	We take $t_1=s-1$, $t_2=s$, $t_i=x-z_i$ for $3\leq i\leq n$
	and $t_\infty=x^{-1}$. Modulo $q^{m+1}$, the trivial deformations
	of $X_\pm\bs\{Q_\pm\}$ are glued to the chart at the node by
	$x=c+s_+$ and $s=s_-^{-1}$, respectively. Thus the formal completion
	of this family is the formal sewing in Subsection~\ref{subsec:sewing-results}.
	
	\begin{lm}\label{lem:rf-lattice}
		Let $K=\C(\!(q)\!)$ and $\z=(c+q,c,z_3,\ds,z_n)\in\Conf_n(K)$.
		Then the generic fiber of $[(W^\bullet\o M')[\![q]\!]]_{\mathscr X}$
		is isomorphic to the quotient of $(W^\bullet\o M')\o_\C K$ by the
		relations in \eqref{eq:rf-rel} for $\z$.
	\end{lm}
	\begin{proof}
		We may assume that $W^1,\ds,W^n,M$ are irreducible since coinvariants are additive in each entry.
		We first show that the coinvariants over $R$ before completion
		are finitely generated. As in the proof of Proposition~\ref{lem:rf-free},
		we use induction on the total degree of $w^\bullet\o\xi$.
		
		For homogeneous $a\in V$, by the change of coordinate $x=c+qs$,
		the section $a\o g(x)\,dx+\mathrm{Im}\,\nabla$ on the generic fiber
		is represented in the $s$-coordinate by
		\begin{equation}\label{eq:rf-scaling}
			a\o q^{1-\wt a}g(c+qs)\,ds.
		\end{equation}
		First, we consider the case when $w^i=a_{(-1)}u$ for some
		$1\leq i\leq n$, where $\wt a>0$ and $u\in W^i$ is homogeneous. Let
		\[
		g(x)=
		\begin{cases}
			q^{\wt a}/(x-z_i),&i=1,2,\\[2pt]
			\displaystyle\frac{1}{x-z_i}
			\left(\frac{x-c}{z_i-c}\right)^{\wt a-1},&3\leq i\leq n.
		\end{cases}
		\]
		For $i=1,2$, the coefficients in \eqref{eq:rf-scaling} are
		$1/(s-1)$ and $1/s$, respectively. For $i\geq3$, the coefficient
		is regular at $s=1,0$ since $z_i\ne c$. In each case the coefficient
		of $t_i^{-1}$ at $P_i$ is $1$. Thus the local action is $a_{(-1)}$
		up to modes of smaller degree. Since $\deg g\leq\wt a-2$, by
		\eqref{eq:rf-rel} all the modes acting on $\xi$ have negative degree.
		
		Now suppose that $\xi=a_{(-1)}u$, where $u\in M'$ is homogeneous
		and $\wt a>0$. We take \eqref{eq:rf-infinity} with $c$ as above.
		By \eqref{eq:rf-scaling}, the power of $q$ in the $j$th term is
		$1-(\wt a-j)+2\wt a-1-j=\wt a$.
		
		By \cite[\S4.4, (11)--(12)]{DGK25}, to extend these sections across
		the node it suffices to check that the coefficient of each term of
		weight $k$ divided by $s_+^{k-1}$ is regular in $s_+,s_-$. Since
		$q=s_+s_-$ and $x-c=s_+$, the quotients for $i=1,2$ are
		$s_-^{\wt a}/(1-s_-)$ and $s_-^{\wt a}$, respectively. For
		$i\geq3$, we obtain $1/((z_i-c)^{\wt a-1}(x-z_i))$.
		For $k=\wt a-j$ in \eqref{eq:rf-infinity}, the quotient is a
		scalar multiple of $s_+^{\wt a}$. Since the sections belong to a
		finite step of the weight filtration of $\mathscr V\o
		\omega_{\mathscr X/R}$, the assertion follows by faithful flatness
		of the completion of the local ring at the node \cite[Tag~00MC]{Stacks}.
		
		In either case, by \eqref{eq:chialAction}, $[w^\bullet\o\xi]$ is
		an $R$-linear combination of classes of smaller total degree.
		Then by the induction hypothesis, the coinvariants are finitely
		generated over $R$.
		
		Since $R$ is complete and Noetherian, by
		\cite[Proposition~4.2.3]{DGK25} the coinvariants are isomorphic
		to their formal completion. Note that the divisor $P_1+\cdots+P_n+P_\infty$
		has degree $2$ on $X_-$ and $n-1$ on $X_+$. Hence it is relatively
		ample over $S$, and $\mathscr X\bs P_\bullet$ is affine over $S$.
		Since $\mathscr X\times_S\operatorname{Spec}K\cong\P^1_K$, then by
		\cite[Lemma~4.1.1]{DGK25} we have
		\[
		[(W^\bullet\o M')[\![q]\!]]_{\mathscr X}\o_R K
		\cong [W^\bullet\o M']_{\mathscr X}\o_R K
		\cong [W^\bullet\o M']_{(\P^1_K,\z,\infty,t_\bullet)}.
		\]
		Since $x-z_i=qt_i$ for $i=1,2$ and $q\in K^\times$, the claim of the Lemma
		follows immediately from the change of coordinates formula
		\cite[\S\S~4.2.1 and~6.3.2]{DGT21} and Lemma~\ref{lem:rf-rel}.
	\end{proof}
	
	We now turn to the fusion rules.
	Let $W^1,W^2$ be ordinary $V$-modules
	and let $W^1\bo W^2=X_{(1,0)}(W^1\o W^2)$ \eqref{eq:universal}.
	Denote by $\psi_{(1,0)}\colon W^1\o W^2\to\overline{W^1\bo W^2}$
	the universal conformal block corresponding to $\id_{W^1\bo W^2}$
	under \eqref{eq:rf-represent}. 
	Then by Proposition~\ref{lem:rf-io} and \eqref{eq:recover-I}, 
	there is a unique $I\in\Ifusion[W^1][W^2][W^1\bo W^2]$ such that
	$I(w^1,1)w^2=\psi_{(1,0)}(w^1\o w^2)$ for all $w^i\in W^i$.
	
	Thus $I$ is the {\em universal} intertwining operator for $W^1\boxtimes W^2$, i.e., for any
	finite direct sum $M$ of irreducible $V$-modules, we have a natural
	isomorphism
	\[
	\Hom_V(W^1\bo W^2,M)\xrightarrow{\ \sim\ }
	\Ifusion[W^1][W^2][M],\qquad f\longmapsto f\circ I.
	\]
	
	\begin{thm}\label{thm:rf}
		Let $W^1,\ds,W^n$ be irreducible $V$-modules. Then for any
		$M\in\mathscr W$, the multiplicity of $M$ in $X_{\z}(W^\bullet)$
		is independent of $\z\in\Conf_n(\C)$.
		Moreover, for $n\geq2$, we have
		\[
		[X_{\z}(W^\bullet):M]
		=[X_{(c,z_3,\ldots,z_n)}
		((W^1\bo W^2)\o W^3\o\cdots\o W^n):M]
		\]
		for any distinct points $c,z_3,\ds,z_n$ on $\A^1$. In particular,
		$\Fu(V)=\bigoplus_{i=0}^N\Z[M^i]$ is a commutative associative
		ring with unit $[V]$ under the following multiplication
		\begin{equation}\label{eq:rf-product}
			[M^i]\cdot[M^j]=\sum_{k=0}^N\Nfusion[M^i][M^j][M^k]\,[M^k].
		\end{equation}
	\end{thm}
	\begin{proof}
		By \eqref{eq:universal} and Proposition~\ref{lem:rf-free},
		$[X_{\z}(W^\bullet):M]=\dim\mathscr C(W^\bullet\o M')_{(\P^1,\z,\infty)}$
		is independent of $\z$. For $n\geq3$, by Lemma~\ref{lem:rf-lattice},
		this is the rank of $[(W^\bullet\o M')[\![q]\!]]_{\mathscr X}$ over $R$.
		In \eqref{eq:rf-formal}, we attach $U$ and $U'$ to $Q_+$ and $Q_-$,
		respectively, where $U\in\mathscr W$. Since $P_1,P_2,Q_-$ are $1,0,\infty$ on $X_-$, respectively, by
		\eqref{eq:rf-formal} and Proposition~\ref{lem:rf-io}, we have
		\[
		[X_{\z}(W^\bullet):M]
		=\sum_{U\in\mathscr W}\Nfusion[W^1][W^2][U]\,
		[X_{(c,z_3,\ldots,z_n)}(U\o W^3\o\cdots\o W^n):M].
		\]
		Since $[W^1\bo W^2:U]=\Nfusion[W^1][W^2][U]$, the assertion
		follows by additivity.
		
		For $n=2$, it suffices to show that $X_{(0)}(W)\cong W$ for any
		finite direct sum $W$ of irreducible $V$-modules. Taking
		$g=x^m$ in \eqref{eq:rd-block}, we see that $\Psi$ commutes with
		all modes, in particular with $L(0)$. Thus $\Psi(W)\subseteq M$
		and the assertion follows from \eqref{eq:rf-represent}.
		
		Let $I\in\Ifusion[V][W][M]$. By the $L(-1)$-derivative property
		and the commutator formula, $I(\vac,z)$ is a constant element
		of $\Hom_V(W,M)$. Since $a=a_{(-1)}\vac$, by the iterate formula
		$I$ is determined by $I(\vac,z)$. Conversely, for any
		$f\in\Hom_V(W,M)$, $fY_W$ is an intertwining operator of the
		above type. Hence $V\bo W\cong W$. By interchanging the two
		marked points together with the modules attached to them, we
		obtain commutativity. Applying the above multiplicity formula
		to the first two and the last two of three marked points,
		respectively, we obtain associativity.
	\end{proof}

	

	\section{Ward identities and formal sewing at a character}\label{sec:ward}
	
	In this section, we first determine all the formal solutions of the
	Ward identities at a character of the $C_2$-algebra
	(Proposition~\ref{prop:complete}). We then compute the generic rank
	of the associated flat connection and show that its restriction to
	$\mathbf x=t\z$ is regular singular at $t=0$ (Lemma~\ref{lem:rank}).
	Finally, we use intertwining operators to prove the formal sewing
	formula for two marked points (Proposition~\ref{prop:sew}).
	
	\subsection{The space of solutions at a character}
	
	\begin{df}\label{df:character}\cite{Zhu96}
		The {\em $C_2$-algebra} $R_V=V/C_2(V)$ is a commutative
		associative algebra with product $\bar a\cdot\bar b=\ol{a_{(-1)}b}$,
		where $\bar a=a+C_2(V)$ for $a\in V$. A unital $\C$-algebra
		homomorphism 
		\begin{equation}\label{eq:Characterp}
			p\colon R_V\to\C
		\end{equation} is called a {\em character} of $R_V$.
		Given such $p$, we write $p(a)=p(\bar a)$ for simplicity. Denote by $\C_p$
		the corresponding one-dimensional $R_V$-module induced by $p$.
	\end{df}
	
	For any finite direct sum $M$ of irreducible $V$-modules, let
	\begin{equation}\label{eq:Fp}
		F_p(M)=(M/C_2(M))\o_{R_V}\C_p,\qquad f_p(M)=\dim F_p(M),
	\end{equation}
	where $R_V$ acts on $M/C_2(M)$ by the $(-1)$st modes. Indeed,
	let $u,a\in V$ and $w\in M$. By the iterate and commutator formulas,
	the associator and the commutator of the $(-1)$st products acting
	on $w$, as well as $(u_{(-2)}a)_{(-1)}w$, belong to $C_2(M)$,
	since the outermost mode in each summand has index at most $-2$.
	By induction on the
	level, the lifts of a homogeneous basis of $M/C_1(M)$ generate
	$M/C_2(M)$ over $R_V$. Hence $f_p(M)\le\dim M/C_1(M)$.
	
	Let $\z=(z_1,\ldots,z_n)\in\Conf_n(\C)$. We attach $W^i\in\mathscr W$
	to $P_i=z_i$ for $1\leq i\leq n$. Let $W^\bullet=W^1\o\cdots\o W^n$
	and let $X_{\z}(W^\bullet)$ be as in \eqref{eq:universal}.
	For $1\leq i\leq n$, we fix homogeneous lifts of a basis of
	$W^i/C_1(W^i)$. We also call the tensor products of these vectors
	the lifts in $W^\bullet$. With the notation in \eqref{eq:rf-sigma}, let
	\[
	H=\sigma_{\z}(\cfv,x)=\sum_i(L(0)^{(i)}+z_i T^{(i)}),\qquad
	\mathfrak j=\spn\{\sigma_{\z}(u,g):u\in V_+,\ \deg g<0\}.
	\]
	A similar definition can be found in \cite{NT05,GLZ26,Liu26}.
	
	\begin{lm}\label{lem:ann}
		Let $\lambda\in(W^\bullet)^*$ be a generalized right eigenvector of $H$.
		Assume that $\lambda\mathfrak j^b=0$ for some $b$ and that there exists
		$B\ge1$ such that $\lambda\sigma_{\z}(u,g)=0$ for all homogeneous
		$u\in V_+$ and all $g$ with $\deg g<-B$.
		Then $\lambda=\psi_{\z}^*\xi$ for some $\xi\in X_{\z}(W^\bullet)'$.
	\end{lm}
	\begin{proof}
		Let $K=\operatorname{Ann}_{(W^\bullet)^*}\mathfrak j$.
		We first show that the classes of the lifts span
		$W^\bullet/\mathfrak j W^\bullet$. As in the proof of
		Proposition~\ref{lem:rf-free}, we use induction on the total level
		of $w^\bullet=w^1\o\cdots\o w^n$, where each $w^i$ is homogeneous.
		It suffices to consider the case when $w^i\in C_1(W^i)$ for some
		$i$. Without loss of generality, assume that $w^1=u_{(-1)}w$,
		where $u\in V_+$ and $w\in W^1$ are homogeneous.
		By \eqref{eq:rf-sigma}, taking $g=(x-z_1)^{-1}$, we have
		$[\sigma_{\z}(u,g)(w\o w^2\o\cdots\o w^n)]=0$
		in $W^\bullet/\mathfrak j W^\bullet$. Since only the modes
		$u_{(j)}$, $j\geq0$, act on the other factors, $[w^\bullet]$ is a
		linear combination of classes of smaller total level. This completes
		the induction. In particular, $\dim K<\infty$.
		
		For any homogeneous $u\in V_+$ and any $g$, by the commutator
		formula we have
		\[
		[H,\sigma_{\z}(u,g)]=\sigma_{\z}(u,(\wt u-1)g-xg').
		\]
		Since $\deg(xg')\leq\deg g$, we have $[H,\mathfrak j]\subseteq
		\mathfrak j$. Thus $KH\subseteq K$. Assume that $\lambda\ne0$.
		Since $\lambda\mathfrak j^b=0$, we may take $m$ maximal
		with $\lambda\mathfrak j^m\ne0$. Then
		$0\ne\lambda\mathfrak j^m\subseteq K$. Let $a_0$ be the least
		real part of the eigenvalues of $H$ on $K$.
		
		Let $P=\sigma_{\z}(u,g)$ and $r=\max(0,\deg g+2)$. We first show
		that $\lambda P\mathfrak j^{b+r}=0$. For $\deg f<0$, each term
		in \eqref{eq:rd-comm} involves a function $g^{(j)}f$ of degree
		at most $\deg g-1$. Thus after taking $r$ successive commutators
		of $P$ with elements of $\mathfrak j$, we obtain an element of
		$\mathfrak j$, since the vacuum terms of degree at most $-2$
		vanish by the residue theorem. Now we commute $P$ to the right
		in $P\mathfrak j^{b+r}$. Each summand with fewer than $r$
		commutators has at least $b$ factors in $\mathfrak j$ on the left,
		whereas a summand with $r$ commutators belongs to $\mathfrak j^{b+1}$.
		Hence $\lambda P\mathfrak j^{b+r}=0$.
		Similarly, for homogeneous $a\in V_+$ and $\deg f$ sufficiently
		small, both $\sigma_{\z}(a,f)$ and $[P,\sigma_{\z}(a,f)]$
		annihilate $\lambda$ on the right. Thus $\lambda P$ also satisfies
		the second condition, possibly with a larger $B$.
		
		Let $a$ be the generalized eigenvalue of $\lambda$ for $H$.
		By the above commutator formula for $H$, the second condition holds
		for all $\lambda H^j$, $j\geq0$, with the same $B$. Hence it
		suffices to consider the terms $g_kx^k$ in $\iota_\infty(g)$ with
		$k\geq-B$. For $k<0$, we approximate $x^k$ as in the definition
		of $R(u,k)$. Since $(\wt u-1)x^k-x(x^k)'=(\wt u-1-k)x^k$,
		the right action corresponding to $x^k$ changes $a$ to $a+k+1-\wt u$.
		
		Since $\lambda\mathfrak j^m\ne0$, we may choose $m$ generators
		of $\mathfrak j$ whose product acts nontrivially on $\lambda$.
		Expanding the rational functions successively at
		$P_\infty$, we choose a nonzero summand. Since $k<0$ and $\wt u\ge1$, the
		real part of the eigenvalue decreases by at least one at each step.
		Hence $\re a\geq a_0$. Let $D\in\N$ be such that
		$D\geq\re a-a_0$. We claim that $\lambda\in\mathcal T_D(W^\bullet)$ as in \eqref{eq:T}.
		
		Indeed, assume that $\lambda\sigma_{\z}(u,g)\ne0$ for some homogeneous
		$u\in V_+$. Then for some $k\leq\deg g$, the summand corresponding
		to $g_kx^k$ is nonzero. Since this summand satisfies both assumptions
		of the lemma, by the argument above, we have
		\[
		a_0\leq\re a+k+1-\wt u\leq\re a+\deg g+1-\wt u.
		\]
		Thus, $\deg g+1-\wt u\geq-D$. Moreover, for $u=\vac$, by the residue theorem
		we have $\sigma_{\z}(\vac,g)=g_{-1}\Id_{W^\bullet}$, which is zero
		if $\deg g<-1$. This proves the claim.
		
		Then by Proposition~\ref{prop:rd-dual}, there exists $\xi\in X_{\z}(W^\bullet)'$ such that $\lambda=\psi_{\z}^*\xi$. Moreover, by \eqref{eq:rd-block}
		and the definition of $H$, we have
		$\psi_{\z}^*(\xi L(0))=(\psi_{\z}^*\xi)H$.
	\end{proof}
	
	Let $t$ be a formal variable.
	For the character $p$ \eqref{eq:Characterp} and $\z$ as above, a $\C$-linear map
	$c(t)\colon W^\bullet\to\sum_{i=1}^r t^{\alpha_i}\C(\!(t)\!)[\log t]$,
	$\alpha_i\in\C$, is called a {\em formal solution} of the Ward
	identities at the character $p$ if
	\begin{equation}\label{eq:full}
		c(t)\sigma_{\z}(u,g)=g_{-1}p(u)t^{\wt u}c(t),\qquad t\partial_t (c(t))=c(t)H,
	\end{equation}
	for all homogeneous $u\in V_+$ and all $g$ as in \eqref{eq:rf-sigma}
	with $\deg g<0$.
	
	\begin{prop}\label{prop:complete}
		With the notation above, we have the following:
		\begin{enumerate}
			\item The quotient of $W^\bullet\o\C(t)$ by the relations in the first
			equation of \eqref{eq:full} has dimension $f_p(X_{\z}(W^\bullet))$ \eqref{eq:Fp}
			over $\C(t)$.
			\item The induced connection $t\partial_t+H$ on this quotient is regular
			singular at $t=0$.
			\item All formal solutions of \eqref{eq:full} at $t=0$ are given by
			\begin{equation}\label{eq:solutions}
				\braket*{c_\phi(t)}{w^\bullet}
				=\sum_a t^a\braket*{\phi}{\pi_a\psi_{\z}(w^\bullet)},
				\qquad \phi\in F_p(X_{\z}(W^\bullet))^*.
			\end{equation}
		\end{enumerate}
	\end{prop}
	\begin{proof}
		For $g=(x-z_i)^{-1}$, we have
		$[\sigma_{\z}(u,g)w^\bullet]=p(u)t^{\wt u}[w^\bullet]$.
		By the same induction argument as in the proof of Lemma~\ref{lem:ann},
		each $[w^\bullet]$ is a $\C[t]$-linear combination of the classes
		of the lifts. In particular, $[Hw^\bullet]$ belongs to the same
		$\C[t]$-span for each lift $w^\bullet$.
		By the commutator formula in Lemma~\ref{lem:ann},
		$t\partial_t+H$ preserves the relations, since the coefficient of $x^{-1}$
		in $(\wt u-1)g-xg'$ is $\wt u\,g_{-1}$. Hence the $\C[\![t]\!]$-span
		of these classes in the quotient over $\C(\!(t)\!)$ is a stable lattice.
		
		With respect to a basis of the lattice, we write
		$t\partial_t c=\sum_{i\ge0}A_it^ic$. Comparing the highest powers of
		$\log t$ at the first exponent in each coset modulo $\Z$, we see
		that this exponent is an eigenvalue of $A_0$. Let $a$ be the
		eigenvalue with least real part in this coset. Let $s=\log t$
		and write $c=\sum_{k\ge0}t^{a+k}c_k(s)$. Comparing the coefficients
		of $t^{a+k}$, we have
		\[
		(\partial_s+a+k-A_0)c_k=\sum_{i=1}^k A_ic_{k-i}.
		\]
		We determine $c_k(s)$ by induction on $k$. Assume that $c_j(s)$
		has been determined for all $j<k$. If $a+k$ is not an eigenvalue
		of $A_0$, then $c_k(s)$ is uniquely determined and its degree does
		not exceed that of the right-hand side. Otherwise, it suffices to
		consider the generalized eigenspace of $A_0$ for $a+k$, since the
		same argument applies to the other generalized eigenspaces. On
		polynomials with coefficients in this space, the operator on the
		left is conjugate to $\partial_s$ by $e^{s(A_0-a-k)}$. Hence it
		is surjective and the dimension of its kernel is the algebraic
		multiplicity of $a+k$. It follows that the degrees of the $c_k(s)$
		are bounded, since there are only finitely many such $k$. Summing
		the multiplicities over all $k$ and all cosets, we see that the
		dimension of the space of formal solutions is the rank of the lattice.
		
		By \eqref{eq:rd-block}, $c_\phi(t)$ in \eqref{eq:solutions} satisfies
		\eqref{eq:full}. By Proposition~\ref{prop:rd-dual}, the map
		$\phi\mapsto c_\phi(t)$ is injective. Conversely, let $\lambda_{a,j}$
		be the coefficient of $t^a(\log t)^j$ in a formal solution of
		\eqref{eq:full}. Then $\lambda_{a,j}(H-a)=(j+1)\lambda_{a,j+1}$ and
		\[
		\lambda_{a,j}\sigma_{\z}(u,g)=g_{-1}p(u)\lambda_{a-\wt u,j}
		\qquad(\deg g<0).
		\]
		Since there are only finitely many lifts, by the above reduction
		the real parts of the exponents are bounded below independently
		of $w^\bullet\in W^\bullet$. Hence
		$\lambda_{a,j}\mathfrak j^b=0$ for $b$ sufficiently large and
		$\lambda_{a,j}\sigma_{\z}(u,g)=0$ for $\deg g\le-2$.
		By Lemma~\ref{lem:ann}, we have
		$\lambda_{a,j}\in\psi_{\z}^*\bigl(X_{\z}(W^\bullet)'\bigr)$,
		where $H$ acts as $L(0)$ by \eqref{eq:rd-block}. Since $L(0)$ is
		semisimple, $\lambda_{a,j}=0$ for $j>0$. Thus the $\lambda_{a,0}$
		correspond to functionals on $X_{\z}(W^\bullet)_a$, which define
		a linear functional $\phi$ on $X_{\z}(W^\bullet)$.
		
		For $s\ge1$, we approximate $x^{-s}$ at $P_\infty$ as in
		Lemma~\ref{lem:rd-modes}. Taking the coefficient of $t^{a+\wt u+s-1}$
		in the first equation of \eqref{eq:full}, we obtain
		\[
		\braket*{\phi}{u_{(-s)}v}=\delta_{s,1}p(u)\braket*{\phi}{v},
		\qquad v\in X_{\z}(W^\bullet)_a,
		\]
		by \eqref{eq:rd-block} and the surjectivity of $\pi_a\psi_{\z}$.
		Indeed, for $k$ sufficiently negative, the degree of $u_{(k)}$
		is too large to contribute to this coefficient. Hence
		$\phi\in F_p(X_{\z}(W^\bullet))^*$, as desired.
	\end{proof}
	
	\subsection{The connection associated to the Ward identities}
	
	Let $\mathbf x=(x_1,\ldots,x_n)$. Over the field $\C(\mathbf x)$,
	consider the following quotient
	\begin{equation}\label{def:Q}
		\Qp(\mathbf x)=W^\bullet\Big/\sum_{\substack{u\in V_+\\\deg g<0}}
		(\sigma_{\mathbf x}(u,g)-g_{-1}p(u))W^\bullet .
	\end{equation}
	As in the proof of Proposition~\ref{prop:complete}, taking
	$g=(x-x_i)^{-1}$, we may write $[w^\bullet]$ as a linear combination
	of the classes of the lifts with coefficients polynomial in
	$(x_i-x_j)^{-1}$, $i\ne j$.
	For $w^\bullet\in W^\bullet$, let
	$\nabla_{\partial_{x_i}}[w^\bullet]=[T^{(i)}w^\bullet]$.
	The commutator with $T^{(i)}$ cancels the derivative due to the
	variation of $x_i$ as a marked point. Hence we obtain the relation
	in \eqref{def:Q} for $\partial_{x_i}g$ with $x$ fixed, where the
	coefficient of $x^{-1}$ is $\partial_{x_i}g_{-1}$. Since the
	$T^{(i)}$ commute, $\nabla$ is flat.
	
	\begin{lm}\label{lem:rank}
		The generic rank of $\Qp(\mathbf x)$ is $f_p(X_{\z}(W^\bullet))$.
		For $\mathbf x=t\z=(tz_1,\ldots,tz_n)$, the matrix of $\nabla_{t\partial_t}$
		on the lifts is $t$ times a polynomial matrix in $t^{-1}$, and the
		induced connection is regular singular at $0$.
	\end{lm}
	\begin{proof}
		The assertion on the matrix follows by applying the above reduction
		to $\sum_i tz_iT^{(i)}$. On $W^\bullet$, we write
		$L(0)=\sum_{i=1}^n L(0)^{(i)}$. By the $L(0)$-conjugation
		formula \cite[\S5.2]{FHL} and \eqref{eq:rf-sigma}, we have
		\[
		t^{L(0)}\sigma_{\z}(u,g)t^{-L(0)}
		=t^{\wt u-1}\sigma_{t\z}(u,g(x/t)).
		\]
		Since the coefficient of $x^{-1}$ in $g(x/t)$ is $tg_{-1}$, the conjugation operation by
		$t^{L(0)}$ sends the relations in \eqref{eq:full} to those in
		\eqref{def:Q} for $\mathbf x=t\z$. By the definition of $H$, we have
		\[
		\nabla_{t\partial_t}[t^{L(0)}w^\bullet]=[t^{L(0)}H w^\bullet].
		\]
		Let $h=h_{W^1}+\cdots+h_{W^n}$. Then $t^{L(0)-h}$ involves only
		integral powers of $t$. By the Leibniz rule, for any
		$w^\bullet(t)\in W^\bullet\o\C(t)$, we have
		\[
		\nabla_{t\partial_t}[t^{L(0)-h}w^\bullet(t)]
		=[t^{L(0)-h}(t\partial_t+H-h\Id)w^\bullet(t)].
		\]
		Thus for each $\z\in\Conf_n(\C)$, by Proposition~\ref{prop:complete}~(1),
		we have
		\[
		\dim_{\C(t)}\Qp(t\z)=f_p(X_{\z}(W^\bullet)).
		\]
		Now regard $z_1,\ds,z_n$ as variables. Then by
		Proposition~\ref{prop:complete}, for each lift $w^\bullet$,
		$[Hw^\bullet]$ belongs to the $\C(\z)[t]$-span of the classes of
		the lifts. Hence by the above identity, the classes
		$[t^{L(0)-h}w^\bullet]$, where $w^\bullet$ runs through the lifts,
		generate a $\C(\z)[\![t]\!]$-lattice stable under $\nabla_{t\partial_t}$.
		Thus the connection is regular singular at $t=0$.
		
		Since only $t^{\pm1}$ and $(z_i-z_j)^{-1}$, $i\ne j$, occur in
		the reduction of $[w^\bullet]$, the lifts generate over the
		coordinate ring of $\Conf_n(\C)$ with $t^{\pm1}$ adjoined.
		By Noetherianity the relations are finitely generated. Specializing
		at each $\z$, we obtain \eqref{def:Q} with $\mathbf x=t\z$.
		By Theorem~\ref{thm:rf}, the rank $f_p(X_{\z}(W^\bullet))$ is
		independent of $\z$ and hence is the generic rank of $\Qp(\mathbf x)$.
	\end{proof}
	
	\subsection{Formal sewing at two marked points}\label{sec:sewing}
	
	Consider the field of fractions $K=\C(c,z_3,\ldots,z_n)$, and let $\z=(c+q,c,z_3,\ldots,z_n)$
	with $t\partial_t q=0$. For each summand $M^{i_\alpha}$ in
	$W^1\bo W^2=\bigoplus_\alpha M^{i_\alpha}$, counted with multiplicity,
	denote by $I_\alpha$ the projection of the universal intertwining
	operator onto $M^{i_\alpha}$. Let
	$\kappa_\alpha=h_{M^{i_\alpha}}-h_{W^1}-h_{W^2}$.
	
	\begin{prop}\label{prop:sew}
		Over $K(t)(\!(q)\!)$, we have the following isomorphism of
		differential modules
		\[
		(\Qp(t\z),\nabla_{t\partial_t})\cong
		\bigoplus_\alpha
		\bigl(\Qp(tc,tz_3,\ldots,tz_n),\nabla_{t\partial_t}+\kappa_\alpha\Id\bigr),
		\]
		where we attach $M^{i_\alpha}$ to $tc$ in the $\alpha$th summand.
	\end{prop}
	\begin{proof}
		Let $w^\bullet=w^1\o w^2\o v$, where $w^1\o w^2$ has total level
		$\ell$ and $v\in\bigotimes_{i\ge3}W^i$. Let $\zeta=tq$.
		By \cite[Definition~2.9]{HL1} and \eqref{eq:recover-I}, we have
		\[
		I_\alpha(w^1,\zeta)w^2\in
		\zeta^{\kappa_\alpha-\ell}M^{i_\alpha}[\![\zeta]\!],\qquad
		I_\alpha(w^1,1)w^2\in\overline{M^{i_\alpha}}.
		\]
		Define a linear map $\Psi=(\Psi_\alpha)_\alpha$ by letting
		\begin{equation}\label{eq:sew}
			\begin{aligned}
				\Psi_\alpha\colon (\Qp(t\z),\nabla_{t\partial_t})
				&\longrightarrow
				\bigl(\Qp(tc,tz_3,\ds,tz_n),\nabla_{t\partial_t}+\kappa_\alpha\Id\bigr),\\
				[w^\bullet]&\longmapsto
				\sum_{k\geq0}(tq)^{k-\ell}
				[\pi_{h_{M^{i_\alpha}}+k}I_\alpha(w^1,1)w^2\o v].
			\end{aligned}
		\end{equation}
		By the grading property, $\Psi_\alpha([w^\bullet])
		=[(tq)^{-\kappa_\alpha}I_\alpha(w^1,tq)w^2\o v]$.
		
		To show that $\Psi_\alpha$ is well defined, by partial fractions
		it suffices to consider \eqref{def:Q} for $g=(x-tz_i)^{-s}$, $s\geq1$.
		
		First, we consider the case when $i=1$. Then
		$g=(x-tc-\zeta)^{-s}$. By the Jacobi identity of intertwining operators \cite{FHL}, we have
		\[
		\begin{aligned}
			&\sum_{j\geq0}\binom{s+j-1}{j}\zeta^j
			u_{(-s-j)}I_\alpha(w^1,\zeta)w^2\\
			&\quad=I_\alpha(u_{(-s)}w^1,\zeta)w^2
			+(-1)^s\sum_{j\geq0}\binom{s+j-1}{j}\zeta^{-s-j}
			I_\alpha(w^1,\zeta)u_{(j)}w^2.
		\end{aligned}
		\]
		By \eqref{eq:rf-sigma}, $\Psi_\alpha$ preserves the relation in
		\eqref{def:Q} for $g=(x-tc-\zeta)^{-s}$, where we expand $g$ in
		powers of $q$ on the left-hand side.
		
		Now assume that $i=2$. Then $g=(x-tc)^{-s}$, and the Jacobi identity becomes
		\[
		u_{(-s)}I_\alpha(w^1,\zeta)w^2
		=\sum_{j\geq0}\binom{-s}{j}\zeta^{-s-j}
		I_\alpha(u_{(j)}w^1,\zeta)w^2+I_\alpha(w^1,\zeta)u_{(-s)}w^2,
		\]
		where $\binom{-s}{j}\zeta^{-s-j}$ is the coefficient of
		$(x-tc-\zeta)^j$ in the expansion of $g$ at $tc+\zeta$.
		
		For $i\ge3$, we apply the Jacobi identity to each term of the
		Taylor expansion of $g$ at $tc$. In all three cases, the actions
		on $v$ and the scalar $g_{-1}p(u)$ remain unchanged. Since each
		coefficient of $q$ is a finite sum, the map
		is well defined over $K(t)(\!(q)\!)$.
		
		Since $T=L(-1)$, by the Jacobi identity and the $L(-1)$-derivative
		property, we have
		\[
		T I_\alpha(w^1,\zeta)w^2-I_\alpha(w^1,\zeta)Tw^2
		=I_\alpha(Tw^1,\zeta)w^2=\partial_\zeta I_\alpha(w^1,\zeta)w^2.
		\]
		In particular, applying $t\partial_t+tcT$ to $I_\alpha(w^1,tq)w^2$ amounts
		to applying $tq\,T^{(1)}+tc(T^{(1)}+T^{(2)})$ to $w^1\o w^2$.
		Since $t\partial_t q=0$, we have
		$t\partial_t(tq)^{-\kappa_\alpha}=-\kappa_\alpha(tq)^{-\kappa_\alpha}$.
		Then by \eqref{eq:sew} and the Leibniz rule, we have
		\[
		(\nabla_{t\partial_t}+\kappa_\alpha\Id)\Psi_\alpha([w^\bullet])
		=\sum_{i=1}^n tz_i\Psi_\alpha([T^{(i)}w^\bullet])
		=\Psi_\alpha\bigl(\nabla_{t\partial_t}[w^\bullet]\bigr),
		\]
		where $tz_1=tc+tq$ and $tz_2=tc$.
		
		It remains to show that $\Psi$ is surjective. Fix a summand
		$\alpha$, choose a basis of $\Qp(tc,tz_3,\ds,tz_n)$ over $K(t)$
		consisting of classes $[y\o v]$ with $y$ homogeneous.
		Let $[y\o v]$ be such a basis element with $y\in M^{i_\alpha}(k)$.
		By Proposition~\ref{prop:rd-dual}, we may choose
		$w=\sum_{\ell\geq0}w_\ell\in W^1\o W^2$, where $w_\ell$ has total
		level $\ell$, such that the projection of $\psi_{(1,0)}(w)$ onto
		$\bigoplus_\beta\bigoplus_{j=0}^k M^{i_\beta}(j)$ is $y$ in the
		$\alpha$th summand and zero in all the other summands.
		Then by \eqref{eq:sew}, the image under $\Psi$ of
		\[
		\sum_{\ell\geq0}(tq)^{\ell-k}[w_\ell\o v]\in
		\Qp(t\z)=\Qp(\mathbf x)\o_{\C(\mathbf x)}K(t)(\!(q)\!)
		\]
		is a power series in $q$ with constant term $[y\o v]$ in the
		$\alpha$th summand and zero constant term in the other summands.
		Since these constant terms form a basis over $K(t)$, the images
		form a basis over $K(t)(\!(q)\!)$. Thus $\Psi$ is surjective.
		By Lemma~\ref{lem:rank}, Theorem~\ref{thm:rf} and the additivity
		of $f_p$, the two sides have the same dimension. Hence $\Psi$ is
		an isomorphism.
	\end{proof}

	
	\section{A uniform bound for intertwining operators}\label{sec:average}
	
	Using the Ward identities and the formal sewing formula in
	Section~\ref{sec:ward}, we prove the following uniform bound for
	the coefficients of intertwining operators.
	
	\begin{thm}\label{thm:main}
		Let $V$ be as in Theorem~\ref{thm:goal}. Assume that for any
		irreducible $V$-module $M$, there exists an irreducible $V$-module
		$N$ such that $\Ifusion[M][N][V]\ne0$. Then for any such pair
		$M,N$, any character $p\colon R_V\to\C$ and any
		$I\in\Ifusion[M][N][V]$, there exists a constant $C$ such that
		\begin{equation}\label{eq:good}
			\braket*{p}{\pi_d I(y,1)x}=0
			\quad\text{if }y\in M(m),\quad x\in N(n),\quad d>m+n+C,
		\end{equation}
		where $C$ may depend on $M,N,p$ and $I$.
	\end{thm}
	
	\subsection{Formal exponents and lattices}\label{sec:exponents}
	
	Let $K$ be a field of characteristic zero and let $\overline K$ be
	its algebraic closure. In our case, $K$ is
	the field of rational functions in the coordinates of the marked
	points. By the Turrittin--Levelt--Hukuhara theorem
	\cite[Theorem~7.5.1]{Ked10}, after extending scalars to $\overline K$
	and letting $u=t^{-1/e}$ for some positive integer $e$, a formal
	differential module at infinity is a direct sum of modules of the
	following form
	\begin{equation}\label{eq:normal}
		\nabla_{t\partial_t}=t\partial_t+(t\partial_t\chi)I_{r_\chi}+A(u),
		\qquad A(u)\in\operatorname{Mat}_{r_\chi}\bigl(\overline K[\![u]\!]\bigr),
	\end{equation}
	where $\chi\in u^{-1}\overline K[u^{-1}]$ and $r_\chi$ is the rank
	of the summand corresponding to $\chi$. We count each exponent
	$\chi$ with multiplicity $r_\chi$. For $\chi=0$, the summand is regular
	singular. The largest slope is the highest power of $t$ occurring
	in the exponents, or zero if all the exponents vanish.
	
	Let $\beta>0$ be a rational upper bound for the slopes. We may choose
	$e$ such that $b=e\beta\in\Z$. Denote by $\phi$ the coefficient of
	$t^\beta$ in $\chi$, where we allow $\phi=0$. By \eqref{eq:normal},
	the standard lattice is stable under $t^{-\beta}\nabla_{t\partial_t}$.
	The eigenvalues of the induced operator on the special fiber are
	$\beta\phi$, counted with multiplicities.
	
	In the following lemma, we allow the derivation to act nontrivially
	on the residue field.
	
	\begin{lm}\label{lem:lattices}
		Let $A$ be a discrete valuation ring with uniformizer $v$ and let
		$\partial$ be a derivation of $A$ such that $\partial v\in v^2 A$.
		Let $P$ be an operator on a vector space over the fraction field of
		$A$ satisfying the Leibniz rule with respect to $\partial$. 
		
		Then the reductions modulo $v$ of any two $P$-stable full lattices have the
		same composition factors with respect to the induced operators.
		In particular, if the induced derivation on the residue field is zero,
		the two operators have the same characteristic polynomial.
	\end{lm}
	\begin{proof}
		The proof is similar to \cite[Theorem~32]{Serre77}.
		Let $L,L'$ be two such lattices. Since $m\partial v/v$ vanishes
		modulo $v$, multiplication by $v^m$ induces an isomorphism between
		the reductions of $L$ and $v^mL$ commuting with the induced operators.
		Thus we may assume that $L\subseteq L'$. By considering two
		consecutive terms in the finite chain $L+v^iL'$ from $L'$ to $L$,
		we may further assume that $vL'\subseteq L\subseteq L'$.
		
		Now $L/vL'$ is a subspace of $L'/vL'$ with quotient $L'/L$,
		whereas $vL'/vL$ is a subspace of $L/vL$ with quotient $L/vL'$.
		Since multiplication by $v$ induces an isomorphism
		$L'/L\cong vL'/vL$ commuting with the induced operators, the
		assertion follows.
	\end{proof}
	
	\begin{lm}\label{lem:partial}
		Let $\mathbf x=t\z=(tz_1,\ldots,tz_n)$ be the coordinates of the
		marked points, and let $K=\C(z_1,\ldots,z_n)$. Let $\Qp(t\z)$ be the
		quotient in \eqref{def:Q} over $K(t)$ equipped with the flat connection
		$\nabla$ in the variables $t,z_1,\ldots,z_n$.
		Let $\eta$ be a $\C$-derivation of $K$ and extend it by
		$\eta t=0$, so that $[\eta,t\partial_t]=0$.
		
		Let $u=t^{-1/e}$ be as in \eqref{eq:normal}. Then there exists an
		$\overline K[\![u]\!]$-lattice $L$ in the differential module
		$\Qp(t\z)\o_{K(t)}\overline K(\!(u)\!)$ such that
		$t^{-\beta}\nabla_\eta L\subseteq L$ and the eigenvalues of the induced
		operator on $L/uL$ are $\eta\phi$, counted with multiplicities.
	\end{lm}
	\begin{proof}
		We extend $\eta$ to $\overline K$ and let $\eta u=0$.
		By \eqref{eq:normal}, we decompose
		$\Qp(t\z)\o_{K(t)}\overline K(\!(u)\!)$ into a direct sum according
		to the distinct exponents $\chi$ of $\nabla_{t\partial_t}$.
		We first show that $\nabla_\eta$ preserves each summand.
		For $\chi_1\ne\chi_2$, let $B$ be the block
		of $\nabla_\eta$ from the $\chi_2$-summand to the $\chi_1$-summand.
		Since $[\nabla_{t\partial_t},\nabla_\eta]=0$, we have
		\[
		t\partial_t B+\bigl(t\partial_t(\chi_1-\chi_2)\bigr)B+A_1B-BA_2=0,
		\] where $A_i$ is the matrix $A(u)$ in \eqref{eq:normal} for $\chi_i$,
		$i=1,2$. If $B\ne0$, the $u$-adic valuation of the second term
		is strictly less than those of the other terms, a contradiction.
		Hence $B=0$.
		
		For each $\chi$, we may choose a logarithmic lattice $L_\chi$ for the regular
		part such that no two eigenvalues of $A(0)$ differ by a nonzero
		element of $\frac1e\Z$. Indeed, consider a direct sum of generalized
		eigenspaces of $A(0)$. Multiplying the lifts of a basis of this
		subspace by $u^{\pm1}$, we obtain another logarithmic lattice since
		the off-diagonal blocks vanish modulo $u$. The new residue is block
		triangular and the corresponding eigenvalues are shifted by $\mp1/e$.
		Repeating this procedure, we may assume that any two eigenvalues
		in the same coset of $\frac1e\Z$ are equal.
		
		With respect to the above basis of $L_\chi$, write
		$\nabla_\eta=\eta+(\eta\chi)I_{r_\chi}+B$.
		By flatness, $t\partial_t B+[A,B]=\eta A$. If the lowest term of $B$ is
		$B_{-m}u^{-m}$ for some $m>0$, then by comparing the coefficients
		of $u^{-m}$, we have $(m/e)B_{-m}+[A(0),B_{-m}]=0$.
		This contradicts the choice of the eigenvalues of $A(0)$. Thus
		$B$ is regular at $u=0$. Since $t^{-\beta}=u^b$ and $\phi$ is the
		coefficient of $u^{-b}$ in $\chi$, for any $v\in L_\chi$ we have
		\[
		t^{-\beta}\nabla_\eta v\equiv(\eta\phi)v\pmod{uL_\chi}.
		\]
		Taking $L=\bigoplus_\chi L_\chi$, we have the assertion.
	\end{proof}
	
	We will use the following lemma to specialize the coefficients $\phi$.
	
	\begin{lm}\label{lem:surface}
		Let $R=K[u,q]_{(u,q)}$, where $K$ is a field of characteristic zero,
		and let $M$ be a vector space over $\operatorname{Frac}(R)$ spanned
		by finitely many elements $e_i$. Let $P$ be an operator on $M$
		satisfying the Leibniz rule with respect to a derivation $\partial$
		preserving $R$ and the ideals $(u),(q)$. Assume that
		\begin{enumerate}
			\item $P e_i$ is an $R[1/u,1/q]$-linear combination of the $e_j$
			for all $i$.
			\item With respect to a fixed basis of $M$, the valuations along
			$u=0$ and $q=0$ of the coordinates of $P^k e_i$, $k\geq0$, are
			bounded below independently of $k$.
		\end{enumerate}
		Then there exists a $P$-stable free full $R$-lattice in $M$.
		For (2), it suffices to find a stable lattice over the completion
		at the generic point of each divisor. We may extend each completed
		field provided that the extended valuation restricts to a positive
		multiple of the original valuation and the derivation preserves the
		valuation ring.
	\end{lm}
	\begin{proof}
		Let $D\in R$ be a nonzero common denominator of the coordinates
		of the $e_i$ in the fixed basis. By (1) and the Leibniz rule, the
		coordinates of $D P^k e_i$ belong to $R[1/u,1/q]$. Since $u,q$
		are distinct primes, by (2) these coordinates belong to
		$u^{-N}q^{-N}R$ for some $N$ independent of $i,k$.
		Thus $\sum_{i,k}R P^k e_i$ is finitely generated over $R$ and stable
		under $P$. Applying the formula $(P^*f)(m)=\partial(f(m))-f(Pm)$
		twice, we see that its double dual is also stable under $P$.
		Since $R$ is a regular local ring of dimension two, the double dual
		is free \cite[Tag~0B3N]{Stacks}.
		
		For the last assertion, we may multiply the lattice by a negative
		power of the original parameter so that it contains all the $e_i$.
		The resulting lattice is still stable under $P$ since $\partial$
		preserves the parameter ideal. Comparing a basis of this lattice
		with the fixed basis, we obtain (2).
	\end{proof}
	
	\subsection{Specialization of the leading coefficients}\label{sec:collision}
	
	For generic $\z=(z_1,\ldots,z_n)$, consider the radial connections
	on $\Qp(t\z)$ for all $W^1,\ldots,W^n\in\mathscr W$, $1\leq n\leq4$.
	Throughout this subsection, assume that the maximum slope $\beta$
	of these finitely many connections is positive. We choose a common
	$e$ such that $b=e\beta\in\Z$. For $W^\bullet=W^1\o\cdots\o W^n$,
	denote by $\Phi_{W^\bullet}(\z)=\Phi_{W^1,\ldots,W^n}(\z)$ the
	multiset of coefficients $\phi$ of $t^\beta$ in the exponents,
	including zeros.
	
	\begin{lm}\label{lem:col-rational}
		Let $P=u^b\nabla_{t\partial_t}$ on $\Qp(t\z)$ over $\C(\z)(u)$.
		Then the following hold.
		\begin{enumerate}
			\item Let $L$ be a $\C(\z)[u]_{(u)}$-lattice in $\Qp(t\z)$ such
			that $PL\subseteq L$. Then the eigenvalues of the induced operator
			on $L/uL$ are $\beta\phi$, where $\phi$ runs through
			$\Phi_{W^\bullet}(\z)$ with multiplicities.
			\item Let $r$ be the rank of $\Qp(t\z)$. Write
			\[
			\prod_{\phi\in\Phi_{W^\bullet}(\z)}(x-\phi)
			=x^r+\sum_{j=1}^r a_j(\z)x^{r-j}.
			\]
			Then $a_j(\z)\in\C(\z)$ for $1\leq j\leq r$. Moreover, if
			$a_j(\z)\ne0$, then $j\beta\in\Z$ and $a_j(\z)$ is homogeneous
			of degree $j\beta$.
		\end{enumerate}
	\end{lm}
	\begin{proof}
		Fix a basis of $\Qp(t\z)$ over $\C(\z)(u)$. Let
		$w^\bullet=w^1\o\cdots\o w^n$, where each $w^i$ runs through the
		lifts of a basis of $W^i/C_1(W^i)$ fixed in Section~\ref{sec:ward}.
		By \eqref{eq:normal}, the orders of the poles at $u=0$ of the
		coordinates of $P^j[w^\bullet]$ are bounded independently of
		$j\geq0$. Hence the $P^j[w^\bullet]$ generate a $P$-stable lattice
		$L$ over $\C(\z)[u]_{(u)}$. Since
		$$u^b t\partial_t u=-u^{b+1}/e\in u^2\C(\z)[u],$$ we may apply
		Lemma~\ref{lem:lattices} after extending scalars. Thus we may
		compute the characteristic polynomial of $P$ modulo $u$ using
		the lattice in \eqref{eq:normal}. Its roots are $\beta\phi$,
		counted with multiplicities. Since $P$ induces a
		$\C(\z)$-linear endomorphism of $L/uL$, its characteristic
		polynomial has coefficients in $\C(\z)$. Hence the elementary
		symmetric functions of the $\phi$ belong to $\C(\z)$.
		
		For any $\lambda\in\C^\times$, note that
		replacing $\z$ by $\lambda^e\z$ is equivalent to replacing $t$ by
		$\lambda^e t$ and hence $u$ by $\lambda^{-1}u$. Since
		$t^\beta=u^{-b}$, by \eqref{eq:normal} we have
		\[
		\Phi_{W^\bullet}(\lambda^e\z)=\lambda^b\Phi_{W^\bullet}(\z),
		\qquad a_j(\lambda^e\z)=\lambda^{bj}a_j(\z).
		\]
		Assume that $a_j(\z)\ne0$. Taking $\lambda$ to be a primitive
		$e$th root of unity, we have $e\mid bj$. Hence $a_j(\z)$ is
		homogeneous of degree $bj/e=j\beta$.
	\end{proof}
	
	\begin{lm}\label{lem:col-poles}
		With the notation in Lemma~\ref{lem:col-rational}, the following hold.
		\begin{enumerate}
			\item For each $j$, the coefficient $a_j(\z)$ is regular at the
			generic point of every prime divisor in $\A^n$.
			\item Assume that $n\geq2$. Let $\z=(c+q,c,z_3,\ds,z_n)$,
			$K=\C(c,z_3,\ds,z_n)$ and $R=K[u,q]_{(u,q)}$. Then after extending
			scalars to $K(u,q)$ via $t=u^{-e}$, there exists a free
			$R$-lattice $L$ in $\Qp(t\z)$ such that $PL\subseteq L$.
			\item With the notation in (2), for any
			$\phi\in\Phi_{W^\bullet}(\z)$, the element
			\begin{equation}\label{eq:gradient}
				q^{1-\beta}\partial_q\phi\in\overline{K(q)}
			\end{equation}
			is integral over the ring $K[q]_{(q)}$.
		\end{enumerate}
	\end{lm}
	\begin{proof}
		We first prove (1) and (2). Let $A$ be the local ring at the
		generic point of a prime divisor in $\A^n$ and let $q$ be a
		uniformizer of $A$. The proof of Lemma~\ref{lem:surface} applies
		to $A[u]_{(\mathfrak m_A,u)}$.
		By the proof of the preceding lemma, the orders of the poles
		at $u=0$ are bounded. If the divisor is not a diagonal, only
		powers of $u$ occur in the denominators of the coefficients of
		$P$ on the lifts. Hence the lifts generate a stable lattice at $q=0$.
		
		It remains to consider the diagonals. Without loss of generality,
		let $q=z_1-z_2$. Then $A[u]_{(\mathfrak m_A,u)}=R$, and only
		powers of $u$ and $q$ occur in the denominators up to units.
		By Proposition~\ref{prop:sew}, over $K(u)(\!(q)\!)$ we have a direct
		sum of differential modules independent of $q$ with the Euler
		operators shifted by $\kappa_\alpha$. We take a $K(u)$-basis in
		each summand. Since $t\partial_t q=0$, the $K(u)[\![q]\!]$-span of these
		basis elements is stable under $P$.
		
		Then by Lemma~\ref{lem:surface}, in both cases there exists a free
		lattice $L$ over $A[u]_{(\mathfrak m_A,u)}$ stable under $P$.
		In the case of the diagonal $z_1=z_2$, this proves (2).
		
		Since $L/uL$ is free over $A$, the characteristic polynomial of $P$
		on $L/uL$ belongs to $A[x]$. By Lemma~\ref{lem:col-rational}~(1),
		the roots of this polynomial are $\beta\phi$, where
		$\phi\in\Phi_{W^\bullet}(\z)$. Since $\beta\ne0$, we have
		$a_j(\z)\in A$ for all $j$. This proves (1).
		
		(3) Since $z_1=c+q$ and $z_2=c$, we have $\partial_q=\partial_{z_1}$
		with $t$ fixed. By Lemma~\ref{lem:partial}, after extending scalars
		to $\overline{K(q)}(\!(u)\!)$, there exists an
		$\overline{K(q)}[\![u]\!]$-lattice $L_1$ in $\Qp(t\z)$ such that
		\[
		u^b\nabla_{q\partial_q}L_1\subseteq L_1,\qquad
		\det_{L_1/uL_1}\bigl(x\Id-u^b\nabla_{q\partial_q}\bigr)
		=\prod_{\phi\in\Phi_{W^\bullet}(\z)}(x-q\partial_q\phi).
		\]
		Fix an $e$th root $q^{1/e}$ of $q$. The change of variables
		$t\mapsto t/q$ induces the following isomorphism
		\[
		\sigma\colon\Qp(t\z)\longrightarrow\Qp((t/q)\z),\qquad
		f(u)[w^\bullet]\longmapsto f(q^{1/e}u)[w^\bullet],
		\]
		where $f(u)\in\overline{K(q)}(\!(u)\!)$ and $w^\bullet\in W^\bullet$.
		Since $(q\partial_q+t\partial_t)(t/q)=0$ and $(q^{1/e}u)^b=q^\beta u^b$,
		for any $r\in L_1$, we have
		\[
		u^b\nabla_{q\partial_q+t\partial_t}\sigma(r)
		=q^{-\beta}\sigma\bigl(u^b\nabla_{q\partial_q}r\bigr)\in\sigma(L_1).
		\]
		Since $\sigma(uL_1)=u\sigma(L_1)$, the eigenvalues of the induced
		operator on $\sigma(L_1)/u\sigma(L_1)$ are given by 
		$
		q^{-\beta}(q\partial_q\phi)=q^{1-\beta}\partial_q\phi,
		$ with $ \phi\in\Phi_{W^\bullet}(\z).
		$
		On the other hand, for $w^\bullet\in W^\bullet$, we have
		\[
		u^b\nabla_{q\partial_q+t\partial_t}[w^\bullet]
		=u^{b-e}[T^{(1)}w^\bullet],
		\]
		since $(q\partial_q+t\partial_t)((t/q)z_i)=t\delta_{i,1}$.
		In reducing $[T^{(1)}w^\bullet]$ to the classes of the lifts,
		the factors $u^e q/(z_i-z_j)$ are regular at $q=0$ for all $i\ne j$.
		Thus the $K(u)[\![q]\!]$-span of the classes of the lifts is stable
		under $u^b\nabla_{q\partial_q+t\partial_t}$. Applying
		Lemma~\ref{lem:surface} to this lattice at $q=0$ and $\sigma(L_1)$
		at $u=0$, we obtain a free $R$-lattice $L_2$ such that
		$u^b\nabla_{q\partial_q+t\partial_t}L_2\subseteq L_2$.
		
		Since $u^b(q\partial_q+t\partial_t)u=-u^{b+1}/e$, by
		Lemma~\ref{lem:lattices}, after extending scalars in $L_2$ to
		$\overline{K(q)}[\![u]\!]$, we have
		\[
		\det_{L_2/uL_2}\bigl(x\Id-u^b\nabla_{q\partial_q+t\partial_t}\bigr)
		=\prod_{\phi\in\Phi_{W^\bullet}(\z)}(x-q^{1-\beta}\partial_q\phi).
		\]
		Since $L_2/uL_2$ is free over $K[q]_{(q)}$ and the induced operator
		is $K[q]_{(q)}$-linear, the polynomial on the left-hand side belongs
		to $K[q]_{(q)}[x]$. This proves the assertion.
	\end{proof}
	
	\begin{thm}[Specialization]\label{thm:collision}
		Let $W^1,\ldots,W^n\in\mathscr W$, $1\leq n\leq4$, and let
		$W^\bullet=W^1\o\cdots\o W^n$. Assume that the maximum slope
		$\beta$ defined above is positive. Then the following hold.
		\begin{enumerate}
			\item The monic polynomial with roots $\Phi_{W^\bullet}(\z)$ has
			polynomial coefficients in $\z$. Its $j$th coefficient, i.e.,
			$(-1)^j$ times the $j$th elementary symmetric function of the roots,
			is homogeneous of degree $j\beta$ if it is nonzero.
			\item For $n\geq2$, write $W^1\bo W^2=\bigoplus_\alpha M^{i_\alpha}$
			with multiplicities. Then the multiset of roots of the polynomial
			in (1) at $z_1=z_2=c$ is
			\begin{equation}\label{eq:multiset}
				\coprod_{\alpha}\Phi_{M^{i_\alpha},W^3,\ldots,W^n}(c,z_3,\ldots,z_n).
			\end{equation}
			\item Let $q=z_i-z_j$, $i\ne j$, and let $\phi$ be a branch
			vanishing at the generic point of the diagonal $z_i=z_j$. Then
			$\ord_q\phi\geq\beta$, where $\ord_q q=1$.
		\end{enumerate}
	\end{thm}
	\begin{proof}
		(1) By Lemma~\ref{lem:col-rational}, it suffices to show that the
		coefficients belong to $\C[z_1,\ds,z_n]$. Otherwise, an irreducible
		factor of a denominator in lowest terms defines a divisor in
		$\A^n$ along which the corresponding coefficient has a pole.
		This contradicts Lemma~\ref{lem:col-poles}~(1).
		
		(2) Let $L$ be the free $R$-lattice in Lemma~\ref{lem:col-poles}~(2).
		Note that
		\[
		(L/uL)/q(L/uL)=L/(u,q)L=(L/qL)/u(L/qL).
		\]
		By Lemma~\ref{lem:col-rational}, the eigenvalues of $P$ on the
		left-hand side are obtained by specializing the multiset
		$\{\beta\phi:\phi\in\Phi_{W^\bullet}(\z)\}$ at $q=0$.
		
		We now consider the right-hand side. For each $\alpha$, let
		$L_\alpha$ be the $K[u]_{(u)}$-lattice constructed in the proof
		of Lemma~\ref{lem:col-rational} for the $(n-1)$-tuple
		$(M^{i_\alpha},W^3,\ds,W^n)$ at $(c,z_3,\ds,z_n)$. By
		Proposition~\ref{prop:sew}, $P$ acts on the $\alpha$th summand
		by $u^b(\nabla_{t\partial_t}+\kappa_\alpha\Id)$. Since
		$u^b\kappa_\alpha\in uK[u]_{(u)}$, we have
		$PL_\alpha\subseteq L_\alpha$.
		
		Extending scalars to $K(u)[\![q]\!]$ in $L$ and
		$\bigoplus_\alpha L_\alpha$, we obtain two $P$-stable lattices in
		the same differential module by Proposition~\ref{prop:sew}.
		Since $u^b t\partial_t q=0$, by Lemma~\ref{lem:lattices} their reductions
		modulo $q$, i.e., $L/qL$ and $\bigoplus_\alpha L_\alpha$ after
		inverting $u$, have the same composition factors over $K(u)$.
		
		The intersection of an invariant subspace over $K(u)$ with a stable
		$u$-lattice is a stable saturated sublattice. Thus reduction modulo
		$u$ is exact on the induced filtrations. Since
		$u^b t\partial_t u=-u^{b+1}/e$, by Lemma~\ref{lem:lattices}, isomorphic
		factors have the same characteristic polynomial after reduction.
		Taking the product over all the factors, we obtain the same
		characteristic polynomial on $L/(u,q)L$ and
		$\bigoplus_\alpha L_\alpha/uL_\alpha$. Since $b>0$, the shifts
		$u^b\kappa_\alpha$ vanish modulo $u$. Dividing the
		eigenvalues by $\beta$, we obtain \eqref{eq:multiset}.
		
		(3) Without loss of generality, let $q=z_1-z_2$. Let $\phi$ be
		a nonzero branch with $\ord_q\phi=\lambda>0$. By the Puiseux
		expansion of $\phi$ at $q=0$, we have $\ord_q\partial_q\phi=\lambda-1$.
		On the other hand, by
		Lemma~\ref{lem:col-poles}~(3), \eqref{eq:gradient} is integral at
		$q=0$. Hence $\lambda-\beta\geq0$, as desired.
	\end{proof}
	
	\subsection{Averaging over the irreducible modules}
	
	With the notation in Theorem~\ref{thm:rf}, let $\vect{N}_i$ be the
	matrix of multiplication by $[M^i]$ with respect to the basis $[M^j]$
	of $\Fu(V)$, i.e., $(\vect{N}_i)_j^k=\Nfusion[M^i][M^j][M^k]$.
	Let $A=\sum_i\vect{N}_i$. By the assumption in Theorem~\ref{thm:main},
	$[V]$ occurs in $A[M^j]$ for every $j$. Since $A[V]=\sum_i[M^i]$,
	each entry of $A^2$ is positive.
	
	Let $r=(r_i)$ be a positive Perron eigenvector of $A$. By
	commutativity, each $\vect{N}_i$ preserves the Perron eigenline of
	$A$. Hence $\vect{N}_i r=d_i r$, where $d_i>0$ since $\vect{N}_i$
	has nonnegative entries and $\vect{N}_i[V]=[M^i]$. Let
	$D_0=\sum_i r_i d_i>0$. Then we have
	\begin{equation}\label{eq:FP}
		\sum_{i,j}r_i r_j \Nfusion[M^i][M^j][M^k] = D_0 r_k.
	\end{equation}
	
	Assume that the maximum slope $\beta$ is positive. For any integer
	$m\geq1$, let
	\[
	P_n(z_1,\ldots,z_n)=
	D_0^{-n}\!\!\sum_{i_1,\ldots,i_n}r_{i_1}\cdots r_{i_n}
	\sum_{\phi\in\Phi_{M^{i_1},\ldots,M^{i_n}}(\z)}
	\phi^m,\qquad 1\le n\le4 .
	\]
	Since we may permute the marked points together with the modules
	attached to them in \eqref{def:Q}, $P_n$ is symmetric. By
	Theorem~\ref{thm:collision} and \eqref{eq:FP}, $P_n$ is a polynomial
	satisfying
	\begin{equation}\label{eq:repeat}
		P_n(z,z,\ldots)=P_{n-1}(z,\ldots).
	\end{equation}
	In particular, we may further specialize any of the remaining
	variables to $z$ in this identity.
	
	The following proposition is the main step in the proof of
	Theorem~\ref{thm:main}.
	
	\begin{prop}\label{prop:regular}
		Under the assumptions of Theorem~\ref{thm:main}, for any
		$W^1,\ldots,W^n\in\mathscr W$, $1\leq n\leq4$, the radial connection
		on $\Qp(t\z)$ over $\C(\z)$ is regular singular at infinity.
	\end{prop}
	\begin{proof}
		Assume that the maximum slope $\beta$ in Theorem~\ref{thm:collision}
		is positive. We first show that $P_2=0$ for all $m\geq1$.
		By \eqref{eq:repeat}, we have $P_4(z,z,z,w)=P_2(z,w)$.
		Differentiating both sides with respect to $z$ and using the
		symmetry of $P_4$, we obtain
		\[
		(\partial_3 P_4)(z,z,z,w)=\tfrac13(\partial_1 P_2)(z,w).
		\]
		On the other hand, differentiating $P_4(z,z,y,w)=P_3(z,y,w)$ with
		respect to $y$ and letting $y=z$, we have
		\[
		(\partial_3 P_4)(z,z,z,w)=(\partial_2 P_3)(z,z,w)
		=\tfrac12(\partial_1 P_2)(z,w),
		\]
		where the last equality follows by differentiating
		$P_3(z,z,w)=P_2(z,w)$ with respect to $z$ and using the symmetry
		of $P_3$. Thus $\partial_1 P_2=0$. By symmetry, $P_2$ is constant.
		Since $P_2$ is homogeneous of degree $m\beta>0$, we have $P_2=0$.
		
		We now show that $\Phi_{W^1,W^2}(\z)$ consists of zeros for all
		$W^1,W^2\in\mathscr W$.
		Suppose that there are $l>0$ distinct nonzero values of $\phi$ in
		an algebraic closure of $\C(z_1,z_2)$. Collecting the terms in $P_2$
		with the same $\phi$, we see that the coefficient of each $\phi^m$
		is positive and independent of $m$. Taking $m=1,\ldots,l$ in $P_2=0$,
		we obtain a homogeneous system of linear equations in these
		coefficients. Its matrix is the product of an invertible Vandermonde
		matrix and an invertible diagonal matrix, a contradiction. Taking
		one of the two modules to be $V$ and specializing to the diagonal,
		we obtain the same assertion for $n=1$.
		
		It remains to consider $n=3,4$. We use induction on $n$. Suppose
		that for some $W^1,\ldots,W^n$ there are exactly $r>0$ generically
		nonzero coefficients in $\Phi_{W^\bullet}(\z)$, counted with
		multiplicities. Their product is the $r$th elementary symmetric
		function, a nonzero polynomial of degree $r\beta$. By the induction
		hypothesis and \eqref{eq:multiset}, each of these branches vanishes
		along every diagonal $z_i=z_j$, $i<j$. By Theorem~\ref{thm:collision},
		the order of vanishing is at least $\beta$. Thus the product is
		divisible by each $z_i-z_j$, $i<j$, with multiplicity at least
		$r\beta$. Hence its degree is at least $\binom n2 r\beta>r\beta$,
		a contradiction. It follows that all the coefficients $\phi$ vanish.
		This contradicts the choice of $\beta$.
	\end{proof}
	
	\subsection{Proof of the uniform bound}
	
	Recall that Theorem~\ref{thm:main} states that for any character
	$p\colon R_V\to\C$ and any intertwining operator $I\in\Ifusion[M][N][V]$, there exists
	a constant $C$ depending only on $M,N,p$ and $I$ such that
	\[
	\braket*{p}{\pi_d I(y,1)x}=0
	\quad\text{for all } y\in M(m),\ x\in N(n)\text{ and }d>m+n+C.
	\]
	
	\begin{proof}[Proof of Theorem~\ref{thm:main}]
		Let $\z=(z_1,z_2)$ and $K=\C(z_1,z_2)$. We attach $M,N$ to
		$tz_1,tz_2$, respectively, and consider the differential module
		$(\Qp(t\z),\nabla_{t\partial_t})$ over $K(t)$, where $\Qp(t\z)$
		is the quotient in \eqref{def:Q}.
		Let $\mathcal B_M\subseteq M$ and $\mathcal B_N\subseteq N$
		be the sets of homogeneous lifts of bases of the quotient spaces $M/C_1(M)$ and $N/C_1(N)$,
		respectively. We first claim that
		\[
		\dim_K\spn_K\bigl\{(\nabla_{t\partial_t})^j[y\o x]\mid
		j\geq0,\ y\in\mathcal B_M,\ x\in\mathcal B_N\bigr\}<\infty.
		\]
		By Lemma~\ref{lem:rank} and the Leibniz rule, these iterates belong to the
		$K[t,t^{-1}]$-span of the classes $[y\o x]$. Thus with respect to
		a fixed $K(t)$-basis, the orders of their poles away from $0,\infty$
		are bounded by those of the classes $[y\o x]$.
		
		Let $s=t$ at $0$ and $s=t^{-1}$ at $\infty$. By Lemma~\ref{lem:rank}
		and Proposition~\ref{prop:regular}, there exists a lattice
		\[
		L=\bigoplus_{i=1}^r K[\![s]\!]e_i
		\subseteq \Qp(t\z)\o_{K(t)}K(\!(s)\!),\qquad
		\nabla_{t\partial_t}L\subseteq L,
		\]
		where $e_1,\ds,e_r$ form a basis over $K(\!(s)\!)$.
		By the $C_1$-cofiniteness of $M$ and $N$, there are only finitely
		many lifts. Hence we have
		$[y\o x]\in s^{-a}L$ for all such $y,x$ and some $a\geq0$.
		Since $t\partial_t s=\pm s$, the lattice $s^{-a}L$ is also stable
		under $\nabla_{t\partial_t}$. Thus
		$(\nabla_{t\partial_t})^j[y\o x]\in s^{-a}L$ for all $j\geq0$.
		It follows that with respect to the fixed $K(t)$-basis, the poles
		of the coordinates of all the iterates are bounded by a fixed divisor
		$D$ on $\P^1_K$. Since $H^0(\P^1_K,\mathcal O(D))$ is finite-dimensional
		over $K$, the claim follows.
		
		Now let $z=z_1-z_2$ and $h=h_M+h_N$. Define
		\[
		\lambda_t(y\o x):=t^{-h}\sum_{d\ge0}(tz)^{d-m-n}
		\braket*{p}{\pi_d I(y,1)x},\quad y\in M(m),\ x\in N(n). 
		\]
		We claim that $\lambda_t$ induces a $K(t)$-linear map
		$\lambda_t\colon\Qp(t\z)\to t^{-h}K(\!(t)\!)$ such that
		\[
		t\partial_t\lambda_t(r)=\lambda_t(\nabla_{t\partial_t}r),
		\qquad r\in\Qp(t\z).
		\]
		Indeed, by Proposition~\ref{lem:rf-io} and \eqref{eq:recover-I},
		the conformal block corresponding to $I$ for $(\P^1,tz,0,\infty)$
		is given by $y\o x\mapsto I(y,tz)x$. Translating $tz$ and $0$
		by $tz_2$, we obtain the conformal block
		$y\o x\mapsto e^{tz_2T}I(y,tz)x$ for $(\P^1,t\z,\infty)$, where $\z=(z_1,z_2)$ as above. 
		Since $TV\subseteq C_2(V)$, by \eqref{eq:recover-I} we have
		\[
		\braket*{p}{z^h e^{tz_2T}I(y,tz)x}
		=\braket*{p}{z^h I(y,tz)x}
		=\lambda_t(y\o x),
		\]
		where we use $z^h(tz)^{d-m-n-h}=t^{-h}(tz)^{d-m-n}$ and apply $p$
		to each coefficient of the series.
		Since $p(u_{(-s)}a)=\delta_{s,1}p(u)p(a)$ for $s\geq1$, by
		\eqref{eq:rd-block} we have
		\[
		\lambda_t(\sigma_{t\z}(u,g)(y\o x))
		=g_{-1}p(u)\lambda_t(y\o x),\qquad u\in V_+,\quad \deg g<0.
		\]
		By partial fractions, it suffices to take $g(X)=(X-tz_i)^{-r}$,
		$i=1,2$, $r\geq1$. Since
		$g_{-s}=\binom{s-1}{r-1}(tz_i)^{s-r}$ for $s\geq r$, only finitely
		many terms in \eqref{eq:rd-block} contribute to each power of $t$.
		Thus $\lambda_t$ vanishes on the relations in \eqref{def:Q}.
		By the $L(-1)$-derivative property and $[T,I(y,tz)]=I(Ty,tz)$, the action
		of $t\partial_t$ on the translated conformal block corresponds to the
		action of $tzT^{(1)}+tz_2(T^{(1)}+T^{(2)})=\sum_i tz_iT^{(i)}$
		on $y\o x$.
		
		Since $t\partial_t$ vanishes on $K$, $\nabla_{t\partial_t}$ is $K$-linear. Let $F\in K[x]$
		be its characteristic polynomial on the span of the iterates.
		Then for each lift $y\o x$, by the Cayley--Hamilton theorem we have
		\[
		F(t\partial_t)\lambda_t(y\o x)
		=\lambda_t\bigl(F(\nabla_{t\partial_t})[y\o x]\bigr)=0.
		\]
		Comparing the coefficients of $t^{d-m-n-h}$, we obtain
		$F(d-m-n-h)=0$ whenever $\braket*{p}{\pi_d I(y,1)x}\ne0$.
		Since $F$ has only finitely many roots, there exists an integer $C$
		such that
		\[
		t^h\lambda_t(y\o x)\in t^C K[t^{-1}]
		\qquad (y\in\mathcal B_M,\ x\in\mathcal B_N).
		\]
		By the reduction following \eqref{def:Q}, for any $y\in M(m)$ and
		$x\in N(n)$, $[y\o x]$ is a $K[t^{-1}]$-linear combination of the
		classes of the lifts. Hence $t^h\lambda_t(y\o x)\in t^C K[t^{-1}]$
		for all such $y,x$. By the definition of $\lambda_t$, this proves
		\eqref{eq:good}.
	\end{proof}

	
	\section{The shifted dual and the bound for module vertex operators}\label{sec:cs-shift}
	
	Throughout this section, let $V$ be as in Theorem~\ref{thm:goal}.
	Assume in addition that $V$ has the one-point property in
	Definition~\ref{df:one-point}.
	For each $M\in\mathscr W$, we construct an irreducible $V$-module
	$M^\#$ and a nonzero intertwining operator
	$I_M\in\Ifusion[M][M^\#][V]$. We then use \eqref{eq:good} to
	obtain a bound for the coefficients of $Y_M$.
	
	\subsection{The grading on the vacuum}\label{sec:shiftintro}
	
	\begin{lm}\label{lem:nullrho}
		For $a,b\in V_1$, let $a_{(1)}b=\kappa(a,b)\vac$ and
		$L(1)a=\rho(a)\vac$. Then there exists $h\in V_1$ such that
		$\kappa(h,-)=\rho$.
	\end{lm}
	\begin{proof}
		By skew symmetry, $\kappa$ is symmetric. Hence it suffices to show
		that $\rho(a)=0$ for any $a$ in the radical of $\kappa$.
		Let $\epsilon\in V'$ be the vacuum projection. Then
		$a_{(-1)}\epsilon$ is supported on $V_1$.
		By \eqref{eq:contragredient}, the transpose of $a_{(-1)}$ is
		$-a_{(1)}-(L(1)a)_{(0)}=-a_{(1)}$. Thus $a_{(-1)}\epsilon=0$.
		
		We first show that $a_{(0)}$ is nilpotent on each $V_j$. Otherwise,
		let $j$ be the least integer such that $a_{(0)}u=\lambda u$ for
		some $0\ne u\in V_j$ and $\lambda\ne0$. Since $a_{(0)}a=0$,
		$[a_{(0)},a_{(s)}]=0$. By the choice of $j$, $a_{(s)}u=0$ for
		$s>0$. Then by the commutator formula, we have
		\[
		a_{(-1)}Y_{V'}(u,z)\epsilon
		=\lambda z^{-1}Y_{V'}(u,z)\epsilon .
		\]
		By weak associativity, the kernel of $v\mapsto Y_{V'}(v,z)\epsilon$
		is a $V$-submodule of $V$. Since $Y_{V'}(\vac,z)\epsilon=\epsilon$
		and $V$ is simple, the kernel is zero.
		Thus the lowest power of $z$ on the right-hand side cannot occur
		on the left-hand side, a contradiction.
		
		Let $\phi(z)=e^z-1$. By \cite[(6.3.2)--(6.3.3)]{FBZ04}, we have
		$R(\phi)^{-1}a=a+\rho(a)\vac/2$. Since $a_{(0)}$ has trace zero on
		each $V_j$, by \eqref{eq:moddef} we have $Z_V(a,\tau)=\rho(a)Z_V(\vac,\tau)/2$.
		Let $Z_i=Z_{M^i}$ and let $S$ be the matrix corresponding to
		$\tau\mapsto-1/\tau$ in the one-point property. Then
		\[
		\tau\sum_i S_{0i}Z_i(a,\tau)
		=\frac{\rho(a)}2 \sum_i S_{0i} Z_i(\vac,\tau).
		\]
		By the $q$-expansions, translation by $1$ acts semisimply on the
		span of these trace functions. Suppose that both $f$ and $\tau f$
		belong to this space. Denote by $S_1$ the translation by $1$ and let
		$P(x)=\prod_\mu(x-\mu)$, where $\mu$ runs over the distinct
		eigenvalues of $S_1$. Let $f=\sum_\mu f_\mu$ be the corresponding
		decomposition. Then $0=P(S_1)(\tau f)=\sum_\mu\mu P'(\mu)f_\mu$. Since $\mu P'(\mu)\ne0$,
		we have $f=0$. Thus both sides of the transformation formula vanish.
		Since $Z_V(\vac,-1/\tau)$ is not identically zero, $\rho(a)=0$.
	\end{proof}
	
	Let $h$ be as in Lemma~\ref{lem:nullrho}. Then $\kappa(h,h)=\rho(h)$.
	Let
	\[
	\cfv'=\cfv+\tfrac12 Th,\quad
	L'(j)=L(j)-\tfrac{j+1}{2}h_{(j)}.
	\]
	If $V_1=0$, then $h=0$, $\cfv'=\cfv$ and $M^\#=M'$.
	We call the eigenvalue $\gamma$ of $h_{(0)}$ the {\em charge} and denote
	the joint eigenvalues of $L(0)$ and $h_{(0)}$ by $(\lambda,\gamma)$.
	The notion of admissible modules, levels, and intertwining operators are always taken with respect to $\cfv$. Since
	\[
	[L(i),h_{(j)}]=-j h_{(i+j)}+\binom{i+1}2\rho(h)\delta_{i+j,0},
	\qquad [h_{(i)},h_{(j)}]=i\rho(h)\delta_{i+j,0}
	\]
	we have $[h_{(0)},L'(i)]=0$ and the operators $L'(i)$ satisfy the
	Virasoro relations. Moreover, $L'(-1)=T$ and
	$L'(1)u=(\rho(u)-\kappa(h,u))\vac=0$ for all $u\in V_1$.
	
	\begin{lm}\label{lem:cs-vac}
		The operator $h_{(0)}$ acts semisimply on $V$ with integral eigenvalues.
		For $d>0$, every eigenvalue $\gamma$ of $h_{(0)}$ on $V_d$ satisfies
		$\gamma\le d-1$. Moreover, the $L'(0)$-grading of $V$ is
		half-integral with finite-dimensional homogeneous subspaces.
	\end{lm}
	\begin{proof}
		Let $a\in V$ be a nonzero homogeneous vector with $\wt a>0$.
		For $b\in V_e$, write $a_{(\wt a+e-1)}b=B_e(a,b)\vac$.
		Since $V$ is simple, by the proof of Lemma~\ref{lem:rd-ss},
		$V$ is spanned by $u_{(j)}a$ for homogeneous $u\in V$ and $j\in\Z$.
		In particular, some $u_{(j)}a$ is a nonzero multiple of $\vac$.
		By skew symmetry, $B_e(a,-)\ne0$ for some $e$. By the creation
		property, $B_0(a,-)=0$.
		
		First, assume that $L'(1)a=0$ and let $w=(h_{(0)}-\gamma)a$.
		For $b\in V_e$, we have $a_{(\wt a+e-2)}b\in V_1$.
		Since $L'(1)V_1=0$, by applying $[L'(1),a_{(\wt a+e-2)}]$ to
		$b$, we obtain for $e\ge1$
		\begin{equation}\label{eq:cs-min}
			(\wt a-e-\gamma)B_e(a,b)-B_e(w,b)=-B_{e-1}(a,L'(1)b).
		\end{equation}
		If $h_{(0)}a=\gamma a$, let $e$ be the least integer such that
		$B_e(a,-)\ne0$. Then by \eqref{eq:cs-min}, $e=\wt a-\gamma\ge1$.
		Suppose that $h_{(0)}$ does not act semisimply on $V_d\cap\ker L'(1)$
		for some $d>0$. We may choose $a$ in this subspace such that
		$w$ is a nonzero eigenvector of charge $\gamma$. By the above
		argument, the least $e$ with $B_e(w,-)\ne0$ is $\wt a-\gamma$.
		Then by \eqref{eq:cs-min}, we obtain successively $B_e(a,-)=0$
		for $e<\wt a-\gamma$ and $B_{\wt a-\gamma}(w,-)=0$, a contradiction.
		
		We now use induction on $d$ to prove the assertion on $V_d$.
		For any homogeneous eigenvector $a\in\ker L'(1)$ of charge $\gamma$
		with $\wt a>0$, we have
		\[
		L'(1)T^ja=j(2\wt a-\gamma+j-1)T^{j-1}a \quad(j>0).
		\]
		Since $\gamma\le\wt a-1$, the coefficient on the right-hand side
		is nonzero. For $d=1$, we have $V_1\subseteq\ker L'(1)$. Let $d>1$
		and assume that $V_{d-1}$ is spanned by vectors $T^ja$ as above,
		where $j\ge0$. Then $L'(1)T$ is invertible on $V_{d-1}$. Hence
		$V_d=(V_d\cap\ker L'(1))\oplus TV_{d-1}$. Since $[h_{(0)},T]=0$,
		$T^ja$ has the same charge as $a$. This completes the induction.
		In particular, for $d>0$, the $L'(0)$-weights on $V_d$ are
		half-integral and at least $(d+1)/2$. Thus each $L'(0)$-eigenspace
		is finite-dimensional.
	\end{proof}
	
	\subsection{The shifted dual}
	
	In this subsection, we construct the shifted dual module $M^\#$ of each
	$M\in\mathscr W$ with respect to $\cfv'$. 
	We first give an upper bound for the real parts of the charges. 
	
	\begin{lm}\label{lem:cs-linear}
		Let $M$ be an irreducible ordinary $V$-module. Then $h_{(0)}$ acts
		semisimply on $M$ and its eigenvalues lie in one coset of $\C/\Z$.
		Moreover, there exists a constant $C_M$ such that
		\begin{equation}\label{eq:cs-linear}
			\mathrm{Re}\gamma\le n+C_M
		\end{equation}
		on $M(n)$ for all $n\geq 0$. 
	\end{lm}
	\begin{proof}
		Since $M$ is an irreducible $V$-module, any nonzero eigenvector of $h_{(0)}$ in
		$M(0)$ generates $M$. Let $u\in V$ and $y\in M$ be of charges
		$\alpha$ and $\gamma$, respectively. Since $h$ is of degree one, we have  $[h_{(0)},u_{(i)}]=(h_{(0)}u)_{(i)}$, and  so $h_{(0)}(u_{(i)}y)=(\alpha+\gamma)u_{(i)}y$. By
		Lemma~\ref{lem:cs-vac}, $V$ is spanned by all such $u$ with $\alpha\in\Z$.
		It follows that $M$ is spanned by eigenvectors of $h_{(0)}$ whose
		charges differ from that of the generator by integers.
		
		By $C_1$-cofiniteness, there exist finitely many homogeneous
		eigenvectors of $h_{(0)}$ lifting a basis of $M/C_1(M)$. Choose $C_M$
		such that \eqref{eq:cs-linear} holds for these vectors.
		We use induction on $n$ to prove \eqref{eq:cs-linear}. The case
		$n=0$ is clear. Assume \eqref{eq:cs-linear} holds for smaller $n$.
		It suffices to consider a spanning element $u_{(-1)}y\in C_1(M)$,
		where $u\in V_+$ and $y\in M(n-\wt u)$ are homogeneous of charges
		$\alpha$ and $\gamma$, respectively. Then by Lemma~\ref{lem:cs-vac}
		and the induction hypothesis, we have
		$\re(\alpha+\gamma)\leq\wt u-1+n-\wt u+C_M<n+C_M$.
	\end{proof}
	
	Let $M\in\mathscr W$. For $P=V,M$, let
	\begin{equation}\label{J}
		J_P(z)=e^{zL'_P(1)}e^{\pi i L'_P(0)}z^{-2L'_P(0)}.
	\end{equation}
	The exponential of $L'_P(1)$ truncates on each vector. By
	Lemma~\ref{lem:cs-vac}, $J_V(z)$ involves only integral powers of
	$z$. Following \cite[\S5.2]{FHL}, for $u\in V$,
	$x\in\bigoplus_{n\ge0}M(n)^*$ and $y\in M$, let
	\begin{equation}\label{eq:cs-opp}
		\langle Y_{M^\#}(u,z)x,y\rangle
		=\langle x,Y_M(J_V(z)u,z^{-1})y\rangle .
	\end{equation}
	Let $u$ be of weight $d$ and charge $\alpha$. By expanding $J_V(z)u$,
	we see that the $m$th mode maps $M_\lambda^*$ to
	$M_{\lambda+d-\alpha-m-1}^*$.
	Thus the fields are lower truncated with integral powers of $z$,
	and the vacuum acts as the identity.
	
	We first prove the following change of coordinate formula.
	
	\begin{lm}\label{lem:cs-change}
		For $P=V,M$ and $u\in V$, we have
		\begin{equation}\label{eq:cs-change}
			Y_P(J_V(s)u,s^{-1}-z^{-1})J_P(z)=J_P(z)Y_P(u,s-z).
		\end{equation}
		Both sides are expanded in powers of $s-z$.
	\end{lm}
	\begin{proof}
		For $b\in V$, we have
		\[
		e^{tL'_P(1)}Y_P(b,r)e^{-tL'_P(1)}
		=Y_P\left(e^{t(1-tr)L'_V(1)}(1-tr)^{-2L'_V(0)}b,
		\frac r{1-tr}\right).
		\]
		Indeed, by the commutator formula for $L'(1)$, both sides satisfy
		the same differential equation in $t$ and agree at $t=0$.
		Conjugating $Y_P(u,s-z)$ by $e^{\pi i L'_P(0)}z^{-2L'_P(0)}$,
		we obtain $r=-(s-z)/z^2$. Then taking $t=z$ in the above identity,
		we have $1-tr=s/z$ and $r/(1-tr)=s^{-1}-z^{-1}$. Then by
		\eqref{J}, we obtain \eqref{eq:cs-change}.
	\end{proof}
	
	\begin{df}\label{df:shifted-dual}
		We call the space $\bigoplus_{n\geq0}M(n)^*$ equipped with the
		vertex operator in \eqref{eq:cs-opp} the {\em shifted dual} of $M$
		and denote it by $M^\#$. Since $h$ and $\cfv'$ have $L'(0)$-weights
		one and two, respectively, and $L'(1)h=L'(1)\cfv'=0$, by taking
		$u=h,\cfv'$ in \eqref{eq:cs-opp}, we have
		\[
		h^\#_{(0)}=-(h_{(0)})^t,\qquad L'^\#(j)=L'(-j)^t,\qquad
		L^\#(0)=(L(0)-h_{(0)})^t.
		\]
	\end{df}
	
	\begin{lm}\label{lem:cs-weak}
		The shifted dual $M^\#$ is an irreducible ordinary $V$-module.
		The correspondence between the joint eigenvalues of $L(0)$ and
		$h_{(0)}$ on $M$ and $M^\#$ preserves multiplicities and is given by
		\begin{equation}\label{eq:cs-joint}
			(\lambda,\gamma)\longmapsto(\lambda-\gamma,-\gamma).
		\end{equation}
	\end{lm}
	\begin{proof}
		To show that $M^\#$ is a weak $V$-module, it remains to verify the Jacobi identity.
		Let $u,b\in V$, $x\in\bigoplus_{n\ge0}M(n)^*$ and $y\in M$.
		Then by \eqref{eq:cs-opp}, we have
		\[
		\langle Y_{M^\#}(u,s)Y_{M^\#}(b,z)x,y\rangle
		=\langle x,Y_M(J_V(z)b,z^{-1})Y_M(J_V(s)u,s^{-1})y\rangle.
		\]
		By locality on $M$, we may interchange $(u,s)$ and $(b,z)$
		after multiplying by $(s-z)^N$ for $N$ sufficiently large.
		Since $x$ is supported on finitely many levels, the powers of
		$s$ and $z$ in the common series are bounded above and below.
		Thus the two products are expansions of the same rational function.
		
		Note that $Y_V(J_V(s)u,s^{-1}-z^{-1})J_V(z)b=J_V(z)Y_V(u,s-z)b$
		by \eqref{eq:cs-change}. Then it follows from \eqref{eq:cs-opp}
		that the expansion at $s=z$ is
		$\langle Y_{M^\#}(Y_V(u,s-z)b,z)x,y\rangle$. This proves the Jacobi identity by  taking residues of the three expansions against $s^i(s-z)^j$
		for $i,j\in\Z$. 
		
		By the above formulas for $L^\#(0)$ and $h^\#_{(0)}$, the joint
		eigenspace for $(\lambda-\gamma,-\gamma)$ in $M^\#$ is the dual
		of the joint eigenspace for $(\lambda,\gamma)$ in $M$.
		By \eqref{eq:cs-linear} and \eqref{eq:cs-joint}, the weights of
		$M^\#$ lie in one coset of $\Z$ and their real parts are bounded
		below. Subtracting the lowest weight, we obtain an admissible
		grading on $M^\#$.
		
		Suppose that $N$ is a nonzero proper $V$-submodule of $M^\#$.
		Let
		\[
		N^\perp=\{y\in M:\braket*{x}{y}=0\text{ for all }x\in N\}
		\]
		be the annihilator of $N$ in $M$. Since $N$ is the direct sum of
		its intersections with the finite-dimensional joint eigenspaces
		of $L^\#(0)$ and $h^\#_{(0)}$, we have $0\ne N^\perp\ne M$.
		
		We claim that $N^\perp$ is a $V$-submodule of $M$.
		Applying the argument in the proof of \cite[Proposition~5.3.1]{FHL}
		to \eqref{J}, we obtain $J_V(z^{-1})J_V(z)=e^{2\pi iL'_V(0)}$.
		Let $u\in V$, $x\in N$ and $y\in N^\perp$. Since
		$J_V(z)u\in V[z,z^{-1}]$, by \eqref{eq:cs-opp} we have
		\[
		\braket*{x}{Y_M(e^{2\pi iL'_V(0)}u,z)y}
		=\braket*{Y_{M^\#}(J_V(z)u,z^{-1})x}{y}=0,
		\]
		where the last equality holds since each coefficient of
		$Y_{M^\#}(J_V(z)u,z^{-1})x$ belongs to $N$.
		Since $e^{2\pi iL'_V(0)}$ is invertible on $V$, we have
		$u_{(j)}y\in N^\perp$ for all $u\in V$ and $j\in\Z$.
		This contradicts the irreducibility of $M$. Hence $M^\#$ is
		irreducible and is ordinary by \cite[Theorem~8.1]{DLM98}.
	\end{proof}
	
	\begin{lm}\label{lem:cs-simple}
		On the contragredient module $M'$ we have
		$h'_{(0)}=-(h_{(0)})^t-\rho(h)\Id$.
		In particular, if $(\lambda,\gamma)$ is a pair of joint eigenvalues
		of $L(0)$ and $h_{(0)}$ on $M$, then the corresponding pair on $M'$
		is $(\lambda,-\gamma-\rho(h))$ with the same multiplicity.
	\end{lm}
	\begin{proof}
		Since $L(1)h=\rho(h)\vac$, we have $\Theta_z h=-z^{-2}h-z^{-1}\rho(h)\vac$.
		Taking the coefficient of $z^{-1}$ in \eqref{eq:contragredient}
		with $v=h$, we obtain the first assertion. The second follows
		since $L(0)$ acts on $M'$ by $L(0)^t$.
	\end{proof}
	
	\subsection{The pairing and evaluation}\label{sec:cs-pair}
	
	Let $\epsilon\in V^\#$ be the vacuum projection, i.e.,
	$\pi_0(v)=\braket*{\epsilon}{v}\vac$ for all $v\in V$.
	Since $L'(1)V_1=0$, by Definition~\ref{df:shifted-dual} we have
	$T^\#\epsilon=L'(1)^t\epsilon=0$.
	For any $u\in V$, by lower truncation and
	$[T^\#,u^\#_{(j+1)}]=-(j+1)u^\#_{(j)}$, we have
	$u^\#_{(j)}\epsilon=0$ for all $j\geq0$ by descending induction on $j$.
	
	Consider the following linear map
	\[
	\iota\colon V\longrightarrow V^\#,\qquad
	v\longmapsto v^\#_{(-1)}\epsilon.
	\]
	For $a,v\in V$, taking the constant term in $r$ in the weak
	associativity identity for $Y_{V^\#}(a,z+r)Y_{V^\#}(v,r)\epsilon$
	and cancelling the common power of $z$, we obtain
	$Y_{V^\#}(a,z)\iota(v)=\iota(Y(a,z)v)$.
	By Lemma~\ref{lem:cs-weak}, $V^\#$ is irreducible. Since $V$ is
	simple and $\iota(\vac)=\epsilon\ne0$, $\iota$ is an isomorphism
	of $V$-modules.
	
	For $v,u\in V$, let $B(v,u)=\braket*{\iota(v)}{u}$.
	Then $B$ is a nondegenerate bilinear form on $V$.
	By \eqref{eq:cs-opp}, $B$ is invariant with respect to $\cfv'$, i.e.,
	\[
	B(Y(a,z)v,u)=B(v,Y(J_V(z)a,z^{-1})u),
	\]
	where $a,v,u\in V$ and $J_V(z)$ is given by \eqref{J}.
	Moreover, by \eqref{eq:cs-joint}, the joint eigenspace of $L(0)$
	and $h_{(0)}$ for $(d,\gamma)$ pairs nondegenerately with that for
	$(d-\gamma,-\gamma)$ and is orthogonal to all the other joint
	eigenspaces.
	
	For $y\in M$, $x\in M^\#$ and $u\in V$, define $I_M$ by
	\begin{equation}\label{eq:cs-eval}
		B(I_M(y,z)x,u)=
		\braket*{x}{e^{z^{-1}T_M}Y_M(u,-z^{-1})J_M(z)y},
	\end{equation}
	where $J_M(z)$ is given by \eqref{J}.
	We evaluate the right-hand side componentwise, since for fixed $x$
	only finitely many terms of $e^{z^{-1}T_M}$ contribute.
	
	\begin{lm}\label{lem:cs-eval}
		The map $I_M$ defined by \eqref{eq:cs-eval} is a nonzero
		intertwining operator of type $\fusion[M][M^\#][V]$ with respect
		to the original conformal vector.
	\end{lm}
	\begin{proof}
		By skew symmetry, we have $I\in\Ifusion[M][V][M]$ given by
		$I(y,r)u=e^{rT_M}Y_M(u,-r)y$.
		Let $y\in M_d$ be of charge $\alpha$ and let $x\in M_e^*$ be
		supported on the subspace of charge $\beta$. Note that for
		homogeneous $u\in V$ of a given charge, the right-hand side of
		\eqref{eq:cs-eval} is zero unless $u$ is of charge $\beta-\alpha$.
		In this case the only power of $z$ is $z^{\wt u-d-e+\alpha}$.
		Hence the series is lower truncated and each coefficient belongs
		to $V^\#$. Under $\iota^{-1}$ the corresponding vector is of weight
		$\wt u-\beta+\alpha=d+(e-\beta)+(\wt u-d-e+\alpha)$, as required
		since $x$ is of weight $e-\beta$ in $M^\#$.
		
		By \eqref{J} and the commutator formulas for $L'(-1),L'(0),L'(1)$, we have
		\[
		\partial_z J_M(z)-z^{-2}T_M J_M(z)=J_M(z)T_M ,
		\]
		which together with the $L(-1)$-derivative property of $I$
		implies that of $I_M$.
		
		Let $a\in V$. By the invariance of $B$ and \eqref{eq:cs-opp},
		the pairings of $Y(a,s)I_M(y,z)x$ and $I_M(y,z)Y_{M^\#}(a,s)x$
		with $u$ under $B$ are, respectively,
		\begin{align*}
			&\braket*{x}{I(J_M(z)y,z^{-1})Y_V(J_V(s)a,s^{-1})u},\\
			&\braket*{x}{Y_M(J_V(s)a,s^{-1})I(J_M(z)y,z^{-1})u}.
		\end{align*}
		By \eqref{J}, we may factor out $z^{-2d+\alpha}$ from $J_M(z)y$.
		Since $I$ involves only integral powers, we may then apply the Jacobi identity for $I$.
		The remaining series are the expansions of the same rational function
		in powers of $z/s$ and $s/z$, respectively.
		For the iterate of the second product at $s=z$, by
		\eqref{eq:cs-change} we have
		$Y_M(J_V(s)a,s^{-1}-z^{-1})J_M(z)y=J_M(z)Y_M(a,s-z)y$.
		Then it follows from \eqref{eq:cs-eval} that the pairing of the
		iterate with $u$ is $B(I_M(Y_M(a,s-z)y,z)x,u)$. Taking residues
		as above, we obtain the Jacobi identity for $I_M$.
		
		Finally, let $y\in M(0)$ be of charge $\alpha$ and let $x\in M(0)^*$
		satisfy $x(y)\ne0$. Since $L'_M(1)y=0$, taking $u=\vac$ and $z=1$
		in \eqref{eq:cs-eval}, we have
		$B(I_M(y,1)x,\vac)=e^{\pi i(h_M-\alpha/2)}x(y)\ne0$.
	\end{proof}
	
	\subsection{From intertwining operators to module vertex operators}\label{sec:bridge}
	
	For $l\ge1$, let $W^1,\ldots,W^l\in\mathscr W$ and let
	$M=\bigotimes_{i=1}^l W^i$. We take the sums of the conformal
	vectors and currents on $V^{\o l}$ and write
	$M^\#=\bigotimes_{i=1}^l(W^i)^\#$. Denote by $B$ and $I_M$ the
	tensor products of the bilinear forms $B$ and the intertwining
	operators $I_{W^i}$, respectively. The above formulas hold for
	the total levels and charges with $\rho(h)$ replaced by $l\rho(h)$.
	We will apply the following lemma for $l=1,3$.
	
	\begin{lm}\label{lem:bridge}
		Let $A\in V^{\o l}$ be of charge $-\alpha$ and weight $e$ with
		respect to the original conformal vector. Assume that $L(1)A=0$.
		Let $d=e+\alpha$. Then $B(-,A)$ is supported
		on the subspace of weight $d$ and charge $\alpha$.
		Assume that for all $M$ as above we have the uniform bound
		\begin{equation}\label{eq:gapdual}
			B(I_M(y,1)x,A)=0\qquad
			(y\in M(m),\ x\in M^\#(s),\ d>m+s+C).
		\end{equation}
		Then we have
		\begin{equation}\label{eq:gapmod}
			\pi_{h_M+n}Y_M(A,1)|_{M(m)}=0\qquad
			\left(m+n<\tfrac{d+e}2-C'\right),
		\end{equation}
		where $C'$ depends only on $C$ and the finitely many modules $M$.
	\end{lm}
	\begin{proof}
		Let $y\in M(m)$ be of charge $\gamma$ and let $x\in M(n)^*$
		be supported on the subspace of charge $\eta=\gamma-\alpha$.
		Assume that $\braket*{x}{Y_M(A,1)y}\ne0$. By \eqref{eq:cs-joint},
		$x\in M^\#(s)$, where $s=h_M+n-\eta-h_{M^\#}$.
		By \eqref{eq:grading} and \eqref{eq:cs-eval}, we have
		\[
		B\bigl(I_M(J_M(1)^{-1}y,1)(e^{-T_M})^t x,A\bigr)
		=\braket*{x}{Y_M(A,-1)y}
		=(-1)^{e+m-n}\braket*{x}{Y_M(A,1)y}\ne0,
		\]
		since only $A_{(e+m-n-1)}$ contributes to the pairing.
		By \eqref{J}, $J_M(1)^{-1}y\in\bigoplus_{j=0}^m M(j)$ and
		$(e^{-T_M})^t x\in\bigoplus_{j=0}^s M^\#(j)$, since $L'_M(1)$
		and $T_M^t$ preserve the charge and lower the level by one.
		Then by \eqref{eq:gapdual}, we have
		\begin{equation}\label{eq:ineq}
			d\leq m+s+C\leq m+n-\re\eta+C_1,
		\end{equation}
		where $C_1=C+\max_M\re(h_M-h_{M^\#})$.
		
		On the other hand, $x\in M'(n)=M(n)^*$ and $h_{M'}=h_M$.
		Since $L(1)A=0$ and $y\in M(m)$, by
		\eqref{eq:contragredient} we have
		\[
		\braket*{\pi_{h_M+m}Y_{M'}(A,1)x}{y}
		=(-1)^e\braket*{x}{Y_M(A,1)y}\ne0.
		\]
		By Lemma~\ref{lem:cs-simple}, $x$ has charge $-\eta-l\rho(h)$
		in $M'$. Since $A$ has charge $-\alpha$, the nonzero vector
		$\pi_{h_M+m}Y_{M'}(A,1)x\in M'(m)$ has charge
		$-\eta-l\rho(h)-\alpha=-\gamma-l\rho(h)$.
		Applying the above inequality \eqref{eq:ineq} to $M'$ in place of $M$, we have
		\[
		d\leq n+m+\re(\gamma+l\rho(h))+C_1.
		\]
		Taking the average of the two inequalities and using
		$\gamma-\eta=\alpha=d-e$, we have
		\[
		\frac{d+e}{2}\leq m+n+C_1+\frac{l}{2}\re\rho(h).
		\]
		This proves \eqref{eq:gapmod}.
	\end{proof}
	
	\section{$C_2$-cofiniteness of rational VOAs with $C_1$-cofinite modules}\label{sec:conclude}
	We prove our main theorem in this Section.
	\subsection{Elliptic interpolation at the three half-periods}
	\label{sec:elliptic}
	
	Let $\phi(z)=e^z-1$. For $M\in\mathscr W$ and $u\in V$, let
	\begin{equation}\label{eq:moddef}
		Z_M(u,\tau)=\tr_M q^{L(0)-\ccharge/24}o(R(\phi)^{-1}u),\qquad q=e^{2\pi i\tau},
	\end{equation}
	where $o(u)=u_{(\wt u-1)}$ for homogeneous $u\in V$. Since $\phi'(0)=1$,
	then by \cite[Proposition~2.1.1]{H97} 
	and \cite[(6.3.2)--(6.3.3)]{FBZ04}, we have
	\[
	R(\phi)=e^{-\sum_{j\geq1}v_jL(j)},\qquad
	e^{\sum_{j\geq1}v_jz^{j+1}\partial_z}z=e^z-1.
	\]
	The second identity determines the $v_j\in\C$ uniquely. In particular,
	$v_1=\frac12$ and $v_2=-\frac1{12}$. With the notation in
	\eqref{eq:irrmodules}, let
	\begin{equation}\label{eq:Z-column}
		Z(u,\tau)=\bigl(Z_{M^0}(u,\tau),Z_{M^1}(u,\tau),\ds,Z_{M^N}(u,\tau)\bigr)^t.
	\end{equation}
	
	\begin{df}\label{df:one-point}
		We say that $V$ has the {\em one-point property} if the following hold.
		\begin{enumerate}
			\item For any $M\in\mathscr W$ and $u\in V$, the series
			$Z_M(u,\tau)$ converges locally uniformly on $\H$.
			\item For any $\gamma=\twobytwo{a}{b}{c}{d}\in\SL(2,\Z)$, there exists
			a matrix $S_\gamma$ independent of $u$ such that
			\[
			Z(u,\gamma\tau)=(c\tau+d)^{\wt u}S_\gamma Z(u,\tau)
			\]
			for all homogeneous $u\in V$.
		\end{enumerate}
	\end{df}
	
	If $V$ is finitely strongly generated and $A(V)$ is semisimple,
	then (1) and (2) in Definition~\ref{df:one-point}
	follow from Proposition~\ref{prop:growth} and Theorem~\ref{thm:mod}
	in the appendix, respectively, without assuming $C_2$-cofiniteness.
	For the transformation law under Zhu's hypotheses, see
	\cite[Theorem~5.3.2]{Zhu96}.
	
	Assume that $V$ has the one-point property. For $\gamma$ as in
	Definition~\ref{df:one-point}~(2), write $j(\gamma,\tau)=c\tau+d$.
	Fix a positive integer $l$ and a constant $C$. Let $\ccharge_l=l\ccharge$ be the
	central charge of $V^{\o l}$. For $W^1,\ds,W^l\in\mathscr W$,
	let $M=W^1\o\cdots\o W^l$. Then for $a^1,\ds,a^l\in V$, we have
	\[
	Z_M(a^1\o\cdots\o a^l,\tau)=\prod_{i=1}^l Z_{W^i}(a^i,\tau),
	\]
	since only the modes of degree zero in each factor contribute to
	the trace. Hence the two conditions in Definition~\ref{df:one-point}
	hold for these $V^{\o l}$-modules with $S_\gamma$ replaced by
	$S_\gamma^{\o l}$. We still denote by $Z(a,\tau)$ the corresponding
	column of trace functions for $a\in V^{\o l}$.
	
	Let $A,b\in V^{\o l}$ be homogeneous of weights $e,d$, respectively,
	with respect to the original conformal vector and let $w=d+e$.
	
	\begin{lm}\label{lem:ell-column}
		Let $K$ be the column of traces of $\mathcal X(A,1)\mathcal X(b,x)$
		as in \eqref{eq:moddef}, where $\mathcal X(b,x)=Y_M(x^{L(0)}R(\phi)^{-1}b,x)$
		on $M$ and $x=e^{2\pi i u}$. Then $K$ is elliptic in $u$ of modular
		weight $w$, with poles of order at most $w$ only at $u=0$ modulo
		periods. Moreover, if $w>0$ and $A_{(w-1)}b\ne0$, the trace on
		the vacuum module has a pole of order $w$ at $u=0$ for generic
		$\tau\in\H$.
	\end{lm}
	\begin{proof}
		We first derive Zhu's recursive formula \cite[Proposition~4.3.4]{Zhu96}
		in the coordinate $z=2\pi i u$ under the one-point property.
		By the locality of vertex operators, the traces of the two products on each $M(n)$ agree
		after multiplication by a sufficiently large power of $x-1$.
		Since the two orders of the product bound the powers of $x$ in
		opposite directions, we obtain a Laurent polynomial in $x$.
		
		By \eqref{eq:U}, we have  for $x=e^z$ $$Y(x^{L(0)}R(\phi)^{-1}b,x-1)R(\phi)^{-1}A=R(\phi)^{-1}Y(b,z)A.$$
		Then by associativity, the coefficient of $z^{-k}$ in $K$ is
		$Z(b_{(k-1)}A,\tau)$ for all $k\geq0$.
		
		Denote by $O_j$ and $I_j$ the coefficients of $x^j$ in the expansions
		of $K$ at $x=\infty$ and $x=0$, respectively. By cyclicity of the
		trace between $M(n)$ and $M(n-j)$, we have $O_j=q^jI_j$.
		As in the proof of Lemma~\ref{lem:traces}, we apply the residue
		theorem to each coefficient of $q^{h_M-\ccharge_l/24+n}$ and obtain
		\[
		(q^j-1)I_j=O_j-I_j=\Res_{x=1}x^{-j}K\,\frac{dx}{x}
		=\Res_{z=0}e^{-jz}K\,dz.
		\]
		Taking $j=0$, we have $Z(b_{(0)}A,\tau)=0$.
		
		For $k\geq1$, let $P_k(z)=(-1)^{k-1}\partial_z^{k-1}J(z,\tau)/(k-1)!$.
		By \eqref{eq:J} and $\partial_z=x\partial_x$, the coefficient of
		$x^j$ in the expansion of $P_k(z)$ at $x=0$ is
		$\frac{(-j)^{k-1}}{(k-1)!(q^j-1)}$ for $j\ne0$.
		Thus $I_j$ is the coefficient of $x^j$ in
		$\sum_{k\geq1}P_k(z)Z(b_{(k-1)}A,\tau)$ for all $j\ne0$.
		Comparing the constant terms in $z$, we obtain
		\[
		K=Z(b_{(-1)}A,\tau)+\sum_{k\geq1}
		\bigl(P_k(z)-[z^0]P_k(z)\bigr)Z(b_{(k-1)}A,\tau).
		\]
		
		By \eqref{eq:grading}, $b_{(j)}A\in(V^{\o l})_{w-j-1}$. In
		particular, $b_{(j)}A=0$ for $j\geq w$. Then by \eqref{eq:J} and
		Definition~\ref{df:one-point}~(1), the above series for $K$ converges
		for $|q|<|x|<1$. Since $Z(b_{(0)}A,\tau)=0$, only the $P_k(z)$
		with $k\geq2$ occur in the above sum. Hence $K$ is elliptic in $u$
		with poles of order at most $w$ only at $u=0$ modulo $\Z+\tau\Z$.
		
		For any $\gamma\in\SL(2,\Z)$, we claim that
		\[
		K\left(\frac{u}{j(\gamma,\tau)},\gamma\tau\right)
		=j(\gamma,\tau)^w S_\gamma^{\o l}K(u,\tau).
		\]
		Indeed, for $-1\leq k<w$, by Definition~\ref{df:one-point}~(2),
		the coefficients of $z^{-k-1}$ on both sides are equal to
		$j(\gamma,\tau)^w S_\gamma^{\o l}Z(b_{(k)}A,\tau)$.
		Hence the difference of the two sides is holomorphic and elliptic
		in $u$ and is therefore constant. Taking $k=-1$, we see that
		this constant is zero.
		
		Now assume that $w>0$ and $A_{(w-1)}b\ne0$. By skew symmetry
		\cite[(2.3.19)]{FHL}, we have
		\[
		b_{(w-1)}A=(-1)^w A_{(w-1)}b\in\C^\times\vac^{\o l}.
		\]
		Thus the coefficient of $z^{-w}$ in the trace on $V^{\o l}$ is
		a nonzero multiple of $Z_{V^{\o l}}(\vac^{\o l},\tau)$. Since
		the latter is not identically zero, the order of the pole at
		$u=0$ is $w$ for generic $\tau\in\H$.
	\end{proof}
	
	Assume that $A\in V^{\o l}$ is primary and that
	$\pi_{h_M+n}Y_M(A,1)|_{M(m)}=0$ for $m+n<w/2-C$ and all $M$ as above.
	Since $L(j)A=0$ for $j>0$ and $\phi'(0)=1$, by
	\cite[(6.3.3)]{FBZ04} we have $R(\phi)^{-1}A=A$.
	Then by \eqref{eq:grading}, the $M$-component $K_M$ of $K$ is given by
	\[
	q^{-\nu}K_M=\sum_{n,m\geq0}c_{n,m}x^m(q/x)^n,\quad
	c_{n,m}=\tr_{M(n)}\bigl(\pi_{h_M+n}Y_M(A,1)\pi_{h_M+m}Y_M(R(\phi)^{-1}b,1)\bigr),
	\]
	where $\nu=h_M-\ccharge_l/24$. Thus $c_{n,m}=0$ if $m+n<w/2-C$.
	By Lemma~\ref{lem:ell-column}, the above power series in $x$ and $q/x$
	converges for $|x|,|q/x|<1$.
	
	The function $y=(2\pi i)^{-3}\partial_u\wp(u,\tau)$ has a simple
	zero at each of the three half-periods $Q=1/2,\tau/2,(\tau+1)/2$.
	Let $J_{r,Q}=[y^r]K$ be the coefficient of $y^r$ in the expansion
	of $K$ at $Q$. Since $y$ has weight three, the $J_{r,Q}$ form a
	column of weight $w-3r$, where the modular group permutes the
	three half-periods.
	
	\begin{lm}\label{lem:ell-cusp}
		For $0\le r\le w/3$, we have
		\[
		\ord_{1/2}J_r\ge-C_0,\qquad
		\ord_{\tau/2,(\tau+1)/2}J_r\ge(w/2-r)/2-C_0 ,
		\]
		where the orders at the cusp are computed using the real parts
		of the exponents and $C_0$ is independent of $w$ and $r$.
	\end{lm}
	\begin{proof}
		First, we consider the case $Q=1/2$. By the proof of
		Lemma~\ref{lem:ell-column}, $q^{-\nu}K_M$ has a regular expansion
		in $y$ at $1/2$ as $q\to0$, since the derivative of $y$ at $1/2$
		has a nonzero limit.
		
		For the other two half-periods, we replace $x$ by $q^{1/2}x$
		in the expansions of $K_M$ and $y$. The coefficient of $q^{\nu+j/2}$
		in $K_M$ is a Laurent polynomial in $x$ with $m+n=j$. Hence the
		order is at least $\re\nu+(w/2-C)/2$. The series converges near
		$x=\pm1$.
		By differentiating the elliptic kernel, we have
		$y=q^{1/2}(x-x^{-1}+O(q^{1/2}))$. Since the derivative of
		$q^{-1/2}y$ has a nonzero limit at $x=\pm1$, the lower bound
		for the order of the coefficient of $y^r$ decreases by $r/2$.
		These estimates are uniform for bounded $\re\tau$ as
		$\im\tau\to+\infty$.
	\end{proof}
	
	\begin{lm}\label{lem:primary}
		Suppose that $A$ is primary, $A_{(w-1)}b\ne0$ and
		$\pi_{h_M+n}Y_M(A,1)|_{M(m)}=0$ for $m+n<w/2-C$ on all tensor
		products of irreducible $V$-modules. Then $w=d+e$ is bounded
		above by a constant depending only on $V,l,C$.
	\end{lm}
	\begin{proof}
		Let $V_{1/2}=\Delta(\tau)^2/\Delta(2\tau)$, where $\Delta$ is
		the modular discriminant. Since the stabilizer of $1/2$ is
		$\Gamma_0(2)$, the modular group permutes $V_{1/2}$ and its
		weight-twelve transforms $V_{\tau/2}$ and $V_{(\tau+1)/2}$.
		None of these functions vanishes on $\H$. By the transformation
		formula for $\Delta$ under $\tau\mapsto-1/\tau$, their orders at
		the cusp are $0,3/2,3/2$, respectively.
		
		Let $b_0,B_0$ be positive integers such that $b_0>C_0$
		and $11-12B_0<1-3|\mathscr W|^l$. For $0\leq r\leq w/3$, let
		$L_r=\lfloor(w-3r)/12\rfloor+b_0+B_0$ and
		$G_Q=\Delta^{b_0}V_Q^{-L_r}J_{r,Q}$. By Lemma~\ref{lem:ell-cusp},
		$\ord_q G_{1/2}\geq b_0-C_0>0$. For $Q=\tau/2,(\tau+1)/2$, since
		$r\leq w/3$, we have $$\ord_q G_Q\geq b_0-3L_r/2+(w/2-r)/2-C_0
		\geq w/12-(b_0+3B_0)/2-C_0>0$$ for $w$ sufficiently large.
		
		Let $f_1,\ds,f_s$ be a basis of the space spanned by the entries
		of the three $G_Q$. By Lemma~\ref{lem:ell-column}, this space
		is invariant under the action of $\SL(2,\Z)$ of weight
		$\kappa=w-3r+12b_0-12L_r\leq11-12B_0$. Assume that $s>0$.
		Since $f_1,\ds,f_s$ are linearly independent, we have
		\[
		W(\tau)=\det\bigl(\partial_\tau^{k-1}f_i(\tau)\bigr)_{1\leq i,k\leq s}
		\not\equiv0.
		\]
		By the above estimates and Cauchy's estimate, each
		$\partial_\tau^{k-1}f_i$ vanishes at the cusp. Hence so does $W$.
		
		Let $f=(f_1,\ds,f_s)^t$, and let
		$\rho\colon\SL(2,\Z)\to\mathrm{GL}_s(\C)$ be the representation given by 
		\[
		f(\gamma\tau)=j(\gamma,\tau)^\kappa\rho(\gamma)f(\tau),
		\qquad \gamma\in\SL(2,\Z).
		\]
		Since $\partial_\tau(\gamma\tau)=j(\gamma,\tau)^{-2}$,
		by the chain rule and the Leibniz rule, we have
		\[
		j(\gamma,\tau)^{-s(s-1)}W(\gamma\tau)
		=\det\bigl(\partial_\tau^{k-1}(f_i(\gamma\tau))\bigr)_{1\leq i,k\leq s}=j(\gamma,\tau)^{s\kappa}\det\rho(\gamma)W(\tau).
		\]
		Since $\SL(2,\Z)$ has finite abelianization, we have
		$(\det\rho)^m=1$ for some positive integer $m$. Thus $W^m$ is a
		nonzero holomorphic modular form of weight
		\[
		ms(\kappa+s-1)\leq ms(11-12B_0+3|\mathscr W|^l-1)<0,
		\]
		a contradiction. Hence $s=0$. Thus for $w$ sufficiently large, we have
		\[
		J_{r,Q}=\Delta^{-b_0}V_Q^{L_r}G_Q=0,\qquad
		0\leq r\leq w/3,\quad
		Q=\tfrac12,\tfrac{\tau}{2},\tfrac{\tau+1}{2}.
		\]
		
		By Lemma~\ref{lem:ell-column}, for generic $\tau\in\H$, the only
		pole of $K_{V^{\o l}}$ modulo $\Z+\tau\Z$ is $u=0$.
		Since $y$ is a local coordinate at each $Q$, by ellipticity we have
		\[
		w=-\ord_{u=0}K_{V^{\o l}}
		\geq\sum_Q\ord_Q K_{V^{\o l}}
		\geq3(\lfloor w/3\rfloor+1)>w,
		\]
		a contradiction.
	\end{proof}

	\subsection{Proof of the main theorem}\label{subsec:proof-goal}
	The most difficult part of the proof of Theorem~\ref{thm:goal} is the implication $(2)\implies (3)$. We first prove a lemma first. 
	
	Assume that $V$ satisfies $(2)$ in Theorem~\ref{thm:goal}, i.e.,
	$V$ has the one-point property. Let $h$ be as in
	Lemma~\ref{lem:nullrho}. By Lemmas~\ref{lem:cs-weak}
	and~\ref{lem:cs-eval}, for each $M\in\mathscr W$, $M^\#$ is
	irreducible and $\Ifusion[M][M^\#][V]\ne0$. Hence the hypothesis
	of Theorem~\ref{thm:main} is satisfied.
	
	For $l=1,3$, let $H$ and $\Omega$ denote the sums of the currents
	$h$ and the conformal vectors $\cfv$ on $V^{\o l}$, respectively.
	Denote by $\pi_{d,\alpha}$ the projection onto the subspace of
	weight $d$ and charge $\alpha$.
	
	\begin{lm}\label{lem:homogeneous-bound}
		Let $f=f\pi_{d,\alpha}$ be a nonzero linear functional on $V^{\o l}$
		vanishing on $C_2(V^{\o l})$ and on the images of $H_{(-1)}$
		and $\Omega_{(-1)}$. Suppose that for every tensor product
		$M=W^1\o\cdots\o W^l$ with $W^1,\ds,W^l\in\mathscr W$, we have
		\begin{equation}\label{eq:tangent}
			f(I_M(y,1)x)=0\qquad
			(y\in M(m),\ x\in M^\#(s),\ m+s<d-C).
		\end{equation}
		Then $d$ is bounded above by a constant depending only on $V,l,C$.
	\end{lm}
	\begin{proof}
		By the pairing of the joint eigenspaces in Subsection~\ref{sec:cs-pair},
		there exists $A\in V^{\o l}$ of weight $e=d-\alpha$ and charge
		$-\alpha$ such that $f(a)=B(a,A)$.
		Then $A$ has shifted weight $w/2$, where $w=d+e$.
		We first show that $A$ is primary with respect to $\Omega$.
		
		By the invariance of $B$, the transposes of $L'(j)$ and $H_{(j)}$
		acting on the second argument are $L'(-j)$ and $-H_{(-j)}$,
		respectively. For $j>0$, $f$ vanishes on the images of both
		transposes. Indeed, $L'(-1)=T$,
		$L'(-2)=\Omega_{(-1)}+\tfrac12 H_{(-2)}$, and the remaining modes
		apart from $H_{(-1)}$ have image in $C_2(V^{\o l})$.
		Since $B$ is nondegenerate, we have $L'(j)A=H_{(j)}A=0$ for $j>0$.
		Thus $L(j)A=0$ for $j>0$ since $L(j)=L'(j)+(j+1)H_{(j)}/2$.
		
		Let $b$ be of weight $d$ and charge $\alpha$ such that $f(b)\ne0$.
		By the invariance of $B$, taking the coefficient of $z^{-w}$ in
		$B(Y(A,z)b,\vac)$, we obtain
		\begin{equation}\label{eq:pole}
			B(A_{(w-1)}b,\vac)=e^{\pi i w/2}B(b,A)\ne0.
		\end{equation}
		By Lemma~\ref{lem:bridge}, \eqref{eq:tangent} implies \eqref{eq:gapmod}.
		Then by Lemma~\ref{lem:primary}, $w$ is bounded above in terms of
		$V,l,C$. Since $e\ge0$, the assertion follows.
	\end{proof}

	\begin{customthm}{A}
		Let $V$ be a rational VOA of CFT type. Assume that every irreducible
		admissible $V$-module is $C_1$-cofinite. Then the following
		conditions are equivalent.
		\begin{enumerate}
			\item $V$ is finitely strongly generated.
			\item $V$ has the one-point property (Definition~\ref{df:one-point}).
			\item $V$ is $C_2$-cofinite.
		\end{enumerate}
	\end{customthm}
	\begin{proof}
		(1) $\Rightarrow$ (2). Since $V$ is rational, by
		\cite[Theorem~8.1]{DLM98}, $A(V)$ is semisimple.
		Then by Theorem~\ref{thm:mod} in the appendix,
		$V$ has the one-point property.
		
		(2) $\Rightarrow$ (3). Assume that $V$ has the one-point property.
		We first show that the augmentation is the only character of $R_V$
		by applying Lemma~\ref{lem:homogeneous-bound} to the case $l=3$.
		
		Let $p\colon R_V\to\C$ be any character as in \eqref{eq:Characterp}.
		For $\lambda\in\C^\times$ and homogeneous $a\in V$, let
		$p_\lambda(a)=\lambda^{\wt a}p(a)$.
		Let $\zeta$ be a primitive cube root of unity and let
		\[
		P=p\o p_\zeta\o p_{\zeta^2}.
		\]
		We claim that $P$ is a character of the $C_2$-algebra of $V^{\o3}$.
		Indeed, let $a^i,b^i\in V$, $1\leq i\leq3$. For $j=1,2$, we have
		\[
		(a^1\o a^2\o a^3)_{(-j)}(b^1\o b^2\o b^3)
		=\sum_{k_1+k_2+k_3=-j-2}
		a^1_{(k_1)}b^1\o a^2_{(k_2)}b^2\o a^3_{(k_3)}b^3.
		\]
		If $k_i\leq-2$ for some $i$, then $a^i_{(k_i)}b^i\in C_2(V)$.
		Hence for $j=2$, $P$ vanishes on every summand on the right-hand
		side. For $j=1$, we only need to consider $k_1=k_2=k_3=-1$.
		Then the claim follows since $p,p_\zeta$ and $p_{\zeta^2}$ are
		characters of $R_V$.
		
		Note that
		\[
		P(H)=(1+\zeta+\zeta^2)p(h)=0,\qquad
		P(\Omega)=(1+\zeta^2+\zeta^4)p(\cfv)=0.
		\]
		Let $f=P\pi_{d,\alpha}$. Since $C_2(V^{\o3})$ is graded by weight
		and charge, $f(C_2(V^{\o3}))=0$. Moreover, for $u=H,\Omega$ and
		$a\in V^{\o3}$, we have
		\[
		f(u_{(-1)}a)=P(u_{(-1)}\pi_{d-\wt u,\alpha}a)
		=P(u)P(\pi_{d-\wt u,\alpha}a)=0,
		\]
		where the first equality follows from the fact that both $H$ and
		$\Omega$ have charge zero.
		
		It remains to show \eqref{eq:tangent}. Let $M=W^1\o W^2\o W^3$,
		where $W^i\in\mathscr W$. By linearity, we may assume that
		$y=y^1\o y^2\o y^3$ and $x=x^1\o x^2\o x^3$, where
		$y^i\in W^i(m_i)$ and $x^i\in(W^i)^\#(s_i)$ are charge
		eigenvectors. By the commutator formula for $h_{(0)}$, the charge of
		each nonzero coefficient of $I_{W^i}(y^i,z)x^i$ is the sum of
		the charges of $y^i$ and $x^i$. Hence if $f(I_M(y,1)x)\ne0$,
		there exist $d_1,d_2,d_3$ with $d_1+d_2+d_3=d$ such that
		\[
		p_{\zeta^{i-1}}\bigl(\pi_{d_i}I_{W^i}(y^i,1)x^i\bigr)\ne0,
		\qquad 1\leq i\leq3.
		\]
		Then by \eqref{eq:good}, $d_i\leq m_i+s_i+C_i$ for $1\leq i\leq3$.
		Since $\mathscr W$ is finite, we may take $C$ to be the maximum
		of $C_1+C_2+C_3$ over all such triples. Thus
		$d\leq m+s+C$, where $m=\sum_i m_i$ and $s=\sum_i s_i$.
		Hence \eqref{eq:tangent} holds for $f=P\pi_{d,\alpha}$ with
		$C$ independent of $d$ and $\alpha$. Then by
		Lemma~\ref{lem:homogeneous-bound}, we have $P\pi_{d,\alpha}=0$
		for all sufficiently large $d$ and all $\alpha$.
		
		Let $a\in V_+$ be of charge $\gamma$. Since $\wt a>0$,
		for $r$ sufficiently large, we have
		\[
		0=P\pi_{r\wt a,r\gamma}
		\bigl((a_{(-1)})^r\vac\o\vac\o\vac\bigr)
		=p\bigl((a_{(-1)})^r\vac\bigr)=p(a)^r.
		\]
		Thus $p(a)=0$. By Lemma~\ref{lem:cs-vac}, $V_+$ is spanned by such
		$a$, and hence $p(V_+)=0$. Since $p(\vac)=1$,
		the character $p$ in \eqref{eq:Characterp} is the augmentation
		of $R_V$.
		
		Denote $R=R_V$ and $R_+=\bigoplus_{j>0}R_j$. 
		Now we show that $\dim R_+/R_+^2<\infty$ by applying
		Lemma~\ref{lem:homogeneous-bound} to $l=1$. Suppose that $\dim R_+/R_+^2=\infty$. Since each $R_j=(V_j+C_2(V))/C_2(V)$ is
		finite-dimensional, we have $(R_+/R_+^2)_d\neq 0$ for any $d$ that is large enough. Choose such a $d>2$, let $f$ be a nonzero linear
		functional on $R_+/R_+^2$ supported in weight $d$ and charge
		$\alpha$. We use the same notation$f$ for its pullback to $V_+$ extended
		by zero on $\vac$. Then $f(C_2(V))=0$ and
		$f(a_{(-1)}b)=0$ for all $a,b\in V_+$. In particular, $f$ vanishes
		on the subspaces $h_{(-1)}V$ and $\cfv_{(-1)}V$, since $h\in V_1$, $\cfv\in V_2$ and $d>2$.
		
		For $M\in\mathscr W$, we attach $M$ and $M^\#$ to $z_1=1$ and
		$z_2=0$, respectively. Let $\z=(1,0)$ and let
		$\lambda\in(M\o M^\#)^*$ be defined by
		$\lambda(y\o x)=f(I_M(y,1)x)$ for $y\in M$ and $x\in M^\#$.
		Then by \eqref{eq:rd-block}, we have
		\[
		\lambda\sigma_{\z}(\cfv,x)=d\lambda,\qquad
		\lambda\sigma_{\z}(u,g)=0\quad(0<\wt u<d,\ \deg g<0).
		\]
		Indeed, $fL(0)=df$ and $u_{(-j)}V\subseteq C_2(V)$ for $j\geq2$.
		For $j=1$, we only need to consider $u_{(-1)}V_{d-\wt u}$, which
		is annihilated by $f$ since $d-\wt u>0$.
		
		Let $y\in M(m)$ and $x\in M^\#(s)$ with $m+s<d$. As in the proof
		of Lemma~\ref{lem:ann}, we use induction on $m+s$ to express
		$\lambda(y\o x)$ in terms of its values on the lifts modulo $C_1$.
		First, assume that $y=u_{(-1)}v$, where $u\in V_+$ and $v\in M$
		are homogeneous. Since $0<\wt u\leq m<d$, taking $g=(x-1)^{-1}$
		in the second identity, we have
		\[
		\lambda(u_{(-1)}v\o x)=\sum_{j\geq0}\lambda(v\o u_{(j)}x).
		\]
		The total level of each nonzero summand is $m+s-j-1<m+s$.
		If $x=u_{(-1)}v$, we take $g=x^{-1}$ and apply the same argument.
		
		The operator $\sigma_{\z}(\cfv,x)$ raises the total level by at most
		one. Assume that $d$ is greater than the maximum total level of the
		lifts plus one. By reducing the action of $\sigma_{\z}(\cfv,x)$ on
		the lifts, we obtain a matrix independent of $d$ and $f$.
		By the first identity, the column of values of $\lambda$ on the
		lifts is zero unless $d$ is an eigenvalue of this matrix.
		Since $\mathscr W$ is finite, this column is zero for every $M$
		when $d$ is sufficiently large. Then by the above reduction,
		\eqref{eq:tangent} holds with $C=0$, contradicting
		Lemma~\ref{lem:homogeneous-bound}.
		
		Hence $R_+/R_+^2$ is finite-dimensional. By induction on weight,
		homogeneous lifts of a basis of $R_+/R_+^2$ generate $R$.
		Since the augmentation is the only character of $R$, by the
		Nullstellensatz \cite[Chapter~I, \S1]{Hartshorne}, each generator
		of positive weight is nilpotent. Hence $\dim R_V<\infty$, i.e.,
		$V$ is $C_2$-cofinite.
		
		(3) $\Rightarrow$ (1). Since $\dim R_V<\infty$, by
		\cite[Propositions~3.4 and~3.16]{KL} and \cite[Theorem~4.11]{Li05},
		homogeneous lifts of a basis of $(R_V)_+$ form a finite strong
		generating set of $V$.
	\end{proof}
	
	

	\appendix
	\section{Finite strong generation and the one-point property}
	
	Throughout the appendix, let $V$ be a finitely strongly generated
	VOA of CFT type such that $A(V)$ is semisimple. We write $A=A(V)$.
	We do not assume $C_2$-cofiniteness.
	Let $\mathscr W=\{W^1,\ldots,W^r\}$ be a complete set of
	representatives of the irreducible admissible $V$-modules, where
	$W^i(0)\ne0$ for $1\leq i\leq r$. By \cite[Theorem~2.2.2]{Zhu96},
	$\{W^1(0),\ds,W^r(0)\}$ is a complete set of representatives of
	the irreducible $A$-modules.
	Let $h_i$ be the scalar by which $[\cfv]$ acts on $W^i(0)$. Since
	$W^i(0)$ generates $W^i$, $L(0)$ acts on $W^i(n)$ by $h_i+n$.
	
	With the notation in \eqref{eq:moddef}, let $Z_i=Z_{W^i}$. For
	$\gamma=\twobytwo{a}{b}{c}{d}\in\SL(2,\Z)$
	and homogeneous $u\in V$, let
	\[
	(Z_i|_{\gamma})(u,\tau)
	=(c\tau+d)^{-\wt u}Z_i(u,\gamma\tau),
	\]
	and extend $Z_i|_{\gamma}$ linearly to $V$.
	
	\begin{thm}\label{thm:mod}
		Let $V$ be as above. Then the series $Z_i(u,\tau)$ converge
		locally uniformly on $\H$ for all $u\in V$. Moreover,
		there exists a representation $\rho\colon\SL(2,\Z)\to\mathrm{GL}_r(\C)$
		such that
		\begin{equation}\label{eq:main}
			Z_i(u,\gamma\tau)=(c\tau+d)^{\wt u}
			\sum_{j=1}^r \rho(\gamma)_{ij}Z_j(u,\tau)
		\end{equation}
		for all homogeneous $u\in V$ and $\gamma\in\SL(2,\Z)$.
	\end{thm}
	
	The main step in the proof of Theorem~\ref{thm:mod} is to show
	that any linear combination of the $Z_i|_{\gamma}$ vanishing to all
	orders at the cusp is zero. For this purpose, we need the estimates
	in Lemma~\ref{lem:reduction}.
	
	\section{Trace relations and their transformation}
	
	\subsection{The change of coordinate}
	Let $\phi(z)=e^z-1$. With the notation in \cite[\S6.3.1]{FBZ04},
	we have
	\begin{equation}\label{eq:U}
		\begin{gathered}
			R(\phi)^{-1}\vac=\vac,\qquad R(\phi)^{-1}TR(\phi)=T+L(0),\\
			R(\phi)^{-1}Y(a,z)R(\phi)=Y(e^{zL(0)}R(\phi)^{-1}a,e^z-1),\\
			R(\phi)^{-1}\cfv=\cfv-\tfrac{\ccharge}{24}\vac .
		\end{gathered}
	\end{equation}
	The third identity is \cite[Lemma~6.5.6]{FBZ04} for
	$\phi_z(t)=\phi(z+t)-\phi(z)=e^z\phi(t)$, since
	$R(\phi_z)^{-1}=e^{zL(0)}R(\phi)^{-1}$.
	
	We give a direct proof of \eqref{eq:U}.
	By the Virasoro relations
	\cite[(2.2.9)]{FHL}, we have
	\[
	e^{\frac12 L(1)}Te^{-\frac12 L(1)}
	=T+L(0)+\frac14 L(1).
	\]
	Since $[L(2),T]=3L(1)$, we have
	\[
	e^{-\frac1{12}L(2)}\left(T+L(0)+\frac14 L(1)\right)
	e^{\frac1{12}L(2)}
	=T+L(0)+\sum_{j\geq2}a_jL(j)
	\]
	for some $a_j\in\C$. Similarly, since $[L(j+1),T]=(j+2)L(j)$,
	we may choose $b_j\in\C$ for $j\geq3$ successively so that
	conjugation by the product
	\[
	\cdots e^{b_3L(3)}e^{-\frac1{12}L(2)}e^{\frac12 L(1)}
	\]
	takes $T$ to $T+L(0)$. By the grading of $V$, the product and
	its inverse are well defined on $V$.
	
	Taking $L(j)=-t^{j+1}\partial_t$ for $j\geq-1$ in the above
	calculation, the product takes $-\partial_t$ to $-(1+t)\partial_t$
	by conjugation. Hence it acts by the substitution
	$t\mapsto\log(1+t)=\phi^{-1}(t)$ by the chain rule. Thus the product
	on $V$ is $R(\phi)^{-1}$ by \cite[\S6.3.1]{FBZ04}.
	Clearly $R(\phi)^{-1}\vac=\vac$. Since $L(2)\cfv=\frac{\ccharge}{2}\vac$ and
	$L(j)\cfv=0$ for $j=1$ or $j>2$, the last identity in
	\eqref{eq:U} follows.
	
	Let $a,b\in V$ be homogeneous. For any $j_1,\ldots,j_s>0$,
	let $r=j_1+\cdots+j_s$. By the commutator formula
	\cite[(2.3.13)]{FHL} applied to $Y(\cfv,z_1)$ and $Y(a,z)$,
	we see by induction on $s$ that
	\[
	[L(j_1),[\cdots,[L(j_s),Y(a,z)]\cdots]]
	\]
	is a linear combination of $z^kY(u,z)$, where $u\in V$ is
	homogeneous of weight $\wt a+k-r$. Hence $r\leq\wt a+k$. Moreover, the coefficient
	of $z^m$ in $z^kY(u,z)b$ has weight $\wt a+\wt b+m-r$, so $r$
	is also bounded for fixed $m$. Since only finitely many commutators
	occur for each $r$, we have $R(\phi)^{-1}Y(a,z)R(\phi)=Y(B(z),z)$ for some
	$B(z)\in V[\![z]\!]$. Applying both sides to $\vac$, we obtain
	\[
	e^{zT}B(z)=e^{z(T+L(0))}R(\phi)^{-1}a
	=e^{(e^z-1)T}e^{zL(0)}R(\phi)^{-1}a .
	\]
	The third identity in \eqref{eq:U} follows from the translation
	property \cite[(2.3.17)]{FHL}.
	
	\subsection{Zhu's trace identities}
	
	For $\tau\in\H$ and $q=e^{2\pi i\tau}$, let
	\begin{align}
		J(z,\tau)&=\frac{e^z}{e^z-1}-\frac12+
		\sum_{m\geq1}\frac{q^m}{1-q^m}(e^{-mz}-e^{mz}),\label{eq:J}\\
		P(z,\tau)&=-\partial_zJ(z,\tau).\label{eq:P}
	\end{align}
	The principal parts of $J(z,\tau)$ and $P(z,\tau)$ at $z=0$ are
	$z^{-1}$ and $z^{-2}$, respectively. The coefficients of their
	Laurent expansions at $z=0$ are holomorphic on $\H$ and at $q=0$.
	For $a,b\in V$, let
	\[
	R(a,b)=\Res_{z=0}P(z,\tau)Y(a,z)b\,dz,\qquad
	S(b)=\Res_{z=0}J(z,\tau)Y(\cfv,z)b\,dz.
	\]
	By the lower truncation property, only finitely many modes of
	$a$ and $\cfv$ occur in $R(a,b)$ and $S(b)$, respectively.
	
	By Lemma~\ref{lem:pbw}~(1) below, $\dim W^i(n)<\infty$ for all
	$n\geq0$. Thus for any $b\in V$, we have
	\[
	Z_i(b)=Z_i(b,\tau)
	=q^{h_i-\ccharge/24}\sum_{n\geq0}\tr_{W^i(n)}o(R(\phi)^{-1}b)q^n
	\in q^{h_i-\ccharge/24}\C[\![q]\!].
	\]
	With the change of coordinate in \eqref{eq:U}, we recall the
	following trace identities of Zhu \cite[Propositions~4.3.5 and~4.3.6, Lemma~4.4.3]{Zhu96}.
	
	\begin{lm}\label{lem:traces}
		For any $a,b\in V$ and $1\leq i\leq r$, we have
		\[
		Z_i(a_{(0)}b)=0,\qquad Z_i(R(a,b))=0,\qquad
		Z_i(S(b))=\frac{1}{2\pi i}\partial_\tau Z_i(b),
		\]
		where we extend $Z_i$ to $V[\![q]\!]$ by $\C[\![q]\!]$-linearity.
	\end{lm}
	\begin{proof}
		Let $x=e^z$ and let $\mathcal X(a,x)=Y_{W^i}(x^{L(0)}R(\phi)^{-1}a,x)$.
		By \eqref{eq:U}, we have
		$R(\phi)^{-1}Y(a,z)b=Y(x^{L(0)}R(\phi)^{-1}a,x-1)R(\phi)^{-1}b$.
		Then by associativity, for $K=1,J,P$, we have
		\[
		Z_i\left(\Res_{z=0}K(z)Y(a,z)b\,dz\right)
		=\Res_{x=1}K(z)\tr_{W^i}\left(q^{L(0)-\ccharge/24}
		\mathcal X(a,x)\mathcal X(b,1)\right)\frac{dx}{x}.
		\]
		We first show that for each $n\geq0$, the following two series
		\[
		\tr_{W^i(n)}\bigl(\mathcal X(a,x)\mathcal X(b,1)\bigr),\qquad
		\tr_{W^i(n)}\bigl(\mathcal X(b,1)\mathcal X(a,x)\bigr)
		\]
		are the expansions of the same rational function of $x$ at
		$\infty$ and $0$, respectively, with poles only at $0,1,\infty$.
		Indeed, by \eqref{eq:grading}, the coefficient of $x^j$ in
		$\mathcal X(a,x)$ maps $W^i(m)$ to $W^i(m+j)$. Thus in the first
		trace, the coefficient of $x^j$ is zero for $j>n$, since
		$W^i(n-j)=0$. Similarly, in the second trace, the
		coefficient of $x^j$ is zero for $j<-n$, since $W^i(n+j)=0$.
		By locality, multiplying the two series by $(x-1)^N$ for $N$
		sufficiently large, we obtain the same Laurent polynomial in $x$.
		
		Denote by $O_j$ and $I_j$ the coefficients of $x^j$ in the
		expansions of
		$\tr_{W^i}(q^{L(0)-\ccharge/24}\mathcal X(a,x)\mathcal X(b,1))$
		at $x=\infty$ and $x=0$, respectively. By cyclicity of the trace
		between $W^i(n)$ and $W^i(n-j)$, we have $O_j=q^jI_j$.
		By \eqref{eq:J} and \eqref{eq:P}, the coefficient of $q^0$ in
		$K$ is a rational function of $x$ with poles only at $0,1,\infty$,
		and the coefficients of $q^m$ for $m\geq1$ are Laurent polynomials
		in $x$. Thus we may apply the residue theorem on $\P^1$
		to each coefficient of $q^{h_i-\ccharge/24+n}$ in the above
		differential.
		
		Taking $K=1$, we have $Z_i(a_{(0)}b)=O_0-I_0=0$.
		For $j\ne0$, by \eqref{eq:J}, the coefficients of $x^{-j}$ in
		the expansions of $J$ at $\infty$ and $0$ are
		$\frac{1}{1-q^j}$ and $\frac{q^j}{1-q^j}$, respectively, and the
		constant terms are $\frac12$ and $-\frac12$, respectively.
		Since $P=-x\partial_xJ$, we have
		\begin{align*}
			Z_i(R(a,b))&=\sum_{j\ne0}j\,\frac{O_j-q^jI_j}{1-q^j}=0,\\
			Z_i\left(\Res_{z=0}J(z,\tau)Y(a,z)b\,dz\right)
			&=\frac{O_0+I_0}{2}+\sum_{j\ne0}\frac{O_j-q^jI_j}{1-q^j}\\
			&=\tr_{W^i}\left(q^{L(0)-\ccharge/24}o(R(\phi)^{-1}a)o(R(\phi)^{-1}b)\right).
		\end{align*}
		Since $o(R(\phi)^{-1}\cfv)=L(0)-\ccharge/24$ by \eqref{eq:U}, taking $a=\cfv$
		in the last equality, we obtain
		$Z_i(S(b))=q\partial_q Z_i(b)=(2\pi i)^{-1}\partial_\tau Z_i(b)$.
	\end{proof}
	
	\subsection{Covariance}
	For any $\gamma=\twobytwo{a}{b}{c}{d}\in\SL(2,\Z)$,
	let $j=j(\gamma,\tau)=c\tau+d$. We first show that
	\begin{equation}\label{eq:gamma}
		j^{-1} J(z/j,\gamma\tau)=J(z,\tau)+\frac{cz}{2\pi i j},\qquad
		j^{-2} P(z/j,\gamma\tau)=P(z,\tau)-\frac{c}{2\pi i j}.
	\end{equation}
	Indeed, we can write the right-hand side of \eqref{eq:J} as
	\[
	-\tfrac12+\sum_{n\in\Z}
	\left(\frac{e^{z-2\pi i n\tau}}{e^{z-2\pi i n\tau}-1}
	-\mathbf1_{\{n>0\}}\right).
	\]
	Thus $J$ is odd with simple poles of residue one at the points
	of $2\pi i(\Z+\tau\Z)$. Under translations by $2\pi i$ and
	$2\pi i\tau$, the increments of $J$ are $0$ and $-1$, respectively.
	Since $1/j=a-c\gamma\tau$ and $\tau/j=-b+d\gamma\tau$, the
	difference of the two sides of the first identity in
	\eqref{eq:gamma} is an odd, entire, doubly periodic function.
	Hence it is zero. Differentiating with respect to $z$, we obtain
	the second identity.
	
	\begin{lm}\label{lem:covariance}
		Assume that the trace functions converge locally uniformly on $\H$. Then for any
		$i$ and $\gamma\in\SL(2,\Z)$, we have
		\begin{equation}\label{eq:relations}
			\begin{gathered}
				(Z_i|_{\gamma})(u_{(0)}v)=0,\qquad (Z_i|_{\gamma})(R(u,v))=0,\\
				(Z_i|_{\gamma})(S(v))=\frac{1}{2\pi i}\partial_\tau (Z_i|_{\gamma})(v)
			\end{gathered}
		\end{equation}
		on $\H$ for all $u,v\in V$.
	\end{lm}
	\begin{proof}
		We may assume that $u,v\in V$ are homogeneous. By Lemma~\ref{lem:traces}
		and homogeneity, we obtain the first identity. Denote by
		$R_\tau$ and $S_\tau$ the residues corresponding to $\tau$. Then by
		\eqref{eq:gamma}, we have
		\begin{align*}
			(Z_i|_{\gamma})(R_\tau(u,v))
			&=j^{-\wt u-\wt v-1} Z_i(R_{\gamma\tau}(u,v),\gamma\tau)
			+\frac{c}{2\pi i j}(Z_i|_{\gamma})(u_{(0)}v),\\
			(Z_i|_{\gamma})(S_\tau(v))
			&=j^{-\wt v-2}Z_i(S_{\gamma\tau}(v),\gamma\tau)
			-\frac{c}{2\pi i j}(Z_i|_{\gamma})(\cfv_{(1)}v).
		\end{align*}
		By Lemma~\ref{lem:traces}, the first expression is zero. Since
		$\cfv_{(1)}v=(\wt v)v$, by the chain rule the second expression
		is equal to $(2\pi i)^{-1}\partial_\tau\bigl(j^{-\wt v}Z_i(v,\gamma\tau)\bigr)$.
	\end{proof}
	
	\section{Quantitative estimates for words of modes}
	\label{sec:bounds}
	
	We may assume that $V\ne\C\vac$. Let us fix a finite set of
	homogeneous strong generators of $V$ in $V_+$. For $d\geq0$, let
	\begin{equation}\label{eq:strong-words}
		\calW_d=\left\{g^1_{(-m_1)}\cdots g^l_{(-m_l)}\vac
		\;\middle|\; l\geq0,\ m_i\geq1,\ \sum_{i=1}^l(\wt g^i+m_i-1)\leq d\right\},
	\end{equation}
	where each $g^i$ is one of the above generators and the empty word
	is $\vac$. We call $g^1_{(-m_1)}\cdots g^l_{(-m_l)}\vac$ a
	{\em strong word} of weight $\sum_{i=1}^l(\wt g^i+m_i-1)$. Thus
	$\calW_d$ is the finite set of strong words of weight at most $d$
	and spans $\bigoplus_{j=0}^d V_j$. For any product $X$ of modes
	of the generators, we use the following notation
	\begin{equation}\label{eq:gen-weights}
		X=g^1_{(n_1)}\cdots g^k_{(n_k)},\qquad
		s(X)=\sum_{j=1}^k\wt g^j,\qquad n_1,\ds,n_k\in\Z.
	\end{equation}
	
	\subsection{Expanding fixed inputs}
	Fix a finite set of homogeneous vectors in $V$ and let $a$ be one
	of them. Consider the action of $a_{(m)}$ on $V$ or $W^i$, where
	both the initial and the final levels belong to $[0,M]$. We may
	write this action as a linear combination of products $X$ as in
	\eqref{eq:gen-weights} with $s(X)\leq\wt a$. We may take all the intermediate levels in
	$[0,M+\wt a]$ and the sum of the absolute values of the coefficients
	to be at most $C(1+M)^C$.
	
	Indeed, we write $a$ as a linear combination of strong words of
	the same weight. Their vertex operators are iterated normally
	ordered products with a derivative of a generator field on the
	left at each step. Differentiation introduces a polynomial in
	the mode index $m$, where $|m|$ is bounded by $M$ plus a fixed
	constant. Recall that
	\begin{equation}\label{eq:modnormal}
		(a_{(-1)}b)_{(m)}
		=\sum_{\ell<0}a_{(\ell)}b_{(m-\ell-1)}
		+\sum_{\ell\ge0}b_{(m-\ell-1)}a_{(\ell)} .
	\end{equation}
	By \eqref{eq:grading}, the intermediate level belongs to $[0,M]$
	in the first sum and $[0,M+\wt a]$ in the second sum. Thus only
	$O(1+M)$ terms are nonzero. The assertion follows by induction on
	the length of the strong word.
	
	\begin{lm}\label{lem:pbw}
		Let $W^i\in\mathscr W$. Fix a finite set of homogeneous vectors
		in $V$. Then the following hold.
		\begin{enumerate}
			\item For any $n\geq0$, we have
			\begin{equation}\label{eq:PBW}
				\dim W^i(n)\leq\exp(C\sqrt{n+1})<\infty.
			\end{equation}
			\item For any $M,L\geq1$, there exist norms on $W^i(n)$,
			$0\leq n\leq M$, such that for any $u\in W^i(n)$ and any
			$a^1,\ds,a^l$ in the above finite set with $l\leq L$, we have
			\[
			\|a^1_{(m_1)}\cdots a^l_{(m_l)}u\|
			\leq (2+M+L)^{C(l+1)}\|u\|,
			\]
			provided that $0\leq n+\sum_{j=k}^l\deg a^j_{(m_j)}\leq M$
			for all $1\leq k\leq l$.
			\item Let $w$ be a strong word of weight $d$ and let $a^1,\ds,a^l$
			be as in (2) with $l\leq2$.
			Assume that $0\leq d+\sum_{j=k}^l\deg a^j_{(m_j)}\leq d+C_0$
			for all $1\leq k\leq l$, where $C_0\geq0$ is fixed. Then we have
			\[
			a^1_{(m_1)}\cdots a^l_{(m_l)}w=\sum_v c_v\,v,\qquad
			\sum_v|c_v|\leq\exp(C(d+1)\log(d+2)),
			\]
			where $v$ runs through the strong words of weight
			$d+\sum_{j=1}^l\deg a^j_{(m_j)}$.
		\end{enumerate}
		The constant $C>0$ depends only on $V$ and the above finite set,
		and in (3) also on $C_0$.
	\end{lm}
	\begin{proof}
		(1) Since $W^i$ is generated by $W^i(0)$, by \eqref{eq:modnormal}
		and the discussion above, a general spanning element of $W^i(n)$
		is of the form
		\[
		g^1_{(m_1)}\cdots g^k_{(m_k)}u,\qquad u\in W^i(0),\qquad
		\sum_{j=1}^k\deg g^j_{(m_j)}=n,
		\]
		where $g^1,\ds,g^k$ are strong generators of $V$.
		Fix a total order on the modes of the generators such that the
		modes of positive degree precede those of nonpositive degree.
		For any two generators $g,g'$, by the commutator formula, we have
		\begin{equation}\label{eq:bracket}
			[g_{(m)},g'_{(s)}]
			=\sum_{j\geq0}\binom mj(g_{(j)}g')_{(m+s-j)}.
		\end{equation}
		Since $\wt(g_{(j)}g')=\wt g+\wt g'-j-1<\wt g+\wt g'$, by
		\eqref{eq:modnormal} each nonzero summand on the right-hand side
		is a linear combination of products $X$ with $s(X)<\wt g+\wt g'$.
		Thus by induction on $\sum_{j=1}^k\wt g^j$ and then on the number
		of inversions, we may assume that the modes in the above spanning
		element are ordered.
		
		By \eqref{eq:grading}, $g_{(m)}W^i(0)=0$ if
		$\deg g_{(m)}<0$ and $g_{(m)}W^i(0)\subseteq W^i(0)$ if
		$\deg g_{(m)}=0$. Thus it suffices to consider the ordered
		products of modes of positive degree acting on $W^i(0)$.
		Let $p$ be the number of strong generators. For each generator
		$g$ and each $k\geq1$, the only mode of $g$ of degree $k$ is
		$g_{(\wt g-k-1)}$. Since $A$ is semisimple and $W^i(0)$ is a
		simple $A$-module, we have $\dim W^i(0)<\infty$.
		Hence for any $t>0$, we have
		\[
		e^{-nt}\dim W^i(n)\leq\sum_{j\geq0}e^{-jt}\dim W^i(j)
		\leq\dim W^i(0)\prod_{k\geq1}(1-e^{-kt})^{-p}.
		\]
		Since $-p\sum_{k\geq1}\log(1-e^{-kt})
		=p\sum_{j\geq1}\frac{1}{j(e^{jt}-1)}\leq\frac{p\pi^2}{6t}$,
		taking $t=(n+1)^{-1/2}$, we obtain \eqref{eq:PBW}.
		
		(2) Let $x=2+M+L$ and $K=Bx^B$, where $B>0$ is sufficiently
		large. Fix a norm $\|\cdot\|_0$ on $W^i(0)$.
		For $0\leq n\leq M$, by the proof of (1),
		we have the following surjective linear map
		\[
		\bigoplus_X W^i(0)\longrightarrow W^i(n),\qquad
		(u_X)_X\longmapsto\sum_X Xu_X,
		\]
		where $X$ runs through all products of positive degree modes of
		the generators with total degree $n$, including the empty product
		for $n=0$.
		For $w\in W^i(n)$, let
		\[
		\|w\|_n=\inf\left\{\sum_X K^{s(X)}\|u_X\|_0:
		w=\sum_X Xu_X,\ u_X\in W^i(0)\right\}
		\]
		be the quotient norm on $W^i(n)$.
		
		Let $X_0u\in W^i(n)$ be a spanning element as above, where
		$u\in W^i(0)$. By \eqref{eq:modnormal} and
		the estimates preceding the lemma, we have
		\[
		a^1_{(m_1)}\cdots a^l_{(m_l)}X_0u=\sum_\nu c_\nu X_\nu u,\qquad
		s(X_\nu)\leq s(X_0)+Cl,\qquad \sum_\nu|c_\nu|\leq x^{Cl},
		\]
		where each $X_\nu$ is a product of modes of the generators and
		all the intermediate levels are at most $M+C$.
		
		For each $X_\nu$, we move the modes of nonpositive degree to
		the right of those of positive degree using \eqref{eq:bracket}.
		Interchanging two such modes does not increase the largest
		intermediate level. Since the nonzero vectors $g_{(j)}g'$ in
		\eqref{eq:bracket} form a finite set, by \eqref{eq:modnormal}
		each commutator increases this level by at most a fixed constant.
		By (1), replacing two adjacent modes in $X$ by their commutator
		gives a linear combination of products $X'$ with $s(X')\leq s(X)-1$. Since
		$s(X_0)\leq M\max_g\wt g$, the number of factors and all the levels
		are bounded by $C'x$ throughout the calculation.
		
		Let $X$ be any product occurring in this calculation
		and let $s=s(X)$. We claim that $\|Xu\|\leq2K^s\|u\|_0$,
		where the norm on the left-hand side is taken on the homogeneous
		subspace containing $Xu$. We use induction on $s$. The case
		$s=0$ is clear. Let $s\geq1$. By \eqref{eq:bracket}, we have
		\[
		Xu=X_+X_-u+\sum_\mu b_\mu X_\mu u,\qquad s(X_\mu)\leq s-1,
		\]
		where $X_+$ and $X_-$ are the products of the modes in $X$ of
		positive and nonpositive degree, respectively, in their original
		order. Since all the mode indices are bounded in absolute value
		by $C''x$, the binomial coefficients in \eqref{eq:bracket} are
		bounded by a polynomial in $x$. Since at most $s^2$ interchanges
		are needed to obtain $X_+X_-$, by \eqref{eq:modnormal} we have
		$\sum_\mu|b_\mu|\leq P(x)$ for some fixed polynomial $P(x)$.
		
		We may choose $B$ such that $K\geq2P(x)$ and
		$\|g_{(\wt g-1)}\|_{W^i(0)}\leq K$ for each generator $g$.
		Then $X_-u\in W^i(0)$ and $\|X_-u\|_0\leq K^{s(X_-)}\|u\|_0$.
		By the definition of the quotient norm and the induction hypothesis,
		we have
		\[
		\|Xu\|\leq K^{s(X_+)}\|X_-u\|_0
		+2P(x)K^{s-1}\|u\|_0\leq2K^s\|u\|_0.
		\]
		Applying this inequality to each $X_\nu u$ and using
		$s(X_\nu)\leq s(X_0)+Cl$, for any $w=\sum_X Xu_X$ we have
		\[
		\|a^1_{(m_1)}\cdots a^l_{(m_l)}w\|
		\leq 2x^{Cl}K^{Cl}\sum_X K^{s(X)}\|u_X\|_0.
		\]
		Then (2) follows from the definition of $\|w\|_n$.
		
		(3) Since $l\leq2$, by \eqref{eq:modnormal} and the estimate
		preceding the lemma, we may write
		\[
		a^1_{(m_1)}\cdots a^l_{(m_l)}w=\sum_\nu b_\nu X_\nu\vac,\qquad
		s(X_\nu)\leq d+C,\qquad \sum_\nu|b_\nu|\leq(d+2)^C,
		\]
		where $X_\nu$ is as in \eqref{eq:gen-weights}.
		In each $X_\nu$, we move $g_{(m)}$ with $m\geq0$ to the right of
		$g'_{(n)}$ with $n<0$. Indeed, if $g_{(m)}g'_{(n)}v$ has weight
		$k$, then $\wt(g_{(m)}v)=k-\deg g'_{(n)}<k$ whenever
		$g_{(m)}v\ne0$. Thus the same estimates as in (2) hold with
		$x=d+2$, where we may choose $B$ depending also on $C_0$.
		
		Since $g_{(m)}\vac=0$ for $m\geq0$, each ordered product acting on
		$\vac$ is either zero or a strong word of the required weight.
		For any product $X=g^1_{(n_1)}\cdots g^k_{(n_k)}$
		in this calculation, 
		let $s=s(X)=\sum_{j=1}^k\wt g^j$. If $s=0$, then $X\vac=\vac$. For $s\geq1$, by the same induction
		on $s$ as in (2), we have
		\[
		X\vac=\sum_v c_{X,v}v,\qquad
		\sum_v|c_{X,v}|\leq1+2P(x)K^{s-1}\leq2K^s.
		\]
		Applying this estimate to each $X_\nu\vac$, we have
		\[
		\sum_v|c_v|\leq2(d+2)^C K^{d+C}
		\leq\exp(C'(d+1)\log(d+2)).
		\]
		This proves (3).
	\end{proof}
	
	\begin{prop}\label{prop:growth}
		Let $s=-2\pi i\tau$, $x=\re s$ and $q=e^{-s}$. For any $a\in V$,
		the series $Z_i(a,\tau)$ converge locally uniformly on
		$\H$. Moreover, for a fixed index $i$, a fixed element $\gamma\in\SL(2,\Z)$
		and a fixed  $0<\theta<\pi/2$, there exists a constant $C$ such that
		\begin{equation}\label{eq:growth}
			\bigl|(Z_i|_{\gamma})(w,\tau)\bigr|\le e^{Cx}(2+x+d)^{C(d+1)}
			\quad \text{for all}\ x\ge1,\ |\arg s|\le\theta,\ w\in\calW_d, 
		\end{equation}
		The same estimate holds for any finite linear combination of
		the functions $Z_i|_{\gamma}$.
	\end{prop}
	\begin{proof}
		Let $w\in\calW_d$ be of weight $d$. We first show that
		\begin{equation}\label{eq:oUw}
			|\tr_{W^i(n)} o(R(\phi)^{-1}w)|
			\le \dim W^i(n)\,(2+n+d)^{C(d+1)}.
		\end{equation}
		By the change of variable $y=e^z-1$ in \eqref{eq:U}, we have
		\[
		R(\phi)^{-1}(a_{(m)}v)=\Res_y(\log(1+y))^m
		Y((1+y)^{L(0)-1}R(\phi)^{-1}a,y)R(\phi)^{-1}v.
		\]
		We apply this formula successively to $w$. For a generator $a$,
		the finitely many homogeneous components of $R(\phi)^{-1}a$ have weights
		at most $\wt a$. For $p\ge0$, the sum of the absolute values
		of the coefficients of the modes of index $m+p$ is at most
		$C^{1+|m|+p}$. Indeed, it suffices to apply Cauchy's estimate to
		$(\log(1+y)/y)^m(1+y)^{L(0)-1}R(\phi)^{-1}a$ on a fixed small circle about
		$y=0$.
		
		Since replacing $m$ by $m+p$ decreases the weight by at least $p$,
		we have $\sum p\le d$ for each nonzero term. The length of $w$
		and the sum of the absolute values of its indices are both at most
		$d$. Hence each product in $R(\phi)^{-1}w$ has length at most $d$ and the
		sum of the absolute values of its indices is at most $2d$.
		Since there are at most $(d+1)^d$ choices of the increments $p$,
		the sum of the absolute values of all the coefficients is at most
		$(d+2)^{C(d+1)}$.
		
		To compute the zero mode of each term on $W^i(n)$, we apply the
		following iterate formula repeatedly
		\[
		(a_{(m)}v)_{(p)}
		=\sum_{\ell\ge0}(-1)^\ell\binom m\ell
		\big(a_{(m-\ell)}v_{(p+\ell)}
		-(-1)^m v_{(p+m-\ell)}a_{(\ell)}\big).
		\]
		In the first term, the intermediate level is the final level plus
		$m-\ell+1-\wt a$. In the second term, it is the initial level plus
		$\wt a-\ell-1$. By the above bounds on the length and the indices,
		all the intermediate levels are at most $n+C d$, and each $\ell$
		is $O(1+n+d)$.
		
		For $m\ge0$, the sum of the absolute values of the binomial
		coefficients is $2^m$. For $m=-k<0$, we have
		$|\binom{-k}{\ell}|\le(k+\ell)^k$. Thus, summing over all choices
		of the indices, we obtain the bound $(2+n+d)^{C(d+1)}$ for the
		sum of the absolute values of the coefficients. The mode of $\vac$
		at the last step is either zero or the identity.
		
		By Lemma~\ref{lem:pbw} (2) with $M=n+C d+1$ and $L=d+1$, we obtain
		\eqref{eq:oUw}, since the absolute value of the trace is bounded
		by the dimension times the operator norm. Then by \eqref{eq:PBW},
		the series $Z_i(a,\tau)$ converge locally uniformly on $\H$ for all $a\in V$.
		
		To prove \eqref{eq:growth}, let $x\ge1$ and $|\arg s|\le\theta$. For fixed $\gamma$,
		$|j(\gamma,\tau)|^{-1}$ is bounded, $\im(\gamma\tau)\ge c_1/x$
		and $|\gamma\tau|\le c_2 x$. Then by \eqref{eq:PBW} and
		\eqref{eq:oUw}, for $w\in\calW_d$ we have
		\[
		\bigl|(Z_i|_{\gamma})(w,\tau)\bigr|\le e^{C(x+d+1)}
		\sum_{n\ge0}e^{C\sqrt{n+1}-c_3 n/x}
		(2+n+d)^{C(d+1)} .
		\]
		For $n\ge0$, the maximum of $(2+n+d)^{C(d+1)}e^{-c_3n/(2x)}$
		is at most $(2+x+d)^{C'(d+1)}$. On the other hand, by completing
		the square, we have $C\sqrt{n+1}-c_3n/(2x)\le C+C^2x/c_3-c_3n/(4x)$.
		Thus the remaining sum is bounded by
		$e^{C+C^2x/c_3}/(1-e^{-c_3/(4x)})\le e^{C''x}$, proving
		\eqref{eq:growth}.
	\end{proof}
	
	\section{Quantitative reduction at the cusp}
	\label{sec:reduction}
	
	Denote by $J_0$ and $P_0$ the constant terms in $q$ of
	$J+\tfrac12$ and $P$, respectively, i.e.,
	\[
	J_0(z)=\frac{e^z}{e^z-1},\qquad
	P_0(z)=-J_0'(z)=\frac{e^z}{(e^z-1)^2}.
	\]
	For $a,b\in V$ and a Laurent series $K$ of finite pole order, let
	$a_{(K)}b=\Res_z K(z)Y(a,z)b$. We write $a*b=a_{(J_0)}b$ and
	$a\circ b=a_{(P_0)}b$. Denote by $O_0$ the subspace of $V$ spanned
	by $a\circ b$ for all $a,b\in V$.
	
	By \eqref{eq:U}, the map $R(\phi)^{-1}$ induces an isomorphism
	$(V/O_0,*)\cong A$. Indeed, by the change of coordinate $y=e^z-1$,
	we have $P_0(z)\,dz=dy/y^2$, $J_0(z)\,dz=dy/y$ and $dz=dy/(1+y)$.
	By the first two equalities, $R(\phi)^{-1}(a\circ b)$ and $R(\phi)^{-1}(a*b)$ are the
	circle product and the Zhu product of $R(\phi)^{-1}a$ and $R(\phi)^{-1}b$, respectively.
	By the last equality and \cite[(2.1.4)]{Zhu96}, $R(\phi)^{-1}(a_{(0)}b)$ is
	the commutator of $R(\phi)^{-1}a$ and $R(\phi)^{-1}b$ modulo $O(V)$. Hence the kernel
	of the map $V\to B=A/[A,A]$ induced by $R(\phi)^{-1}$ is spanned by $a\circ b$
	and $a_{(0)}b$, where $[A,A]$ is the subspace spanned by the
	commutators in $A$.
	
	Let $\calA\subset V$ be a set of representatives of a basis of
	$V/O_0$ with $\vac\in\calA$. Since $A$ is semisimple, we have
	$A\cong\bigoplus_i\End W^i(0)$. Thus the traces
	$t_i(a)=\tr_{W^i(0)}o(R(\phi)^{-1}a)$ form a basis of $B^*$. Let $e_j\in V$
	be such that $t_i(e_j)=\delta_{ij}$. Since
	$R(\phi)^{-1}\cfv=\cfv-(\ccharge/24)\vac$, we have
	\begin{equation}\label{eq:Lambda}
		\cfv*e_i\equiv\lambda_i e_i\pmod{\ker(V\to B)},\qquad
		\lambda_i=h_i-\ccharge/24,\qquad
		\Lambda=\operatorname{diag}(\lambda_1,\ldots,\lambda_r).
	\end{equation}
	
	Let $\mathcal S$ be the space spanned by the families $Z_i|_{\gamma}$.
	For $F\in\mathcal S$ and $a\in V$, we write $F_a(s)=F(a,\tau)$,
	where $s=-2\pi i\tau$. Then $(2\pi i)^{-1}\partial_\tau=-\partial_s$. By
	Lemma~\ref{lem:covariance}, Proposition~\ref{prop:growth} and linearity,
	the identities in \eqref{eq:relations} hold for every $F\in\mathcal S$
	in place of $Z_i|_{\gamma}$. We write
	\[
	P(z,\tau)=P_0(z)+q E(z,q).
	\]
	By \eqref{eq:J}--\eqref{eq:P}, $E$ is holomorphic and bounded on
	$|z|\le2$, $|q|\le q_0$ for $q_0>0$ sufficiently small. Since
	$F(R(T^k a,b))=0$, by integration by parts we have
	\begin{equation}\label{eq:circle}
		F_{a_{(P_0^{(k)})}b}
		=-q\sum_{r\ge0} [z^r]\partial_z^k E(z,q)
		F_{a_{(r)}b}.
	\end{equation}
	For fixed $a,b\in V$, the sum is finite by the lower truncation
	property. By Cauchy's estimate, the absolute value of each
	coefficient $[z^r]\partial_z^k E(z,q)$ is at most $C k!$.
	
	\begin{lm}\label{lem:reduction}
		With the notation as above, there exist a positive integer $D$
		and a constant $K>0$ such that for any $F\in\mathcal S$ and
		$0<|q|\leq q_0$, the following hold.
		\begin{enumerate}
			\item For any $d\geq0$ and $w\in\calW_d$ as in \eqref{eq:strong-words}, we have
			\begin{equation}\label{eq:reduction}
				F_w(s)=\sum_{j=1}^r p_{wj}F_{e_j}(s)
				+q\sum_{v\in\calW_{d+D}}p_{wv}(q)F_v(s),
			\end{equation}
			where $p_{wj}\in\C$ and $p_{wv}(q)$ are holomorphic at $q=0$.
			Moreover, for $|q|\leq q_0$, we have
			\[
			\sum_{j=1}^r|p_{wj}|+\sum_{v\in\calW_{d+D}}|p_{wv}(q)|
			\leq\exp(P_d),\qquad P_d=K(d+1)^2\log(d+2).
			\]
			\item Let $z_F=(F_{e_1},\ds,F_{e_r})^t$. Then we have
			\begin{equation}\label{eq:system}
				z_F'(s)+\Lambda z_F(s)=q\sum_{v\in\calW_D}h_v(q)F_v(s),
			\end{equation}
			where $\Lambda$ is given by \eqref{eq:Lambda} and the $h_v(q)$
			are holomorphic column vectors of size $r$ bounded on $|q|\leq q_0$.
		\end{enumerate}
		The coefficients in \eqref{eq:reduction} and \eqref{eq:system}
		are independent of $F$.
	\end{lm}
	\begin{proof}
		For any $a\in\calA$, since $t_i(e_j)=\delta_{ij}$ and
		$\{t_1,\ds,t_r\}$ is a basis of $B^*$, we have
		\[
		a-\sum_{j=1}^r t_j(a)e_j\in\ker(V\to B)
		=\spn_{\C}\{b\circ c,\ b_{(0)}c:b,c\in V\}.
		\]
		By \eqref{eq:relations} and \eqref{eq:circle} with $k=0$, we have
		\[
		F_{b_{(0)}c}=0,\qquad
		F_{b\circ c}=-q\sum_{m\geq0}([z^m]E(z,q))F_{b_{(m)}c}.
		\]
		Writing each $b_{(m)}c$ as a linear combination of strong words,
		we obtain
		\[
		F_a=\sum_{j=1}^r t_j(a)F_{e_j}
		+q\sum_{v\in\calW_D}p_{av}(q)F_v
		\]
		for some $D\geq1$ independent of $a$, since $\calA$ is finite.
		
		On the other hand, by \eqref{eq:J} and \eqref{eq:Lambda}, the
		constant term of $S(e_i)$ in $q$ is
		\[
		\cfv*e_i-\tfrac12\cfv_{(0)}e_i
		\equiv\lambda_i e_i\pmod{\ker(V\to B)}.
		\]
		Since $F(S(e_i))=-F'_{e_i}$ by \eqref{eq:relations}, applying the
		same argument to each $e_i$ and increasing $D$ if necessary, we
		obtain \eqref{eq:system}.
		
		We use induction on $d=\wt w$ to prove (1) with $F_{a*w}$ in
		place of $F_w$ for all $a\in\calA$. Taking $a=\vac$, we obtain
		\eqref{eq:reduction}. The case $d=0$ follows from the above
		calculation, since $a*\vac=a$. Let $d\geq1$ and let
		$w=g_{(-n)}v$, where $g$ is a strong generator, $n\geq1$ and
		$v$ is a strong word of weight $d-\wt g-n+1$.
		We first show that $F_{a*w}$ is a linear combination of
		\[
		F_{a'*v'},\quad a'\in\calA,\quad v'\in\calW_{d-1},\qquad
		\text{and}\qquad qF_{v'},\quad v'\in\calW_{d+D},
		\]
		where the coefficients of the first family are constants and
		those of the second family are holomorphic at $q=0$.
		
		Since $J_0(z)-z^{-1},P_0(z)-z^{-2}\in\C[\![z]\!]$, we have
		\[
		g_{(-n)}v=\sum_{m\geq0}c_{n,m}g_{(m)}v+
		\begin{cases}
			g*v & \text{if }n=1,\\
			\dfrac{(-1)^{n-2}}{(n-1)!}g_{(P_0^{(n-2)})}v
			& \text{if }n\geq2,
		\end{cases}
		\]
		where $c_{n,m}\in\C$. By \eqref{eq:grading},
		$\wt(g_{(m)}v)=d-n-m<d$ for each nonzero $g_{(m)}v$ with $m\geq0$.
		Thus by Lemma~\ref{lem:pbw}~(3), $g_{(m)}v$ is a linear combination
		of strong words in $\calW_{d-1}$.
		
		First, we consider the case when $n\geq2$. Let $k=n-2$.
		By the commutator formula, we have
		\begin{equation}\label{eq:move}
			a*(g_{(P_0^{(k)})}v)
			=g_{(P_0^{(k)})}(a*v)
			+\sum_{\ell\geq0}\frac{1}{\ell!}
			(a_{(\ell)}g)_{(J_0^{(\ell)}P_0^{(k)})}v.
		\end{equation}
		Note that $P_0=J_0^2-J_0=-J_0'$. Thus for any $j\geq0$,
		$P_0^{(j)}$ is a polynomial in $J_0$ of degree $j+2$ divisible
		by $P_0$. In particular, we have
		\[
		\spn_{\C}\{P_0,P_0',\ds,P_0^{(m)}\}
		=P_0\,\spn_{\C}\{1,J_0,\ds,J_0^m\},\qquad m\geq0.
		\]
		Since $J_0^{(\ell)}P_0^{(k)}$ belongs to this space for
		$m=k+\ell+1$, we may apply \eqref{eq:circle} to each summand
		on the right-hand side of \eqref{eq:move}.
		
		It remains to consider the case when $n=1$. For $f=J_0$ or
		$P_0$, let $\widetilde f(y)=f(-y)$. Multiplying the Jacobi
		identity for $Y(a,x)Y(g,y)v$, $Y(g,y)Y(a,x)v$ and
		$Y(Y(a,z)g,y)v$ by $f(z)J_0(y)$ and taking the residues in
		$z,x,y$, we obtain
		\begin{align}
			(a_{(f)}g)*v
			=\sum_{k\geq0}\frac{(-1)^k}{k!}
			a_{(f^{(k)})}\bigl(g_{(y^kJ_0(y))}v\bigr)-\sum_{k\geq0}\frac{(-1)^k}{k!}
			g_{(J_0\widetilde f^{(k)})}(a_{(k)}v),\label{eq:jacobi}
		\end{align}
		where we expand $f(x-y)$ in powers of $y$ in the first product
		and $\widetilde f(y-x)$ in powers of $x$ in the second product.
		Both sums are finite by the lower truncation property.
		
		Taking $f=J_0$ in \eqref{eq:jacobi}, the term corresponding to
		$k=0$ in the first sum is $a*(g*v)$. Since $J_0'=-P_0$ and
		$J_0\widetilde J_0=J_0(1-J_0)=-P_0$, we may apply
		\eqref{eq:circle} to all the other terms on the right-hand side.
		On the other hand, since the images of the elements
		in $\calA$ form a basis of $V/O_0$, we have
		\[
		a*g=\sum_{a'\in\calA}u_{a,g,a'}a'+\sum_\nu b_\nu\circ c_\nu,
		\qquad u_{a,g,a'}\in\C,\quad b_\nu,c_\nu\in V.
		\]
		Since $\wt v=d-\wt g<d$, we may apply the induction hypothesis
		to $F_{a'*v}$ for each $a'\in\calA$. For $(b_\nu\circ c_\nu)*v$,
		we take $f=P_0$ and replace $a,g$ by $b_\nu,c_\nu$, respectively,
		in \eqref{eq:jacobi}.
		Since $\widetilde P_0=P_0$, both $P_0^{(k)}$ and
		$J_0\widetilde P_0^{(k)}$ belong to
		$\spn_{\C}\{P_0,\ds,P_0^{(k+1)}\}$. Thus \eqref{eq:circle}
		applies to each summand in this case as well.
		
		We now estimate the coefficients in the above expressions.
		Since there are only finitely many choices of $a$ and $g$, we
		may choose all the $b_\nu,c_\nu$ in a fixed finite subset of $V$.
		Thus by \eqref{eq:move}, \eqref{eq:jacobi} and \eqref{eq:circle},
		the terms with a factor $q$ are linear combinations of
		\[
		qF_{b_{(r)}v},\qquad qF_{b_{(r)}c_{(m)}v},\qquad
		r\geq0,\quad m\geq-1,
		\]
		where $b,c$ belong to a fixed finite subset of homogeneous
		vectors in $V$. By \eqref{eq:grading}, we have
		\[
		\wt(c_{(m)}v)=\wt v+\wt c-m-1,\qquad
		\wt(b_{(r)}c_{(m)}v)=\wt v+\wt c+\wt b-m-r-2
		\]
		whenever the corresponding vectors are nonzero. Hence all the
		weights are at most $\wt v+C_0$ for some fixed $C_0$, and
		$r,|m|\leq C(d+1)$. We may assume that $D\geq C_0$.
		In the first sum of \eqref{eq:jacobi}, we have $m\geq k-1$,
		since $y^kJ_0(y)\in y^{k-1}\C[\![y]\!]$. In the second sum,
		$m=k$. Since $n\leq d$ and $a_{(\ell)}g=0$ for $\ell$ sufficiently
		large, the orders of all the derivatives in \eqref{eq:move}
		and \eqref{eq:jacobi} are at most $C'(d+1)$.
		
		Since the principal part of $P_0^{(j)}(z)$ at $z=0$ is
		$(-1)^j(j+1)!z^{-j-2}$, writing
		$J_0^{(\ell)}P_0^{(k)}=\sum_{j=0}^{k+\ell+1}\alpha_jP_0^{(j)}$,
		we have
		\[
		\alpha_j=\frac{(-1)^j}{(j+1)!}
		\Res_{z=0}z^{j+1}J_0^{(\ell)}(z)P_0^{(k)}(z)\,dz.
		\]
		The same argument applies to $J_0\widetilde f^{(k)}$ in
		\eqref{eq:jacobi}.
		For $|z|=1$, by Cauchy's estimate on the circle of radius $1/2$
		centered at $z$, we have
		$|J_0^{(j)}(z)|+|P_0^{(j)}(z)|\leq C2^j j!$.
		Thus by taking the above residues on $|z|=1$ and using the
		estimate following \eqref{eq:circle}, the absolute values of
		all the coefficients, including $c_{n,m}$, are bounded by
		$\exp(C(d+1)\log(d+2))$.
		
		By Lemma~\ref{lem:pbw}~(3), $b_{(r)}v$ and
		$b_{(r)}c_{(m)}v$ are linear combinations of strong words in
		$\calW_{d+D}$. Since the number of choices of the indices is
		bounded by a polynomial in $d$, the sum of the absolute values
		of the coefficients of $F_{a'*v'}$ and $qF_{v'}$ in the above
		expression for $F_{a*w}$ is at most $\exp(C(d+1)\log(d+2))$,
		after increasing $C$ if necessary.
		
		For each $F_{a'*v'}$ with $v'\in\calW_{d-1}$, we apply the
		induction hypothesis. Since $(d-1)+D\leq d+D$, all the strong
		words occurring in the second sum of \eqref{eq:reduction} belong
		to $\calW_{d+D}$. Thus the sum of the absolute values of the
		coefficients in \eqref{eq:reduction} is at most
		\[
		\prod_{j=0}^d\exp(C(j+1)\log(j+2))\leq\exp(P_d)
		\]
		for $K$ sufficiently large. All the coefficients are independent
		of $F$. This proves (1).
	\end{proof}
	
	\section{Uniqueness at the cusp}
	
	\begin{prop}\label{prop:unique}
		Let $F\in\mathcal S$. Assume that for any $a\in V$
		and $b>0$, there exists a constant $C_{a,b}>0$ such that
		\begin{equation}\label{eq:allorders}
			|F_a(x)|\leq C_{a,b}e^{-bx}
		\end{equation}
		for all sufficiently large $x\in\mathbb R$. Then $F=0$.
	\end{prop}
	\begin{proof}
		We first show that the estimate in \eqref{eq:allorders} holds
		for $F_a(s)$ in any closed sector $|\arg s|\le\theta<\pi/2$,
		where $x=\re s$.
		Let $\theta<\theta'<\pi/2$. For fixed $a\in V$, by
		\eqref{eq:growth}, we have $|F_a(s)|\le C e^{A x}$ for
		$0\le\arg s\le\theta'$ and $|s|$ sufficiently large. For $b>0$,
		let $L,M$ be positive numbers such that
		\[
		L-M\tan\theta\ge b,\qquad
		L-M\tan\theta'\le-A-1.
		\]
		By \eqref{eq:allorders} and the above estimate,
		$F_a(s)e^{(L+iM)s}$ is bounded on the rays $\arg s=0,\theta'$
		for $|s|$ sufficiently large. For $\epsilon>0$, we multiply this
		function by $\exp(-\epsilon e^{-i\theta'}s^2)$. Since
		$\cos(2\arg s-\theta')\ge\cos\theta'>0$, the absolute value of
		this factor is at most $\exp(-\epsilon |s|^2\cos\theta')$. Hence
		the product tends to zero uniformly as $|s|\to\infty$. Applying
		the maximum principle in the sector between two circles, we
		keep the inner circle fixed and let the outer radius tend to
		infinity. The resulting bound is independent of $\epsilon$. Letting
		$\epsilon\downarrow0$, we have $|F_a(s)|=O(e^{-b x})$ for
		$0\le\arg s\le\theta$, since $\re((L+iM)s)\ge bx$. For
		$-\theta\le\arg s\le0$, the same argument applies with $L-iM$
		and $e^{i\theta'}$ in place of $L+iM$ and $e^{-i\theta'}$,
		respectively.
		
		We now fix $3\pi/8<\theta<\pi/2$. Assume that $x\ge x_0\ge1$,
		where $x_0$ is sufficiently large so that $e^{-x}\le q_0$.
		Let $\lambda_0>0$ and $C_0$ be such that
		$\|\exp(t\Lambda)\|\le C_0e^{\lambda_0t}$ for all real $t\ge0$.
		For $b>\lambda_0+1$ and $d\ge0$, let
		\[
		M_d(s)=e^{b x}\max_{w\in\calW_d}|F_w(s)|.
		\]
		We claim that
		\begin{equation}\label{eq:envelope}
			M_d(s)\le
			\exp\big(C(d+1)^2\log(d+2)\big)
			(2+x+d)^{C(d+1)} .
		\end{equation}
		Indeed, by the first part of the proof, $z_F=O(e^{-b x})$ in
		the sector. Let $N_0>b+C_1$ be an integer, where $C_1$ is the
		constant in the exponential in \eqref{eq:growth} for $F$.
		We apply \eqref{eq:reduction} to $F_w$ and then to each term
		in the second sum, $N_0$ times in all. At each step, the first
		sum in \eqref{eq:reduction} is a linear combination of the
		components of $z_F$. The remaining terms have
		a factor $q^{N_0}$ and weights at most $d+N_0 D$. By
		\eqref{eq:growth} and the choice of $N_0$, we obtain
		\eqref{eq:envelope}, since the sum of the absolute values of all
		coefficients is at most a constant times
		$\exp(\sum_{k=0}^{N_0-1} P_{d+kD})$.
		
		Integrating \eqref{eq:system} along the horizontal ray starting
		at $s$, we obtain
		\begin{equation}\label{eq:integral}
			z_F(s)=-\int_0^\infty e^{t\Lambda}e^{-(s+t)}
			\sum_{v\in\calW_D} h_v(e^{-(s+t)})F_v(s+t)\,dt .
		\end{equation}
		Since $s+t$ belongs to the same sector for $t\ge0$, by
		\eqref{eq:allorders} in this sector the boundary term at infinity
		vanishes and the integral in \eqref{eq:integral} converges
		absolutely. Let $\kappa=b+1-\lambda_0>0$. Consider the following
		operator on nonnegative functions
		\[
		(\mathcal K f)(s)=f(s)+
		\int_0^\infty e^{-\kappa t}f(s+t)\,dt .
		\]
		Applying \eqref{eq:integral} to the first sum in
		\eqref{eq:reduction} and using $|q|=e^{-x}$ in the second sum,
		we obtain, after increasing $K$ in $P_d$ if necessary,
		\begin{equation}\label{eq:iteration}
			M_d(s)\le e^{-x+P_d}
			(\mathcal K M_{d+D})(s).
		\end{equation}
		
		Since $\re(s+t)\ge x$ for $t\ge0$, by applying
		\eqref{eq:iteration} $N$ times and letting $d'=d+ND$, we obtain
		\[
		M_d(s)\le
		\exp\left(-Nx+\sum_{k=0}^{N-1}P_{d+kD}\right)
		(\mathcal K^N M_{d'})(s).
		\]
		By \eqref{eq:envelope}, all the integrals converge.
		Taking the maximum of
		$e^{-\kappa t/2}(2+x+t+d')^{C(d'+1)}$ for $t\ge0$, we see that
		the polynomial factor in \eqref{eq:envelope} at $s+t$ is at most
		\[
		e^{\kappa t/2}\big(C'(2+x+d')\big)^{C(d'+1)}.
		\]
		Since $1+\int_0^\infty e^{-\kappa t}e^{\kappa t/2}\,dt
		=1+2/\kappa$, for any fixed $d$ we have
		\[
		M_d(s)\le \exp\left(-Nx+
		C_d(N+1)^3\log(N+2)+C_d(N+1)\log(2+x+N)\right).
		\]
		Taking $N=\lfloor x^{1/3}\rfloor$, we obtain for any fixed
		strong word $w$
		\begin{equation}\label{eq:super}
			|F_w(s)|\le \exp(-c_w|s|^{4/3})
			\quad (|\arg s|\le\theta,\ |s|\text{ sufficiently large})
		\end{equation}
		for some $c_w>0$.
		
		Assume that $F_w\ne0$. Let $R$ be sufficiently large such that
		$F_w(R+1)\ne0$. For $3/4<\alpha<2\theta/\pi$, let
		\[
		g(\zeta)=F_w\left(R+
		\left(\frac{1+\zeta}{1-\zeta}\right)^\alpha\right),
		\]
		where we take the principal branch. Then $g$ is holomorphic in
		the unit disk, $g(0)\ne0$ and $|g|\le1$ by \eqref{eq:super}.
		For $\zeta=r e^{i\phi}$ with $|\phi|\le1-r$ and $r$ sufficiently
		close to $1$, we have
		$|R+((1+\zeta)/(1-\zeta))^\alpha|\ge c(1-r)^{-\alpha}$.
		Then by \eqref{eq:super}, we have
		\[
		\frac1{2\pi}\int_{-\pi}^{\pi}\log|g(r e^{i\phi})|\,d\phi
		\le -c'(1-r)^{1-4\alpha/3}\longrightarrow-\infty .
		\]
		On the other hand, by Jensen's formula, the left-hand side is
		bounded below by $\log|g(0)|$, a contradiction. Hence $F_w=0$
		for every strong word $w$. Since these words span $V$, we have $F=0$.
	\end{proof}
	
	\section{Counting the independent families}
	
	\begin{proof}[Proof of Theorem~\ref{thm:mod}]
		By Proposition~\ref{prop:growth}, the trace functions converge
		locally uniformly on $\H$. Let $E$ be a finite-dimensional subspace
		of $\mathcal S$. For $b\in\mathbb R$, let
		\[
		E_b=\{F\in E:F_a(x)=O_{F,a}(e^{-b x})\text{ as }x\to+\infty
		\text{ for all }a\in V\}.
		\]
		Applying \eqref{eq:growth} to a basis of $E$, we may take the
		same constant in the exponential for all strong words. Since
		each fixed polynomial in $x$ is $O(e^x)$, we have $E=E_{b_0}$ for $b_0$
		sufficiently small. We may assume that $b_0<\re\lambda_i$ for
		all $i$ and $b_k=b_0+k/2\ne\re\lambda_i$ for all $k\ge0$ and $i$.
		We claim that for $b=b_k$ and $b'=b+1/2$,
		\begin{equation}\label{eq:dim}
			\dim E_b/E_{b'}\le\#\{i:b<\re\lambda_i<b'\}.
		\end{equation}
		
		Let $F\in E_b$. By \eqref{eq:system}, we have
		$F'_{e_i}(x)+\lambda_i F_{e_i}(x)=O(e^{-(b+1)x})$.
		First, assume that $\re\lambda_i<b'$. By integration,
		$l_i(F)=\lim_{x\to+\infty}e^{\lambda_i x}F_{e_i}(x)$ exists and
		\[
		F_{e_i}(x)=l_i(F)e^{-\lambda_i x}+O(e^{-(b+1)x}),
		\]
		where $l_i(F)=0$ if $\re\lambda_i<b$ or $F\in E_{b'}$.
		For $\re\lambda_i>b'$, by integrating from a fixed point, we obtain
		$F_{e_i}(x)=O(e^{-b'x})$ since both $\re\lambda_i$ and $b+1$
		are greater than $b'$.
		
		Now assume that $l_i(F)=0$ for all $i$ with $b<\re\lambda_i<b'$.
		Then $F_{e_i}(x)=O(e^{-b'x})$ for all $i$. Since the second term
		in \eqref{eq:reduction} is $O_w(e^{-(b+1)x})$, we have
		$F_w(x)=O_w(e^{-b'x})$ for every strong word $w$. Thus $F\in E_{b'}$.
		Hence the linear functionals $l_i$ with $b<\re\lambda_i<b'$
		induce an injective map on $E_b/E_{b'}$. This proves \eqref{eq:dim}.
		
		By \eqref{eq:dim}, $E_{b_k}=E_{b_{k+1}}$ for
		$b_k>\max_i\re\lambda_i$. On the other hand, by
		Proposition~\ref{prop:unique}, $\bigcap_{k\ge0} E_{b_k}=0$.
		Hence $E_{b_k}=0$ for $k$ sufficiently large. Summing
		\eqref{eq:dim} over $k$, we obtain $\dim E\le r$.
		Since $E$ is arbitrary, $\dim\mathcal S\le r$. On the other hand,
		$(q^{-\lambda_i}Z_i(e_j,\tau))_{i,j}=I+O(q)$. Hence the $Z_i$
		form a basis of $\mathcal S$. In particular, we have \eqref{eq:main}
		with matrices independent of $a$. By the composition law for
		$|_{\gamma}$, these matrices form a representation.
	\end{proof}


\begin{thebibliography}{AvEL26}
		\setlength{\itemsep}{1pt plus 0.5pt minus 0.5pt}
		\setlength{\rightskip}{0pt plus 1.5em}
		
		\bibitem[Abe07]{Abe07} T.\,Abe, A $\Z_2$-orbifold model of the symplectic fermionic vertex operator superalgebra, {\em Math. Z.} {\bf 255} (2007), 755--792.
		
		\bibitem[ABD04]{ABD04} Toshiyuki Abe, Geoffrey Buhl, and Chongying Dong, {\em Rationality, regularity, and $C_2$-cofiniteness}, Trans. Amer. Math. Soc. {\bf 356} (2004), no.~8, 3391--3402.
		
		\bibitem[AM08]{AM08} D.\,Adamovi\'c and A.\,Milas, On the triplet vertex algebra $\mathcal{W}(p)$, {\em Adv. Math.} {\bf 217} (2008), no.~6, 2664--2699.
		
		\bibitem[AL26a]{AL26a} V.\,Alekseev and J.\,Liu, Vector bundles of coinvariants for admissible affine vertex operator algebras, preprint (2026), \eprint{2609.09154}.
		
		\bibitem[AL26b]{AL26b} V.\,Alekseev and J.\,Liu, Strong identities and vector bundles of genus-one coinvariants for admissible affine vertex algebras, preprint (2026), \eprint{2612.18123}.
		
		\bibitem[Ara12]{A12} T.\,Arakawa, A remark on the $C_2$-cofiniteness condition on vertex algebras, {\em Math. Z.} {\bf 270} (2012), 559--575.
		
		\bibitem[Ara15a]{A15} T.\,Arakawa, Associated varieties of modules over Kac--Moody algebras and $C_2$-cofiniteness of $W$-algebras, {\em Int. Math. Res. Not.} (2015), 11605--11666.
		
		\bibitem[Ara15b]{A15b} T.\,Arakawa, Rationality of $W$-algebras: principal nilpotent cases, {\em Ann. of Math. (2)} {\bf 182} (2015), no.~2, 565--604.
		
		\bibitem[AK18]{AK18} T.\,Arakawa and K.\,Kawasetsu, Quasi-lisse vertex algebras and modular linear differential equations, in {\em Lie Groups, Geometry, and Representation Theory}, 2018, 41--57.
		
		\bibitem[AvEL26]{AvEL26} T.\,Arakawa, J.\,van Ekeren and H.\,Li, Modular invariance of characters of quasi-lisse vertex algebras, preprint (2026), \eprint{2605.29921}.
		
		\bibitem[BPZ84]{BPZ84} A.\,A.\,Belavin, A.\,M.\,Polyakov and A.\,B.\,Zamolodchikov, Infinite conformal symmetry in two-dimensional quantum field theory, {\em Nuclear Phys. B} {\bf 241} (1984), no.~2, 333--380.
		
		\bibitem[Bor86]{B86} R.E.\,Borcherds, Vertex algebras, Kac-Moody algebras, and the Monster, {\em Proc. Natl. Acad. Sci. USA} {\bf 83} (1986), 3068--3071.
		
		\bibitem[CL26]{CL26} A.\,Chakravarty and J.\,Liu, Global generation of coinvariant vector bundles on $\overline{\mathrm M}_{0,n}$, preprint (2026), \eprint{2611.17734}.
		
		\bibitem[CN79]{CN79} J.\,H.\,Conway and S.\,P.\,Norton, Monstrous moonshine, {\em Bull. London Math. Soc.} {\bf 11} (1979), no.~3, 308--339.
		
		\bibitem[DGK22]{DGK22} C.\,Damiolini, A.\,Gibney and D.\,Krashen, Factorization presentations, preprint (2022), \eprint{2207.05110}.
		
		\bibitem[DGK24]{DGK24} C.\,Damiolini, A.\,Gibney and D.\,Krashen, Morita equivalences for Zhu's algebra, preprint (2024), \eprint{2403.11855v3}.
		
		\bibitem[DGK25]{DGK25} Damiolini,\,C., Gibney,\,A., and Krashen,\,D.: Conformal blocks on smoothings via mode transition algebras, {\em Comm. Math. Phys.} (2025), 406:131.
		
		\bibitem[DGT21]{DGT21} C.\,Damiolini, A.\,Gibney and N.\,Tarasca, Conformal blocks from vertex algebras and their connections on $\overline{\mathcal M}_{g,n}$, {\em Geom. Topol.} {\bf 25} (2021), no.~5, 2235--2286.
		
		\bibitem[DGT24]{DGT24} C.\,Damiolini, A.\,Gibney and N.\,Tarasca, On factorization and vector bundles of conformal blocks from vertex algebras, {\em Ann. Sci. \'Ec. Norm. Sup\'er. (4)} {\bf 57} (2024), 241--292.
		
		\bibitem[DLM97]{DLM97} C.\,Dong, H.\,Li and G.\,Mason, Regularity of rational vertex operator algebras, {\em Adv. Math.} {\bf 132} (1997), no.~1, 148--166.
		
		\bibitem[DLM98]{DLM98} C.\,Dong, H.\,Li and G.\,Mason, Twisted representations of vertex operator algebras, {\em Math. Ann.} {\bf 310} (1998), 571--600.
		
		\bibitem[DLM00]{DLM00} C.\,Dong, H.\,Li and G.\,Mason, Modular-invariance of trace functions in orbifold theory and generalized Moonshine, {\em Comm. Math. Phys.} {\bf 214} (2000), no.~1, 1--56.
		
		\bibitem[DM04]{DM04} C.\,Dong and G.\,Mason, Rational vertex operator algebras and the effective central charge, {\em Int. Math. Res. Not.} (2004), no.~56, 2989--3008.
		
		\bibitem[DY12]{DY12} C.\,Dong and N.\,Yu, $\Z$-graded weak modules and Regularity, Commun. Math. Phys. {\bf 316} (2012), 269--277.
		
		\bibitem[FBZ04]{FBZ04} E.\,Frenkel and D.\,Ben-Zvi, {\em Vertex algebras and algebraic curves}, Second, Mathematical Surveys and Monographs, Vol. {\bf 88}, American Mathematical Society, Providence, RI, 2004.
		
		\bibitem[FHL93]{FHL} I.\,B.\,Frenkel, Y.-Z.\,Huang and J.\,Lepowsky, On axiomatic approaches to vertex operator algebras and modules. {\em Memoirs American Math. Soc.} {\bf 104}, (1993) 1--64.
		
		\bibitem[FLM88]{FLM} I.\,B.\,Frenkel, J.\,Lepowsky and A.\,Meurman, Vertex Operator Algebras and the Monster, {\em Pure and Applied Math.}, {\bf Vol. 134}, Academic Press, Boston MA, 1988.
		
		\bibitem[FZ92]{FZ92} I.\,B.\,Frenkel and Y.\,Zhu, Vertex operator algebras associated to representations of affine and Virasoro algebras, {\em Duke Math. J.} {\bf 66} (1992), 123--168.
		
		\bibitem[FS87]{FS87} D.\,Friedan and S.\,Shenker, The analytic geometry of two-dimensional conformal field theory, {\em Nuclear Phys. B} {\bf 281} (1987), nos.~3--4, 509--545.
		
		\bibitem[GN03]{GN03} M.\,R.\,Gaberdiel and A.\,Neitzke, Rationality, quasirationality and finite $W$-algebras, {\em Comm. Math. Phys.} {\bf 238} (2003), nos.~1--2, 305--331.
		
		\bibitem[GL25]{GL25} X.\,Gao and J.\,Liu, Trace-function frames and modularity of genus-one conformal blocks, preprint (2025, revised 2026), \eprint{2508.01294}.
		
		\bibitem[GL26]{GL26} X.\,Gao and J.\,Liu, On strong identities of almost-canonically seminormed rings, preprint (2026), \eprint{2606.05965}.
		
		\bibitem[GLZ26]{GLZ26} X.\,Gao, J.\,Liu and Y.\,Zhu, Twisted restricted conformal blocks of vertex operator algebras II: twisted restricted conformal blocks on totally ramified orbicurves, {\em Int. Math. Res. Not. IMRN} (2026), no.~16, rnag164.
		
		\bibitem[GZ26]{GZ26} B.\,Gui and H.\,Zhang, Analytic conformal blocks of $C_2$-cofinite vertex operator algebras III: The sewing-factorization theorems, {\em Proc. Lond. Math. Soc. (3)} {\bf 132} (2026), no.~2, e70130.
		
		\bibitem[Har77]{Hartshorne} R.\,Hartshorne, {\em Algebraic geometry}, Grad. Texts in Math., Vol. {\bf 52}, Springer, 1977.
		
		\bibitem[H97]{H97} Y.-Z.\,Huang, {\em Two-Dimensional Conformal Geometry and Vertex Operator Algebras}, Progress in Mathematics, Vol. {\bf 148}, Birkh\"auser, Boston, MA, 1997.
		
		\bibitem[HL1]{HL1} Y.-Z.\,Huang and J.\,Lepowsky, A theory of tensor products for module categories for a vertex operator algebra, I, {\em Selecta Mathematica (New Series)} {\bf 1} (4) (1995), 699--756.
		
		\bibitem[HL2]{HL2} Y.-Z. Huang and J. Lepowsky, A theory of tensor products for module categories for a vertex operator algebra, II, {\em Selecta Mathematica (New Series)} {\bf 1} (4) (1995), 757--786.
		
		\bibitem[H05]{H05} Y.-Z.~Huang, \emph{Differential equations and intertwining operators}, Commun. Contemp. Math. \textbf{7} (2005), 375--400.
		
		
		\bibitem[Hu08a]{Hu08a} Y.-Z.\,Huang, Vertex operator algebras and the Verlinde conjecture, {\em Commun. Contemp. Math.} {\bf 10} (2008), 103--154.
		
		\bibitem[Hu08b]{Hu08b} Y.-Z.\,Huang, Rigidity and modularity of vertex tensor categories, {\em Commun. Contemp. Math.} {\bf 10} (2008), suppl.~1, 871--911.
		
		\bibitem[KL99]{KL} M.\,Karel and H.\,Li, Certain generating subspaces for vertex operator algebras, \emph{J. Alg.} {\bf217} (1999), 393–421.
		
		\bibitem[Ked10]{Ked10} K.\,S.\,Kedlaya, {\em $p$-adic Differential Equations}, Cambridge Studies in Advanced Mathematics {\bf 125}, Cambridge University Press, Cambridge, 2010.
		
		\bibitem[LL04]{LL} J.\,Lepowsky and H.\,Li, Introduction to Vertex Operator Algebras and Their Representations, {\em Progress in Math.}, {\bf Vol. 227}, Birkh\"auser, Boston, 2004.
		
		\bibitem[Li99]{Li99} H.\,Li, Some finiteness properties of regular vertex operator algebras, {\em J. Algebra} {\bf 212} (1999), no.~2, 495--514.
		
		\bibitem[Li05]{Li05} H.\,Li, Abelianizing vertex algebras, {\em Comm. Math. Phys.} {\bf 259} (2005), 391--411.
		
		\bibitem[Liu26]{Liu26} J.\,Liu, One-point restricted conformal blocks and the fusion tensor product, {\em Math. Z.} {\bf 312} (2026), no.~3, Paper No.~88.
		
		\bibitem[MNT10]{MNT10} A.\,Matsuo, K.\,Nagatomo and A.\,Tsuchiya, Quasi-finite algebras graded by Hamiltonian and vertex operator algebras, in: {\em Moonshine: The First Quarter Century and Beyond}, London Math. Soc. Lecture Note Ser., Vol. {\bf 372}, Cambridge Univ. Press, Cambridge, 2010, pp.~282--329.
		
		\bibitem[McR]{McR} R.\,McRae, On rationality for $C_2$-cofinite vertex operator algebras, {\em Camb. J. Math.}, to appear. \eprint{2108.01898}.
		
		\bibitem[Mi04]{Mi04} M.\,Miyamoto, Modular invariance of vertex operator algebras satisfying $C_2$-cofiniteness, {\em Duke Math. J.} {\bf 122} (2004), no.~1, 51--91.
		
		\bibitem[MS89]{MS89} G.\,Moore and N.\,Seiberg, Classical and quantum conformal field theory, {\em Comm. Math. Phys.} {\bf 123} (1989), no. 2, 177--254.
		
		\bibitem[Nah94]{Nahm} W.\,Nahm, Quasi-rational fusion products, {\em Int. J. Mod. Phys. B} {\bf 8} (1994), nos.~25--26, 3693--3702, \eprint{hep-th/9402039}.
		
		\bibitem[NT05]{NT05} K.\,Nagatomo and A.\,Tsuchiya, Conformal field theories associated to regular chiral vertex operator algebras. I. Theories over the projective line, {\em Duke Math. J.} {\bf 128} (2005), no.~3, 393--471.
		
		\bibitem[Serre77]{Serre77} J.-P.\,Serre, {\em Linear Representations of Finite Groups}, Graduate Texts in Mathematics, Vol. {\bf 42}, Springer-Verlag, New York, 1977.
		
		\bibitem[Stacks]{Stacks} The Stacks Project Authors, {\em The Stacks Project}, \url{https://stacks.math.columbia.edu}.
		
		\bibitem[TUY89]{TUY} A.\,Tsuchiya, K.\,Ueno and Y.\,Yamada, Conformal field theory on universal family of stable curves with gauge symmetries, in: {\em Integrable systems in quantum field theory and statistical mechanics}, Adv. Stud. Pure Math., Vol. {\bf 19}, Academic Press, Boston, MA, 1989, pp. 459--566.
		
		\bibitem[V88]{V88} E.\,Verlinde, Fusion rules and modular transformations in 2D conformal field theory, {\em Nuclear Phys. B} {\bf 300} (1988), 360--376.
		
		\bibitem[Zhu96]{Zhu96} Y.\,Zhu, Modular invariance of characters of vertex operator algebras, {\em J. Amer. Math. Soc.} {\bf 9} (1996), no.~1, 237--302.
		
	\end{thebibliography}
\end{document}